\documentclass[11pt]{amsart}
\usepackage[T1]{fontenc}
\usepackage{lmodern}
\usepackage[margin=1.08in]{geometry}
\usepackage{amssymb,mathtools,tikz}
\usepackage[hidelinks]{hyperref}
\newtheorem{theorem}{Theorem}[section]
\newtheorem{lemma}[theorem]{Lemma}
\newtheorem{corollary}[theorem]{Corollary}
\theoremstyle{definition}
\newtheorem{definition}[theorem]{Definition}
\newtheorem{problem}[theorem]{Problem}
\newtheorem{remark}[theorem]{Remark}
\numberwithin{equation}{section}
\newcommand{\R}{\mathbb R}
\newcommand{\Z}{\mathbb Z}
\newcommand{\T}{\mathbb T}
\newcommand{\cT}{\mathcal T}
\DeclareMathOperator{\supp}{supp}
\title[Schr\"odinger wave packets on waveguides]{Pointwise convergence and wave packet decomposition\\
for the Schr\"odinger equation\\ on waveguides and the torus}
\author[Manna and Tiwari]{Ramesh Manna and Sarthak Tiwari}
\address{School of Mathematical Sciences, National Institute of Science
Education and Research,\newline Bhubaneswar, India}
\address{Homi Bhabha National Institute, Training School Complex,
Anushakti Nagar,\newline Mumbai 400094, India}
\email{rameshmanna@niser.ac.in, sarthak.tiwari@niser.ac.in}
\date{\today}
\begin{document}
\begin{abstract}
We study pointwise convergence for the free Schr\"odinger equation
on waveguides and tori. On $\mathbb R\times\mathbb T$, we use a
wave packet decomposition and a refined estimate on lattice cubes
to prove a sharp local $L^2$ maximal bound of order
$N^{1/3+\varepsilon}$ for $N/2\le |(\xi,k)|<N$ and times
$0<t<N^{-1}$. Separating the Euclidean and periodic frequencies
gives a bound of order $N^{8/17+\varepsilon}$ on $[0,1]$.
We also obtain local $L_x^2L_t^\infty$ estimates for densities
$\sum_j\lambda_j|e^{it\Delta}f_j|^2$, where $(f_j)$ is orthonormal
in $H^s$ and $\lambda\in\ell^2$. On
$\mathbb R^n\times\mathbb T^m$, with $n,m\ge1$ and $d=n+m$,
the estimate holds precisely when $s>d/4$. On $\mathbb T^d$,
$d\ge2$, a count of pairs of rational grids gives the estimate for
$s>d/4+d/(4(d+2))$. We deduce almost everywhere convergence of
the density for infinitely many free particles and bound the
Hausdorff dimension of the divergence set.
\end{abstract}
\maketitle
\section{Introduction}

The problem of pointwise convergence of solutions to the
Schr\"odinger equation to their initial data has been a central
topic in harmonic analysis since the pioneering work of
Carleson~\cite{Carleson}. While this problem is well understood
in the Euclidean setting, the presence of periodic directions
introduces additional difficulties arising from the interaction
between dispersion and arithmetic structure. Recently, Bhimani
and Choudhary~\cite{BC} studied this problem on waveguide
manifolds and its extension to systems of infinitely many
particles. Motivated by their work, we develop a wave packet
approach on waveguides and establish improved maximal estimates
for both single-particle solutions and orthonormal systems.
We also investigate the almost everywhere convergence of the
associated particle densities and the Hausdorff dimension of
their divergence sets. A natural question arises:
How much Sobolev regularity ensures that a solution of the free
Schr\"odinger equation converges almost everywhere to its initial datum?
We consider this question on the waveguide
\[
 M_L=\R^n\times\T_L^m,\qquad \T_L^m=\R^m/(L\Z)^m,\qquad d=n+m.
\]
The distinction between the two factors is already visible in a single
wave packet. On the line, a narrow frequency interval determines a
velocity. On the circle, the frequencies are discrete. When a frequency
interval contains just one periodic mode, the packet can extend around
the entire circle. Section~\ref{sec:packets} makes this observation
precise for one Euclidean and one periodic variable.

\subsection{Fourier analysis on the waveguide}
Let $\mathbb{T}^m$ denote the $m$-dimensional torus. We identify
$\mathbb{T}_L^m$ with the cube
\[
\left(-\frac{L}{2},\frac{L}{2}\right]^m
\]
through the map
\begin{align*}
    \phi:\left(-\frac{L}{2},\frac{L}{2}\right]^m
    \longrightarrow \mathbb{T}^m
\end{align*}
defined by
\[
\phi(x_1,x_2,\ldots,x_m)
=
\left(
e^{2\pi i x_1/L},
e^{2\pi i x_2/L},
\ldots,
e^{2\pi i x_m/L}
\right).
\]

Now let $f$ be a function defined on
$\left(-\frac{1}{2},\frac{1}{2}\right]^m$.
We define the corresponding function $g$ on
$\left(-\frac{L}{2},\frac{L}{2}\right]^m$ by
\[
f(x)=g(Lx).
\]

The Fourier coefficients of $f$ are defined by
\begin{align*}
    \widehat{f}(k)
    &=\int_{(-\frac{1}{2},\frac{1}{2}]^m}
    f(x)e^{-2\pi i k\cdot x}\,dx,
    \qquad k\in\mathbb{Z}^m \\
    &=L^{-m}\int_{(-\frac{L}{2},\frac{L}{2}]^m}
    g(x')e^{-2\pi i(L^{-1}k)\cdot x'}\,dx' \\
    &=L^{-m}\int_{(-\frac{L}{2},\frac{L}{2}]^m}
    g(x')e^{-2\pi i k'\cdot x'}\,dx',
\end{align*}
where
\[
k'=L^{-1}k\in L^{-1}\mathbb{Z}^m.
\]

We therefore define
\[
\widehat{g}(k')
:=
L^{-m}\int_{(-\frac{L}{2},\frac{L}{2}]^m}
g(x')e^{-2\pi i k'\cdot x'}\,dx'.
\]

Thus,
\[
\widehat{f}(k)=\widehat{g}(L^{-1}k),
\qquad k\in\mathbb{Z}^m.
\]

For smooth periodic functions, by Fourier inversion, we have
\begin{align*}
    g(x)=
    \sum_{k\in L^{-1}\mathbb{Z}^m}
    \widehat{g}(k)e^{2\pi i k\cdot x}.
\end{align*}

We now use angular frequencies $\kappa=2\pi k'$ and write
$\Lambda_L=(2\pi/L)\Z^m$. For $z=(x,y)$ and $Q_L=(-L/2,L/2]^m$, set
\[
 \widehat f(\xi,\kappa)=L^{-m}\int_{\R^n}\int_{Q_L}
 f(x,y)e^{-i(x\cdot\xi+y\cdot\kappa)}\,dy\,dx .
\]
With $\Delta_{M_L}=\Delta_x+\Delta_y$ the sum of second derivatives,
the Cauchy problem
\begin{equation}\label{schroequation}
 i\partial_t u+\Delta_{M_L}u=0,\qquad u(z,0)=f(z)
\end{equation}
has the following solution for smooth data rapidly decreasing in $x$,
\begin{equation}\label{eq:wave}
 e^{it\Delta_{M_L}}f(x,y)=
 \frac1{(2\pi)^n}\sum_{\kappa\in\Lambda_L}\int_{\R^n}
 \widehat f(\xi,\kappa)e^{i(x\cdot\xi+y\cdot\kappa-t(|\xi|^2+|\kappa|^2))}\,d\xi .
\end{equation}
\subsection{Solutions to the Schr\"odinger equation}

Suitably normalised, the free Schr\"odinger equation on $\mathbb{R}^n$ is the second-order partial differential equation \begin{equation}\label{eq:free-schrodinger}
    i u_t + \Delta_x u = 0. 
\end{equation}
Here $u$ is a complex-valued function of the space-time variables $(x,t) \in \mathbb{R}^n \times \mathbb{R}$, whilst $u_t$ and $\Delta_x u$ denote the first-order time derivative and the spatial Laplacian, respectively. We are interested in the Cauchy problem for this equation, whereby we specify an initial datum $f$ and wish to solve
\begin{equation}\label{eq:cauchy}
    \begin{cases}
        i u_t + \Delta_x u = 0, \\[2pt]
        u(x,0) = f(x),
    \end{cases}
    \qquad (x,t) \in \mathbb{R}^n \times \mathbb{R}. 
\end{equation}
Depending on our hypotheses on $f$, what it means for $u$ to be a ``solution'' to equation \eqref{eq:cauchy} varies. Here we consider two examples.

\noindent\textbf{Classical solution.} For instance, if we assume $f \in \mathcal{S}(\mathbb{R}^n)$, the Schwartz space, then the unique solution is given by
\[
    u(x,t) := e^{it\Delta} f(x),
\]
where $e^{it\Delta}$ is the Schr\"odinger propagator
\begin{equation}\label{eq:propagator2}
    e^{it\Delta} f(x) := \frac{1}{(2\pi)^n} \int_{\mathbb{R}^n} e^{i(x \cdot \xi - t|\xi|^2)} \widehat{f}(\xi) \, d\xi. 
\end{equation}
The rapid decay of $\widehat f$ justifies differentiation under the
integral sign. Substitution then verifies \eqref{eq:cauchy}.
\par\medskip\noindent
\textbf{$L^2$ solution.} Now suppose $f \in L^2(\mathbb{R}^n)$, without any additional regularity assumptions. In this case, Plancherel's theorem allows us to define the Fourier transform $\widehat{f}$ as a function in $L^2(\widehat{\mathbb{R}}^n)$, but in general we cannot conclude that $\widehat{f}$ is integrable. Consequently, the integral formula \eqref{eq:propagator2} need not be well-defined in the classical sense.

To circumvent these issues, we further appeal to the $L^2$ theory of the Fourier transform. Note that the propagator $e^{it\Delta}$ introduced above can be interpreted as a linear operator on $\mathcal{S}(\mathbb{R}^n)$ which, given an initial datum $f$, outputs the solution at time $t$. Using Plancherel's theorem, we can extend $e^{it\Delta}$ to a Fourier multiplier operator acting on the whole of $L^2(\mathbb{R}^n)$. In particular, we define
\begin{equation}\label{eq:propagator-L2}
    e^{it\Delta} f := \mathcal{F}^{-1}\bigl(e^{-it|\cdot|^2} \cdot \mathcal{F} f\bigr)
    \qquad \text{for } f \in L^2(\mathbb{R}^n), 
\end{equation}
where $\mathcal{F}$ denotes the Fourier transform acting on $L^2(\mathbb{R}^n)$. Furthermore, this operator is an isometry of $L^2$, in the sense that
\[
    \|e^{it\Delta} f\|_{L^2(\mathbb{R}^n)} = \|f\|_{L^2(\mathbb{R}^n)}
    \qquad \text{for all } f \in L^2(\mathbb{R}^n) \text{ and all } t \in \mathbb{R};
\]
this identity is typically referred to as \emph{conservation of mass}.

As before, we may define
\[
    u(x,t) := e^{it\Delta} f(x),
\]
but in general this is no longer a classical solution to the Schr\"odinger equation. For instance, for a fixed time $t$, in general, we only know about $u(\cdot,t)$ is that it belongs to $L^2(\mathbb{R}^n)$, and so the Laplacian $\Delta_x u$ is not defined in the classical sense. However, we can interpret $u$ as a solution to \eqref{eq:free-schrodinger} in the sense of distributions. Indeed, using \eqref{eq:propagator-L2} By Plancherel's theorem and the dominated convergence theorem that $u$ defines a distribution in $\mathcal{S}'(\mathbb{R}^{n+1})$, and so $\partial_t u$ and $\Delta_x u$ can be understood in the distributional sense. Furthermore, a simple Fourier-analytic argument shows that
\[
    \langle i\partial_t u + \Delta_x u, \phi \rangle = 0
    \qquad \text{for all test functions } \phi \in \mathcal{S}(\mathbb{R}^{n+1}).
\]

\subsection{The Carleson problem} First consider the case where $f \in \mathcal{S}(\mathbb{R}^n)$, so that the solution $u(x,t) := e^{it\Delta} f(x)$ is classically defined. By definition, we know the solution $u$ satisfies $u(x,0) = f(x)$ and is differentiable, and therefore continuous, with respect to $t$. In particular,
\begin{equation}\label{eq:pointwise-S}
    \lim_{t \to 0^+} e^{it\Delta} f(x) = f(x)
    \qquad \text{for all } x \in \mathbb{R}^n. 
\end{equation}
The Carleson problem asks to what extent this elementary limit identity continues to hold when we consider more general $L^2$ solutions to the Schr\"odinger equation.
Since an $L^2$ function is only defined almost everywhere, in order to make sense of the problem for general initial data in $L^2(\mathbb{R}^n)$ it is necessary to weaken the requirement that convergence holds for all $x \in \mathbb{R}^n$ in \eqref{eq:pointwise-S} to almost all $x \in \mathbb{R}^n$. That is, given $f \in L^2(\mathbb{R}^n)$, we wish to determine whether
\begin{equation}\label{eq:a.e.-convergence}
    \lim_{t \to 0^+} e^{it\Delta} f(x) = f(x)
    \qquad \text{for almost every } x \in \mathbb{R}^n. 
\end{equation}
It is not difficult to show that the limit holds in the $L^2$-sense: that is, for every $f\in L^2(\mathbb R^n)$, the strong continuity
of the Schr\"odinger group gives
\begin{equation}\label{eq:L2-convergence}
    \lim_{t \to 0^+} \|e^{it\Delta} f - f\|_{L^2(\mathbb{R}^n)} = 0. 
\end{equation}
Indeed, Plancherel's theorem reduces the squared norm to
\[
 (2\pi)^{-n}\int_{\R^n}|e^{-it|\xi|^2}-1|^2|\widehat f(\xi)|^2\,d\xi,
\]
which tends to zero by dominated convergence. The same argument works
on $M_L$ with the sum and integral in \eqref{eq:wave}. Norm convergence
alone does not imply pointwise convergence along the full time interval.

The above considerations lead us to consider the Sobolev spaces $H^s(\mathbb{R}^n)$. Roughly speaking, $H^s(\mathbb{R}^n)$ consists of all $f \in L^2(\mathbb{R}^n)$ whose derivatives up to order $s$ also lie in $L^2(\mathbb{R}^n)$. More precisely,
\[
    H^s(\mathbb{R}^n) := \bigl\{ f \in L^2(\mathbb{R}^n) : (1-\Delta_x)^{s/2} f \in L^2(\mathbb{R}^n) \bigr\},
    \qquad s \ge 0,
\]
where $(1-\Delta_x)^{s/2}$ denotes the fractional differential operator, defined in terms of the Fourier transform $\mathcal{F}$---now acting on the space of distributions $\mathcal{S}'(\mathbb{R}^n)$---by
\[
    (1-\Delta_x)^{s/2} f := \mathcal{F}^{-1}\bigl( (1+|\cdot|^2)^{s/2} \cdot \mathcal{F} f \bigr).
\]
In particular, given $f \in L^2(\mathbb{R}^n)$, we can always make sense of the fractional derivative $(1-\Delta_x)^{s/2} f$ as a distribution, and $f \in H^s(\mathbb{R}^n)$ precisely when this distribution coincides with an $L^2$ function. It is clear from the definitions that
\[
    H^0(\mathbb{R}^n) = L^2(\mathbb{R}^n)
    \qquad \text{and} \qquad
    H^{s_1}(\mathbb{R}^n) \supseteq H^{s_2}(\mathbb{R}^n)
    \quad \text{for } 0 \le s_1 \le s_2.
\]
Sobolev spaces provide a natural framework in which to formalise the Carleson problem.
\begin{problem}[Carleson, 1980]\label{prob:carleson}
Determine the values of $s\ge0$ for which \begin{equation}\label{eq:carleson-problem}
    \text{if } f \in H^s(\mathbb{R}^n), \quad \text{then} \quad
    \lim_{t \to 0^+} e^{it\Delta} f(x) = f(x)
    \quad \text{for almost every } x \in \mathbb{R}^n. 
\end{equation} \end{problem}
In one dimension Carleson~\cite{Carleson} proved convergence at
$s=1/4$, and Dahlberg and Kenig~\cite{DK} established the sharp
range $s\ge1/4$. In dimensions $n\ge2$ the following results describe
the two sides of the critical index.
\begin{theorem}[Bourgain~\cite{BourgainMax}]\label{thm:bourgain}
For all $0\le s < \frac{n}{2(n+1)}$, there exists some $f \in H^s(\mathbb{R}^n)$ such that \eqref{eq:carleson-problem} fails on a set of positive measure.
\end{theorem}
\begin{theorem}[Du--Guth--Li~\cite{DGL} for $n=2$ and Du--Zhang~\cite{DZ} for $n\ge3$] If $f \in H^s(\mathbb{R}^n)$ for some $s > \frac{n}{2(n+1)}$, then
\[
    \lim_{t \to 0^+} e^{it\Delta} f(x) = f(x)
    \qquad \text{holds for almost every } x \in \mathbb{R}^n.
\]
\end{theorem}
For accounts of the counterexample and alternative approaches, see
Pierce~\cite{Pierce} and Luc\`a and Rogers~\cite{LR}.

\begin{remark}[Time scales on a waveguide]\label{rem:intro-scales}
On $\R^n\times\T^m$, $n,m\ge1$, put $d=n+m$.
Bhimani and Choudhary \cite[Corollary~1.2 and Theorem~1.3]{BC}
proved almost everywhere convergence for $s>d/(d+2)$ and gave
counterexamples for $s<d/(2(d+1))$. At frequency $N$, parabolic
rescaling takes $0<t<N^{-1}$ to $0<T<N$ and $0<t<1$ to $0<T<N^2$,
while the period grows only by a factor of $N$. A packet moving
mainly in the periodic directions can therefore return many times
during the longer interval. On the cylinder this distinction leads
to the separate bounds in Theorems~\ref{thm:short-time-maximal}
and~\ref{thm:full-time}. See Remark~\ref{rem:returns} for an example.
\end{remark}

\medskip
\noindent\textbf{Notation.}
Throughout the paper, $A\lesssim B$ means that
$A\leq CB$ for some positive constant $C$ independent
of the relevant scale parameters. The notation
$A\lesssim_\varepsilon B$ indicates that the implicit
constant may depend on $\varepsilon$.
We write $A\asymp B$ if both $A\lesssim B$ and
$B\lesssim A$ hold. We use $N\sim M$ to indicate
that $N$ and $M$ are comparable. Unless otherwise
specified, dyadic numbers are of the form $2^j$,
$j\in\mathbb Z$. For a finite collection $\mathcal Q$,
we denote its cardinality by $\#\mathcal Q$.

\section{Main Results}\label{sec:main}

We first consider a single solution on the cylinder. We then turn
to sums of squared solutions on higher-dimensional waveguides and
tori. In the latter problem all members of the family are evaluated
at the same time, and the supremum is taken after summation.

\subsection{Maximal estimates on the cylinder}
Let $\T=\R/(2\pi\Z)$ and let $P_N$ be the Fourier projection onto
$N/2\le|(\xi,k)|<N$ in $\R\times\Z$. A wave packet with frequency
of size $N$ travels a distance of order one in time $N^{-1}$.

\begin{theorem}[Sharp short-time estimate]\label{thm:short-time-maximal}
Let $N\ge1$ and $\varepsilon>0$. Then
\begin{equation}\label{eq:short-time-maximal}
 \left\|\sup_{0<t<N^{-1}}|e^{it\Delta}P_N f|\right\|_
 {L^2(B^1(0,1)\times\mathbb T)}
 \lesssim_\varepsilon N^{1/3+\varepsilon}
 \|f\|_{L^2(\R\times\mathbb T)} .
\end{equation}
The power $1/3$ is sharp up to the factor $N^\varepsilon$.
\end{theorem}

Over a unit time interval, packets with small Euclidean velocity
can return repeatedly to the observation region. We separate the
Euclidean frequencies at scale $N^{10/17}$ to obtain the following
bound.

\begin{theorem}[Full-time estimate]\label{thm:full-time}
Let $N\ge2$ be dyadic and suppose $f\in L^2(\R\times\T)$ satisfies
$\widehat f(\xi,k)=0$ for $|(\xi,k)|>2N$. For every $\varepsilon>0$,
\begin{equation}\label{eq:full-time}
 \left\|\sup_{0\le t\le1}|e^{it\Delta}f|\right\|_{L^2([-1,1]\times\T)}\lesssim_\varepsilon
 N^{8/17+\varepsilon}\|f\|_{L^2(\R\times\T)} .
\end{equation}
\end{theorem}

\begin{corollary}[The scalar estimate on the cylinder]
\label{cor:cylinder-ae}
If $f\in H^s(\R\times\T)$ with $s>8/17$, then
$e^{it\Delta}f(z)\to f(z)$ as $t\to0$ for almost every $z$.
\end{corollary}

\subsection{Maximal estimates for orthonormal families}
For a family $(f_j)$ orthonormal in $H^s(M)$, orthogonality is
measured after applying the Sobolev multiplier $J^s$. We specify
the Fourier normalization in each geometry.

On the waveguide take $M=\R^n\times(\R/\Z)^m$, $n,m\ge1$,
$d=n+m$, $X=B^n(0,1)\times(\R/\Z)^m$ and $I=[0,1]$.
For the characters $e^{2\pi i(x\cdot\xi+y\cdot k)}$ and
$\omega=(\xi,k)$ we use the multipliers
\[
 \widehat{U(t)f}(\omega)=e^{2\pi i t|\omega|^2}\widehat f(\omega),
 \qquad \widehat{J^sf}(\omega)=(1+|\omega|^2)^{s/2}\widehat f(\omega).
\]

\begin{theorem}[Orthonormal families on waveguides]\label{thm:orth-max}
Let $s>d/4$ and $1\le p\le2$. Suppose that $(f_j)$ is orthonormal
in $H^s(M)$ with inner product
$\langle f,g\rangle_{H^s}=\langle J^sf,J^sg\rangle_{L^2(M)}$.
Then for every $\lambda\in\ell^p$,
\begin{equation}\label{eq:orth-max}
 \left\|\sup_{t\in I}\left|\sum_j\lambda_j|U(t)f_j|^2\right|
 \right\|_{L^2(X)}
 \lesssim_s \|\lambda\|_{\ell^p}.
\end{equation}
For $p=2$ the estimate fails for every $s\le d/4$.
\end{theorem}

On the torus we return to $\T=\R/(2\pi\Z)$ with normalized Haar
measure, $U(t)=e^{it\Delta}$ and $J=(1-\Delta)^{1/2}$. Time may
also be taken modulo $2\pi$ since $|k|^2$ is an integer for
$k\in\Z^d$.

\begin{theorem}[Orthonormal families on the torus]\label{thm:torus-orth}
Let $d\ge2$, $1\le\alpha'\le2$ and
\[
 s>\frac d4+\frac{d}{4(d+2)} .
\]
For every orthonormal system $(f_j)$ in $H^s(\T^d)$ and every
$\lambda\in\ell^{\alpha'}$,
\begin{equation}\label{eq:torus-orth}
 \left\|\sum_j\lambda_j|U(t)f_j|^2\right\|_
 {L_x^2L_t^\infty(\T^d\times\T)}
 \lesssim_{d,s}\|\lambda\|_{\ell^{\alpha'}} .
\end{equation}
\end{theorem}

For $1\le p\le2$, Bhimani and Choudhary
\cite[Theorems~1.7 and~1.9]{BC} obtained the two maximal estimates
for $s>d/4+d/(2(d+2))$. Theorems~\ref{thm:orth-max}
and~\ref{thm:torus-orth} lower this sufficient regularity in their
respective settings. On the waveguide the obstruction at $p=2$
already occurs at $t=0$.

\subsection{Pointwise convergence and applications}
In the notation of the preceding two theorems, set
\begin{equation}\label{eq:thresholds}
 s_M=
 \begin{cases}
 d/4,& M=\R^n\times(\R/\Z)^m,\quad d=n+m,\quad n,m\ge1,\\[2pt]
 d/4+d/(4(d+2)),& M=\T^d,\quad d\ge2.
 \end{cases}
\end{equation}
We take the representatives obtained by summing the dyadic
frequency projections, as detailed in Section~\ref{sec:densities}.

\begin{corollary}[Pointwise convergence on waveguides and tori]
\label{cor:densities}
Let $s>s_M$, let $(f_j)$ be orthonormal in $H^s(M)$ and let
$\lambda\in\ell^p$ with $1\le p\le2$. Then, for almost every $z\in M$,
\begin{equation}\label{eq:density-limit}
 \lim_{t\to0}\sum_{j=1}^\infty\lambda_j|U(t)f_j(z)|^2
 =\sum_{j=1}^\infty\lambda_j|f_j(z)|^2 .
\end{equation}
In particular, for every $f\in H^s(M)$ we have
$U(t)f(z)\to f(z)$ almost everywhere.
\end{corollary}

For a positive density matrix $\gamma$, write $\rho_\gamma$ for
its spatial density. For a finite sum of rank-one operators
$\gamma=\sum_j\lambda_j|f_j\rangle\langle f_j|$, this means
$\rho_\gamma=\sum_j\lambda_j|f_j|^2$. The next result justifies
the passage to infinitely many terms.

\begin{corollary}[Infinitely many free particles]\label{cor:particles}
Suppose $s>s_M$, $0\le\gamma_0\le1$ on $L^2(M)$ and
$J^s\gamma_0J^s$ is Hilbert--Schmidt. Let
$\gamma(t)=e^{it\Delta}\gamma_0e^{-it\Delta}$. Then
\[
 \lim_{t\to0}\rho_{\gamma(t)}(z)=\rho_{\gamma_0}(z)
 \quad\text{for almost every }z\in M .
\]
\end{corollary}

\begin{corollary}[Size of the divergence set]\label{cor:dimension}
Under the hypotheses of Corollary~\ref{cor:densities}, let
$D_\lambda$ be the set where \eqref{eq:density-limit} fails.
Include the points where the dyadic series for the vector
$(|\lambda_j|^{1/2}U(t)f_j)_j$ fails to converge in $\ell^2$
at zero or at times arbitrarily close to zero. Then
\begin{equation}\label{eq:dim-density}
 \dim_{\rm H}D_\lambda\le\max\{0,d-4(s-s_M)\}.
\end{equation}
\end{corollary}

\subsection{Wave packet decomposition}
At scale $R\ge1$, put $h=R^{1/2}$, $M_h=\R^n\times(\R/h\Z)^m$
and $\Lambda_h=(2\pi/h)\Z^m$, with $n,m\ge1$. Write
$U_h(t)=e^{it\Delta_{M_h}}$. For $0<c<1/2$, $a\in h\Z^n$ and
$b\in ch^{-1}\Z^n$, set
\[
 T_{a,b}^{(\delta)}
 =\{(x,y,t)\in M_h\times\R: |t|\le R,\ |x-a-2tb|\le hR^\delta\}.
\]
Let $\cT_n[R]$ be the family of tubes $T=T_{a,b}^{(0)}$.
Each tube contains the entire periodic factor. This allows all
periodic Fourier modes to share the same Euclidean tubes.

\begin{theorem}[Wave packet decomposition]\label{lem:general-packets}
Suppose $f\in L^2(M_h)$ and
\[
 \supp\widehat f\subset
 \{(\xi,k)\in\R^n\times\Lambda_h:
      \max(\|\xi\|_\infty,\|k\|_\infty)\le 1/2\}.
\]
Then there exist $f_T\in\mathcal S(M_h)$ such that
\begin{equation}\label{eq:general-sum}
 f=\sum_{T\in\cT_n[R]}f_T,\qquad
 U_h(t)f=\sum_{T\in\cT_n[R]}U_h(t)f_T
 \quad\text{in }L^2(M_h).
\end{equation}
For every $M>0$ and $|t|\le R$,
\begin{equation}\label{eq:general-decay}
 |U_h(t)f_T(x,y)|
 \lesssim_M R^{-n/4}
 \left(1+\frac{|x-a-2tb|}{R^{1/2}}\right)^{-M}
 \|f\|_{L^2(M_h)} .
\end{equation}
Consequently, for $0<\delta<1$ and $N>0$, the left-hand side is
$O_{\delta,N}(R^{-N}\|f\|_{L^2(M_h)})$ outside $T_{a,b}^{(\delta)}$
in the slab $|t|\le R$.
\end{theorem}

\subsection{Estimates underlying the cylinder bounds}\label{sec:main-refined}
We state the two space-time estimates used to prove the scalar
bounds. Let $M=\R\times(\R/2\pi L\Z)$, $\Lambda_L=\R\times L^{-1}\Z$
and $U=U_L=e^{it\Delta_M}$. For $1\le R\le L$, the space-time
ball $B_M^3(0,R)$ lifts to a Euclidean ball $B_R$ in $\R^3$.
The unit normal to the graph of $-|\zeta|^2$ is
$G(\zeta)=(2\zeta,1)/\sqrt{1+4|\zeta|^2}$.

\begin{theorem}[Trilinear estimate]\label{thm:trilinear}
Suppose $1\le R\le L$, $1\le K\le R^\gamma$ and $0<\gamma<1/2$.
For $j=1,2,3$ let $\supp\widehat f_j\subset S_j\subset\tau_j\cap\Lambda_L$,
where $\tau_j\subset B^2(0,1)$ has diameter $O(K^{-1})$. Assume
\[
 \inf_{\zeta_j\in S_j}
 |\det(G(\zeta_1),G(\zeta_2),G(\zeta_3))|\ge K^{-2}.
\]
For every $\varepsilon>0$ and $3\le p\le\infty$ there is an absolute
exponent $E$ such that
\begin{equation}\label{eq:trilinear}
 \left\|\prod_{j=1}^3|U_L f_j|^{1/3}\right\|_{L^p(B_R)}
 \lesssim_{\varepsilon,p,\gamma}
 K^E R^\varepsilon\prod_{j=1}^3\|f_j\|_{L^2(M)}^{1/3}.
\end{equation}
\end{theorem}

For a nonempty collection $\mathcal Q$ of lattice cubes of side
$K^2$ in the lifted ball, define
\[
 \Delta_\alpha(\mathcal Q)=
 \sup_{\substack{X\in\R^3\\r\ge K^2}}
 \frac{\#\{Q\in\mathcal Q:Q\subset B^3(X,r)\}}{r^\alpha}.
\]
A family of positive norms is dyadically constant if all its
members lie in $[\lambda,2\lambda)$ for some $\lambda>0$. For $\ell>0$, a lattice cube of side length $\ell$
in $\mathbb R^{d+1}$ is a cube of the form
\[
 Q=\ell\bigl(k+[0,1)^{d+1}\bigr),
 \qquad k\in\mathbb Z^{d+1}.
\]

\begin{theorem}[Refined estimate on lattice cubes]\label{thm:7.2}\label{prop:waveguide-7.2}
Let $1\le R\le L$, $0<\varepsilon<1$,
$\delta=\varepsilon/400$ and $K=R^\delta$. Suppose $f\in L^2(M)$ has frequency support in
$B^2(0,1)\cap\Lambda_L$, and let $\mathcal Q$ be a nonempty family of lattice
$K^2$-cubes contained in $B_M^3(0,R)$ such that the norms
$\|Uf\|_{L^6(Q)}$ are dyadically constant over $Q\in\mathcal Q$.
Then for all $1\le\alpha\le3$, we have
\begin{equation}\label{eq:thm-7.2}
 \|Uf\|_{L^6(Z_{\mathcal Q})}
 \le C_\varepsilon
 \left(\frac{\Delta_\alpha(\mathcal Q)}{\#\mathcal Q}\right)^{\frac13}
 R^{\frac{\alpha}{6}+\varepsilon}\|f\|_{L^2(M)},
\end{equation}
where $Z_{\mathcal Q}:=\bigcup_{Q\in\mathcal Q}Q$.
\end{theorem}

\begin{remark}[Higher dimensions]\label{rem:refined-d}
Theorem~\ref{thm:7.2} extends to
$M=\R^n\times(\R/2\pi L\Z)^m$, $n,m\ge1$, $d=n+m$, for $1\le R\le L$.
Let $0<\varepsilon<1$, $K=R^{\varepsilon/(100d^2)}$ and
$q_d=2(d+1)/(d-1)$. Suppose $\widehat f$ is supported in
$B^d(0,1)\cap(\R^n\times L^{-1}\Z^m)$ and $\mathcal Q$ is a nonempty
family of lattice $K^2$-cubes in the lifted space-time ball
$B^{d+1}(0,R)$ on which the $L^{q_d}$ norms of $Uf=e^{it\Delta_M}f$
are dyadically constant. With $\Delta_\alpha$ defined using balls
in $\R^{d+1}$, for $1\le\alpha\le d+1$ we have
\begin{equation}\label{eq:refined-d}
 \|Uf\|_{L^{q_d}(Z_{\mathcal Q})}
 \lesssim_{\varepsilon,d}
 \left(\frac{\Delta_\alpha(\mathcal Q)}{\#\mathcal Q}\right)^{1/(d+1)}
 R^{\alpha/(2(d+1))+\varepsilon}\|f\|_{L^2(M)} .
\end{equation}
For $d=2$ this gives $q_2=6$ and $K=R^{\varepsilon/400}$.
One can prove \eqref{eq:refined-d} by following the same steps as
in the proof of Theorem~\ref{thm:7.2}. We give the direct argument
on the cylinder to develop wave packet analysis on waveguides and
to show how the periodic frequencies enter the induction on scales.
For $R\le L$, one can also deduce \eqref{eq:refined-d} from the
Euclidean estimate of Du and Zhang~\cite{DZ} in the form stated by
Hickman~\cite[Proposition~7.2]{H}. We outline both arguments in
Section~\ref{sec:refined-d}.
\end{remark}

\subsection{Organization of the proofs}
Sections~\ref{sec:packets}--\ref{sec:pseudo} develop the wave packet
decompositions and pseudolocality estimates, with the proof of
Theorem~\ref{lem:general-packets} in Section~\ref{sec:general}. Section~\ref{sec:transfer}
proves Theorem~\ref{thm:trilinear}. Section~\ref{sec:refined} combines
this estimate with decoupling to prove Theorem~\ref{thm:7.2} and
then derives Theorem~\ref{thm:short-time-maximal} by taking $\alpha=2$.
Section~\ref{sec:full-time} proves Theorem~\ref{thm:full-time}.
Sections~\ref{sec:orth-max} and~\ref{sec:torus-orth} prove the
orthonormal estimates by different kernel bounds.
Section~\ref{sec:densities} proves the convergence and dimension
corollaries and discusses the density matrix formulation.

\section{Wave packet decomposition}\label{sec:packets}
Let $R\ge1$ and $h=R^{1/2}$. To realise the lattice $R^{-1/2}\Z$
with our angular frequency convention,
we work on
\[
 X_R=\R\times\T_{2\pi h},\qquad
 \widehat X_R=\R\times h^{-1}\Z,\qquad U(t)=e^{it\Delta_{X_R}} .
\]
We use Lebesgue measure in both spatial variables. Write
$\Lambda=h^{-1}\Z$ and fix $0<c<1/2$.

\begin{definition}
The family $\cT[R]$ consists of the space-time tubes $T=T_{a,b}$ with
initial position $x(T)=a\in h\Z$ and velocity $v(T)=2b$, where
$b\in ch^{-1}\Z$. More precisely, for $\delta\ge0$ put
\[
 T^{(\delta)}=\{(x,y,t)\in X_R\times\R:
 |x-a-2bt|\le R^{1/2+\delta},\ |t|\le R\},\qquad T=T^{(0)}.
\]
\end{definition}
The tube includes all values of $y$. Its axis in the $(x,t)$ plane
has direction $(2b,1)$ because the derivative of $\xi^2$ at $b$ is $2b$.

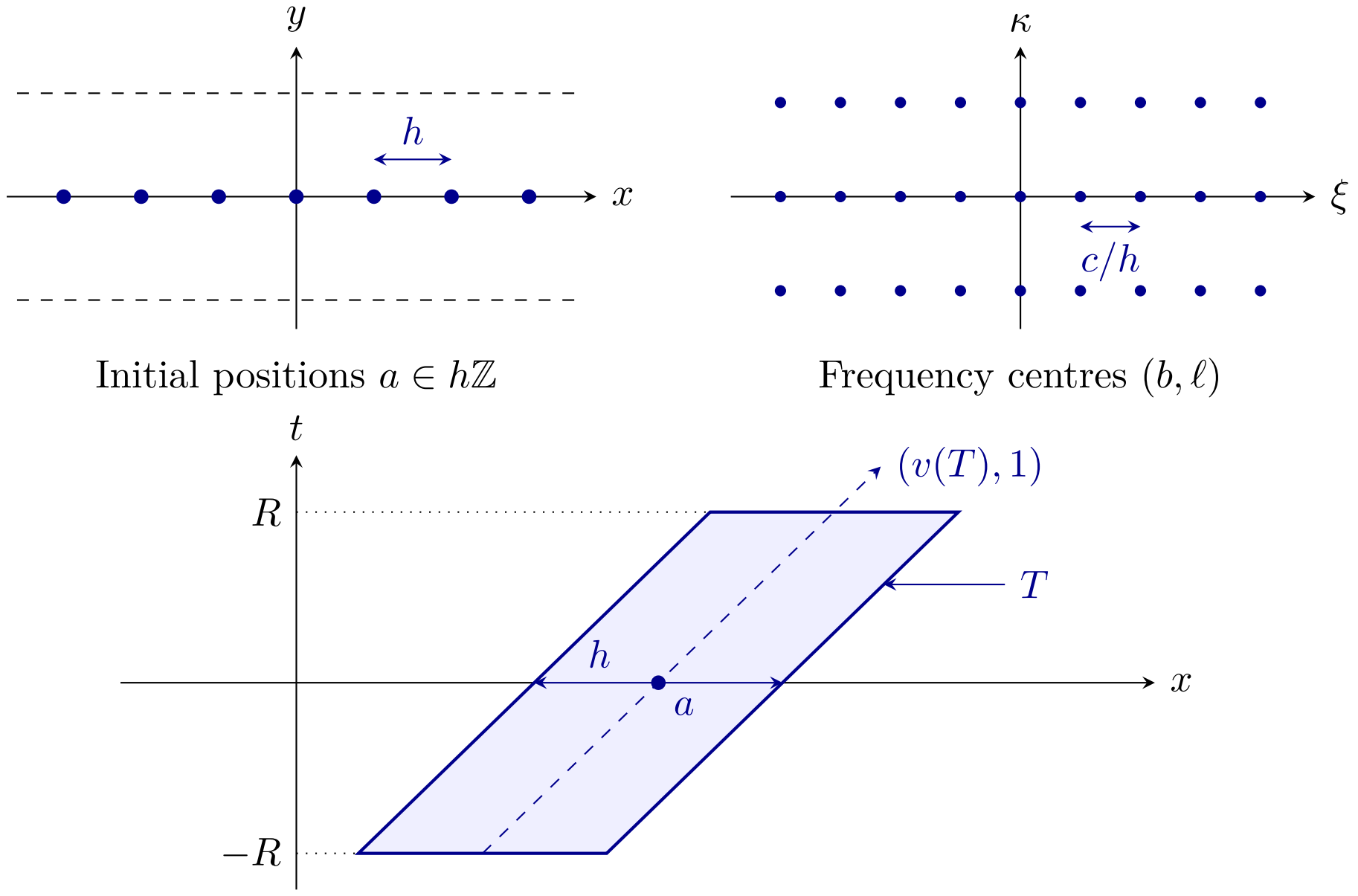
\begin{figure}[ht]
\centering
\begin{tikzpicture}[>=stealth,scale=.92,font=\small]
\colorlet{ink}{blue!55!black}
\draw[->] (-2.8,0)--(2.9,0) node[right]{$x$};
\draw[->] (0,-1.28)--(0,1.45) node[above]{$y$};
\foreach \v in {-1,1}{\draw[dashed](-2.7,\v)--(2.7,\v);}
\foreach \i in {-3,...,3}{\fill[ink] (.75*\i,0) circle(2pt);}
\draw[<->,ink] (.75,.36)--(1.5,.36) node[midway,above]{$h$};
\node at (0,-1.75){Initial positions $a\in h\Z$};
\begin{scope}[xshift=7cm]
\draw[->] (-2.8,0)--(2.85,0) node[right]{$\xi$};
\draw[->] (0,-1.28)--(0,1.45) node[above]{$\kappa$};
\foreach \j in {-1,0,1}{\foreach \i in {-4,...,4}
{\fill[ink] (.58*\i,.91*\j) circle(1.55pt);}}
\draw[<->,ink] (.58,-.29)--(1.16,-.29) node[midway,below]{$c/h$};
\node at (0,-1.75){Frequency centres $(b,\ell)$};
\end{scope}
\begin{scope}[yshift=-4.7cm]
\draw[->] (-1.7,0)--(8.3,0) node[right]{$x$};
\draw[->] (0,-2)--(0,2.2) node[above]{$t$};
\filldraw[fill=blue!8,draw=ink,thick,fill opacity=.8]
(.6,-1.65)--(3,-1.65)--(6.4,1.65)--(4,1.65)--cycle;
\draw[ink,dashed,->] (1.8,-1.65)--(5.65,2.09) node[right]{$(v(T),1)$};
\draw[ink,<->] (2.3,0)--(4.7,0);
\fill[ink] (3.5,0) circle(2pt) node[below right]{$a$};
\node[ink] at (2.93,.28){$h$};
\draw[dotted] (0,1.65) node[left]{$R$}--(4,1.65);
\draw[dotted] (0,-1.65) node[left]{$-R$}--(.6,-1.65);
\draw[ink,<-] (5.68,.95)--(6.85,.95) node[right]{$T$};
\end{scope}
\end{tikzpicture}
\caption{The position and frequency lattices and the projection of a tube
onto the $(x,t)$ plane. The dashed horizontal edges in the first panel
are identified.}
\end{figure}

\begin{lemma}\label{lem:packet}
Suppose $f\in L^2(X_R)$ and
\[
 \supp\widehat f\subset B(0,1/2)\times\big(B(0,1/2)\cap\Lambda\big).
\]
There exist $f_T\in\mathcal S(X_R)$ such that
\begin{equation}\label{eq:sum}
 f=\sum_{T\in\cT[R]}f_T\quad\text{in }L^2(X_R).
\end{equation}
For every $0<\delta<1$ and $N>0$,
\begin{equation}\label{eq:decay}
 |U(t)f_T(x,y)|\lesssim_{\delta,N} R^{-N}\|f\|_{L^2(X_R)}
 \quad\text{if } |t|\le R,\quad (x,y,t)\notin T^{(\delta)} .
\end{equation}
\end{lemma}

\begin{proof}
\textit{Step 1. Partition of the frequency space.}
Consider the caps
\[
 \Theta[R]=\{B((b,\ell),h^{-1}):
 (b,\ell)\in(ch^{-1}\Z\times\Lambda)\cap B^2(0,2)\}.
\]
Choose $\phi\in\mathcal S(\R)$ with $\widehat\phi$ supported in
$[-c,c]$ and $\sum_{j\in\Z}\widehat\phi(u-cj)=1$.
Choose a nonnegative function
$\psi\in C_c^\infty((-c,c))$ such that
$\psi>0$ on $[-c/2,c/2]$, and define
\[
 \widehat{\phi}(u)
 =
 \frac{\psi(u)}
 {\displaystyle\sum_{j\in\mathbb Z}\psi(u-cj)}.
\]
The denominator is strictly positive, and the resulting
family of translates forms a smooth partition of unity.
Taking $u=h\xi$ gives
\[
 \sum_{b\in ch^{-1}\Z}\widehat\phi(h(\xi-b))=1.
\]
Let $\eta\in C_c^\infty((-1,1))$ equal one on $[-1/2,1/2]$.
For $\theta=B((b,\ell),h^{-1})$ put
\[
 \widehat\Phi_\theta(\xi,\kappa)
 =\underbrace{\widehat\phi(h(\xi-b))}_{\widehat\phi_b(\xi)}
  \underbrace{\eta(h(\kappa-\ell))}_{\eta_\ell(\kappa)} .
\]
For $\kappa,\ell\in\Lambda$, the number $h(\kappa-\ell)$ is an integer.
Hence $\eta_\ell(\kappa)=\mathbf{1}_{\{\ell=\kappa\}}$. In particular,
on the prescribed support of $\widehat f$,
\begin{align*}
 \sum_{\theta\in\Theta[R]}\widehat\Phi_\theta(\xi,\kappa)
 &=\sum_{\ell\in\Lambda}\eta_\ell(\kappa)
 \sum_{b\in ch^{-1}\Z}\widehat\phi_b(\xi)
 =\sum_{\ell\in\Lambda}\eta_\ell(\kappa)=1 .
\end{align*}
Here every contributing centre belongs to $B^2(0,2)$.
For each fixed $\kappa$ the only remaining sum is over $b$. Define
\[
 \widehat f_b(\xi,\kappa)=\widehat\phi_b(\xi)\widehat f(\xi,\kappa),
 \qquad \widehat f(\xi,\kappa)=\sum_b\widehat f_b(\xi,\kappa).
\]
Thus $f_b$ groups the caps with the same first coordinate.

\medskip
\noindent\textit{Step 2. Sampling in the Euclidean variable.}
Write
\[
 g_b(x,\kappa)=\frac1{2\pi h}\int_{\T_{2\pi h}}
 f_b(x,y)e^{-iy\kappa}\,dy
 =\frac1{2\pi}\int_\R\widehat f_b(\xi,\kappa)e^{ix\xi}\,d\xi .
\]
The last integral gives a continuous representative.
On $I_b=[b-\pi/h,b+\pi/h]$, expand $\widehat f_b$ in the
orthogonal basis $\{e^{-ia\xi}:a\in h\Z\}$. The coefficient at $a$ is
\[
 \frac h{2\pi}\int_{I_b}\widehat f_b(\xi,\kappa)e^{ia\xi}\,d\xi
 =h\,g_b(a,\kappa).
\]
Take $\widehat\psi\in C_c^\infty((-1,1))$ equal to one on $[-c,c]$.
Multiplication of the series by $\widehat\psi(h(\xi-b))$ gives, in
$L^2(\R_\xi)$,
\[
 \widehat f_b(\xi,\kappa)
 =h\sum_{a\in h\Z}g_b(a,\kappa)e^{-ia\xi}\widehat\psi(h(\xi-b)).
\]
Inverting in $\xi$ and substituting $u=h(\xi-b)$, we obtain
\begin{align*}
 g_b(x,\kappa)
 &=\sum_{a\in h\Z}g_b(a,\kappa)\frac h{2\pi}
 \int_\R e^{i(x-a)\xi}\widehat\psi(h(\xi-b))\,d\xi\\
 &=\sum_{a\in h\Z} g_b(a,\kappa)e^{ib(x-a)}
 \psi\big((x-a)/h\big).
\end{align*}
The Jacobian $h^{-1}$ cancels the sampling factor $h$.
Summing over the periodic modes now gives
\begin{align*}
 f(x,y)&=\sum_b\sum_{a\in h\Z}e^{ib(x-a)}\psi\big((x-a)/h\big)
 \sum_{\kappa\in\Lambda}g_b(a,\kappa)e^{iy\kappa}\\
 &=\sum_b\sum_{a\in h\Z}
 \underbrace{e^{ib(x-a)}\psi\big((x-a)/h\big)f_b(a,y)}_{f_{T_{a,b}}(x,y)} .
\end{align*}
Only finitely many $b$ and $\kappa$ occur. The series in $a$ converges
in $L^2$ by the Fourier series construction. Each packet is Schwartz in
$x$ and a trigonometric polynomial in $y$. This proves \eqref{eq:sum}.

\medskip
\noindent\textit{Step 3. Spatio-temporal localisation.}
Write $U_\R(t)=e^{it\partial_x^2}$ and
$U_\T(t)=e^{it\partial_y^2}$. For a product $F(x,y)=F_1(x)F_2(y)$,
formula \eqref{eq:wave} gives
\[
 U(t)F(x,y)=(U_\R(t)F_1)(x)(U_\T(t)F_2)(y).
\]
For $T=T_{a,b}$ set $\Psi_T(x)=e^{ib(x-a)}\psi((x-a)/h)$.
Completing the square in the phase yields
\begin{align*}
 U_\R(t)\Psi_T(x)
 &=e^{ib(x-a)-itb^2}K_{t/h^2}\big((x-a-2bt)/h\big),\\
 K_\tau(w)&=\frac1{2\pi}\int_\R e^{iwu}e^{-i\tau u^2}
 \widehat\psi(u)\,du .
\end{align*}
Since $|t|\le R=h^2$, we have $|\tau|\le1$. All derivatives of
$e^{-i\tau u^2}\widehat\psi(u)$ are uniformly bounded and supported in
$[-1,1]$. Integration by parts $M$ times for $|w|\ge1$, and the
absolute integral bound otherwise, give
\[
 |K_\tau(w)|\le C_M(1+|w|)^{-M}.
\]
For the periodic factor, Cauchy--Schwarz and Plancherel give
\begin{align*}
 |U_\T(t)[f_b(a,\cdot)](y)|
 &\le \sum_{\kappa\in\Lambda,\ |\kappa|\le1/2}|g_b(a,\kappa)|\\
 &\lesssim h^{1/2}h^{-1/2}
 \Big(\sum_{\kappa\in\Lambda}\int_\R|\widehat f_b(\xi,\kappa)|^2
 \,d\xi\Big)^{1/2}
 \lesssim h^{-1/2}\|f\|_{L^2(X_R)} .
\end{align*}
Indeed, there are $O(h)$ modes, each supported in a $\xi$-interval
of length $2c/h$, and $\|f_b\|_2^2=h\sum_\kappa\int|\widehat f_b|^2$.
Combining the two factors gives
\[
 |U(t)f_T(x,y)|\lesssim_M h^{-1/2}
 \left(1+\frac{|x-a-2bt|}{h}\right)^{-M}\|f\|_2 .
\]
Outside $T^{(\delta)}$ in the time slab $|t|\le R$, the quotient
exceeds $R^\delta$. Taking $M\ge N/\delta$ proves \eqref{eq:decay}.
\end{proof}

\section{Wave packets on higher-dimensional waveguides}\label{sec:general}

We now decompose the initial datum in the periodic variables first.
Each Fourier coefficient is a function on $\R^n$, so we can use the
same Euclidean tubes for every periodic mode. The main point is to
control the sum over these modes without losing a power of $R$.

\subsection{Fourier coefficients in the periodic variables}
Let $R\ge1$, $h=R^{1/2}$ and $n,m\ge1$. We take
\[
 M_h=\R^n\times\T_h^m,\qquad Q_h=(-h/2,h/2]^m,\qquad
 \Lambda_h=\frac{2\pi}{h}\Z^m .
\]
Here $Q_h$ is a fundamental domain for the periodic factor. With the
phase $e^{iy\cdot k}$, the period $h$ gives the lattice $\Lambda_h$.
The choice of period $2\pi h$ in Section~\ref{sec:packets} instead gives
$h^{-1}\Z^m$. Both choices have frequency spacing comparable to $R^{-1/2}$.

For $f\in L^1(M_h)\cap L^2(M_h)$ define
\[
 \widehat f(\xi,k)=h^{-m}\int_{Q_h}\int_{\R^n}
 f(x,y)e^{-i(x\cdot\xi+y\cdot k)}\,dx\,dy,
 \qquad (\xi,k)\in\R^n\times\Lambda_h .
\]
By Plancherel this transform extends to $L^2(M_h)$. Fourier inversion
and the solution formula, interpreted in $L^2$ for general data, give
\begin{align*}
 f(x,y)&=\frac1{(2\pi)^n}\sum_{k\in\Lambda_h}\int_{\R^n}
 \widehat f(\xi,k)e^{i(x\cdot\xi+y\cdot k)}\,d\xi,\\
 U_h(t)f(x,y)&=\frac1{(2\pi)^n}\sum_{k\in\Lambda_h}\int_{\R^n}
 \widehat f(\xi,k)e^{i(x\cdot\xi+y\cdot k)-it(|\xi|^2+|k|^2)}\,d\xi ,
\end{align*}
where $U_h(t)=e^{it\Delta_{M_h}}$. For fixed $k$ write
\[
 g_k(\xi)=\widehat f(\xi,k),\qquad
 h_k(x)=\mathcal F_{\R^n}^{-1}g_k(x)
 =h^{-m}\int_{Q_h} f(x,y)e^{-iy\cdot k}\,dy .
\]
Thus $h_k$ is the $k$th Fourier coefficient of $f(x,\cdot)$, and
\begin{equation}\label{eq:mode-expansion}
 f(x,y)=\sum_{k\in\Lambda_h}h_k(x)e^{iy\cdot k}.
\end{equation}
For almost every $x$, Parseval's identity on $\T_h^m$ applies to
$f(x,\cdot)$. Integrating in $x$ and using Tonelli's theorem, we obtain
\begin{equation}\label{eq:mode-parseval}
 \sum_{k\in\Lambda_h}\|h_k\|_{L^2(\R^n)}^2
 =\int_{\R^n}\sum_{k\in\Lambda_h}|h_k(x)|^2\,dx
 =h^{-m}\|f\|_{L^2(M_h)}^2 .
\end{equation}
In particular, each $h_k$ belongs to $L^2(\R^n)$.

\subsection{A common family of tubes}
For $a\in h\Z^n$ and $b\in ch^{-1}\Z^n$, with $0<c<1/2$, set
\[
 T_{a,b}^{(\delta)}
 =\{(x,y,t)\in M_h\times\R: |t|\le R,\
 |x-a-2tb|\le hR^\delta\}.
\]
Let $\cT_n[R]$ denote the family of tubes $T=T_{a,b}^{(0)}$.
As before, $x(T)=a$ and $v(T)=2b$. The variable $y$ ranges over
the entire torus.

\begin{proof}[Proof of Theorem~\ref{lem:general-packets}]
\textit{Step 1. Euclidean decomposition of each mode.}
Only the modes in $K_h=\Lambda_h\cap[-1/2,1/2]^m$ occur in
\eqref{eq:mode-expansion}. For each such $k$,
$\supp\widehat h_k\subset[-1/2,1/2]^n$.
We use the Euclidean construction of Hickman
\cite[Lemma 4.15]{H}. Since our support condition is a cube,
we give the product construction explicitly.

Take the one-dimensional cutoffs from the proof of
Lemma~\ref{lem:packet} and define
\[
 \Phi(u)=\prod_{j=1}^n\widehat\phi(u_j),\qquad
 \psi_n(w)=\prod_{j=1}^n\psi(w_j),\qquad
 \widehat h_{k,b}(\xi)=\Phi(h(\xi-b))g_k(\xi).
\]
The partition of unity in each coordinate gives
$\sum_b\Phi(h(\xi-b))=1$, so $h_k=\sum_b h_{k,b}$.
Only finitely many $b$ contribute. On $b+[-\pi/h,\pi/h]^n$ the
Fourier series coefficient of $\widehat h_{k,b}$ at $a\in h\Z^n$ is
\[
 \left(\frac h{2\pi}\right)^n
 \int_{\R^n}\widehat h_{k,b}(\xi)e^{ia\cdot\xi}\,d\xi
 =h^n h_{k,b}(a).
\]
Multiplying the series by $\widehat\psi_n(h(\xi-b))$ and inverting
in $\xi$ cancels $h^n$ against the Jacobian $h^{-n}$. Hence
\[
 h_{k,b}(x)=\sum_{a\in h\Z^n}h_{k,b}(a)
 e^{ib\cdot(x-a)}\psi_n((x-a)/h)
 \quad\text{in } L^2(\R^n).
\]
Writing the packet with an $L^2$-normalised spatial scale, put
\[
 \psi_T(x)=h^{-n/2}e^{ib\cdot(x-a)}\psi_n((x-a)/h),\qquad
 h_{k,T}(x)=R^{n/4}h_{k,b}(a)\psi_T(x).
\]
This gives $h_k=\sum_T h_{k,T}$ with the same tube indices for all $k$.

\medskip
\noindent\textit{Step 2. Recombination of the periodic modes.}
Since $K_h$ is finite, we may interchange the sums in $L^2$ to obtain
\[
 f(x,y)=\sum_{k\in K_h}e^{iy\cdot k}\sum_T h_{k,T}(x)
 =\sum_T\underbrace{\sum_{k\in K_h}h_{k,T}(x)e^{iy\cdot k}}_{f_T(x,y)} .
\]
Every $f_T$ is Schwartz in $x$ and a trigonometric polynomial in $y$.
Unitarity gives the second identity in \eqref{eq:general-sum}.

\medskip
\noindent\textit{Step 3. The sum of the sampled coefficients.}
The Fourier support of $h_{k,b}$ lies in $b+[-c/h,c/h]^n$.
Fourier inversion and Cauchy--Schwarz on this cube give
\[
 |h_{k,b}(a)|\le (2\pi)^{-n}\|\widehat h_{k,b}\|_1
 \lesssim h^{-n/2}\|h_{k,b}\|_2
 \lesssim h^{-n/2}\|h_k\|_2 .
\]
There are at most $(1+h/(2\pi))^m$ elements of $K_h$.
A second application of Cauchy--Schwarz, now in $k$, gives
\begin{align}
 \sum_{k\in K_h}|h_{k,b}(a)|
 &\lesssim h^{-n/2}(\#K_h)^{1/2}
 \left(\sum_{k\in K_h}\|h_k\|_{L^2(\R^n)}^2\right)^{1/2}\notag\\
 &\lesssim h^{-n/2}h^{m/2}h^{-m/2}\|f\|_{L^2(M_h)}
 =R^{-n/4}\|f\|_{L^2(M_h)} .\label{eq:sample-sum}
\end{align}
The factor $h^{m/2}$ from counting modes cancels with the factor
$h^{-m/2}$ from \eqref{eq:mode-parseval}.

\medskip
\noindent\textit{Step 4. Spatio-temporal localisation.}
Since $e^{it\Delta_{\T_h^m}}e^{iy\cdot k}=e^{iy\cdot k-it|k|^2}$,
\[
 U_h(t)f_T(x,y)=R^{n/4}(e^{it\Delta_{\R^n}}\psi_T)(x)
 \sum_{k\in K_h} h_{k,b}(a)e^{iy\cdot k-it|k|^2}.
\]
Substitution of $u=h(\xi-b)$ in the Euclidean integral gives
\[
 (e^{it\Delta_{\R^n}}\psi_T)(x)
 =h^{-n/2}e^{ib\cdot(x-a)-it|b|^2}
 (e^{i(t/h^2)\Delta_{\R^n}}\psi_n)
 \left(\frac{x-a-2tb}{h}\right).
\]
For $|t|\le R$, the rescaled time satisfies $|t/h^2|\le1$.
The last factor is a product of the one-dimensional kernels from
Step 3 of Lemma~\ref{lem:packet}. Their uniform decay gives
\[
 R^{n/4}|(e^{it\Delta_{\R^n}}\psi_T)(x)|
 \lesssim_M (1+|x-a-2tb|/h)^{-M}.
\]
Combining this with \eqref{eq:sample-sum} proves \eqref{eq:general-decay}.
Outside the enlarged tube in the time slab, $|x-a-2tb|/h>R^\delta$.
Thus the bound is at most $C_M R^{-n/4-M\delta}\|f\|_2$.
Choosing an integer $M\ge N/\delta$ completes the proof.
\end{proof}

\section{Frequency caps and wave packets on the cylinder}\label{sec:cylinder}

\subsection{The frequency space of the waveguide}
In Sections~\ref{sec:cylinder}--\ref{sec:refined} let
\[
 M=\R\times(\R/2\pi L\Z),\qquad \Lambda_L=\R\times L^{-1}\Z,
 \qquad U=U_L=e^{it\Delta_M},\qquad L\ge1 .
\]
The frequency space $\Lambda_L$ consists of a continuous
frequency variable associated with the Euclidean direction
and a discrete frequency variable associated with the
periodic direction.
Thus $M$ is $M_{2\pi L}$ in the notation of Section~1. We write
$z=(x,y)$ with $x$ Euclidean and $y$ periodic, and use
\[
 d_L(z,z')^2=|x-x'|^2+\min_{\ell\in\Z}|y-y'+2\pi L\ell|^2.
\]
The space-time distance is the product distance with the time axis.
We denote its balls by $B_M^3$. In particular, when $R\le L$ the ball
$B_M^3(0,R)$ lifts isometrically to a Euclidean ball $B_R$ in $\R^3$.
For $\zeta=(\xi,k/L)$ the solution formula reads
\[
 U_Lf(z,t)=\frac1{2\pi}\sum_{k\in\Z}\int_\R
 e^{i(z\cdot\zeta-t|\zeta|^2)}\widehat f(\xi,k/L)\,d\xi .
\]
We use the sign of \eqref{eq:wave} throughout. Replacing $t$ by $-t$
reverses the velocities and gives the positive quadratic phase.

Assume $\supp\widehat f\subset[-1,1]^2\cap\Lambda_L$.
For $K\ge1$ take a boundedly overlapping cover $\mathcal T_{K^{-1}}$
of $[-1,1]^2$ by squares of side comparable to $K^{-1}$, with a
subordinate smooth nonnegative partition of unity $(\psi_\tau)_\tau$.
Set
\[
 \mathcal T_{K^{-1}}^L
 =\{\tau\in\mathcal T_{K^{-1}}:\tau\cap\Lambda_L\ne\varnothing\},
 \qquad
 \widehat f_\tau(\xi,k/L)=\psi_\tau(\xi,k/L)\widehat f(\xi,k/L).
\]
By inversion, Plancherel and $\sum_\tau|\psi_\tau|^2\asymp1$
on the given support,
\begin{equation}\label{eq:cap-split}
 f=\sum_{\tau\in\mathcal T_{K^{-1}}^L}f_\tau,\qquad
 \|f\|_2^2\asymp\sum_{\tau\in\mathcal T_{K^{-1}}^L}\|f_\tau\|_2^2 .
\end{equation}
For every $t$, $\mathcal F_z(U_L f_\tau)(\zeta,t)
=e^{-it|\zeta|^2}\widehat f_\tau(\zeta)$. The space-time Fourier
transform is therefore supported on the lifted cap
$\{(\zeta,-|\zeta|^2):\zeta\in\tau\cap\Lambda_L\}$.

\subsection{Narrow caps}
A unit normal to this paraboloid is
$G(\zeta)=(2\zeta,1)/\sqrt{1+4|\zeta|^2}$. For a plane
$V\in\mathrm{Gr}(2,\R^3)$ define
\[
 \mathcal T^L_{K^{-1}}(V)=
 \left\{\tau\in\mathcal T^L_{K^{-1}}:
 \inf_{\zeta\in\tau\cap\Lambda_L}
 |\sin\angle(G(\zeta),V)|\le C K^{-1}\right\}.
\]
Write $f_V=\sum_{\tau\in\mathcal T^L_{K^{-1}}(V)}f_\tau$.
By linearity $U_Lf_V$ is the sum of the corresponding $U_Lf_\tau$.
If $V^\perp$ is spanned by the unit vector $(a,b,c)$, the condition
amounts, up to fixed constants, to
\[
 \inf_{(\xi,k/L)\in\tau\cap\Lambda_L}|2a\xi+2bk/L+c|
 \lesssim K^{-1}.
\]
For large $K$, a nonempty family requires $\sqrt{a^2+b^2}\gtrsim1$,
since the frequencies stay bounded. Hence the narrow caps lie within
$O(K^{-1})$ of the line $a\xi+b\eta=-c/2$.

\subsection{Physical localisation}
The splitting \eqref{eq:cap-split} specifies a frequency but no initial
position. Write $\zeta=\zeta_\tau+\omega$, where $\zeta_\tau$ is the
geometric centre of $\tau$ and $|\omega|\lesssim K^{-1}$. Then
\[
 z\cdot\zeta-t|\zeta|^2
 =z\cdot\zeta_\tau-t|\zeta_\tau|^2+
 (z-2t\zeta_\tau)\cdot\omega-t|\omega|^2 .
\]
The last term stays bounded for $|t|\le K^2$. A packet initially
concentrated near $v=(v_1,v_2)$ at scale $K$ therefore travels in
\[
 T_{\tau,v}=\{(z,t):d_L(z,v+2t\zeta_\tau)\le CK,\ |t|\le K^2\}.
\]
Equivalently, for $\zeta_\tau=(\xi_\tau,\eta_\tau)$ we require
$|x-v_1-2t\xi_\tau|\lesssim K$ and
$\operatorname{dist}(y-v_2-2t\eta_\tau,2\pi L\Z)\lesssim K$.
Take a smooth partition $(\chi_v)_{v\in\mathcal V_K}$ on a $K$-net
in $M$ and a smooth multiplier $P_\tau$ equal to one on $\tau$
and supported in a fixed enlargement. Then
\[
 f_{\tau,v}=P_\tau(\chi_v f_\tau),\qquad
 f=\sum_{\tau\in\mathcal T_{K^{-1}}^L}\sum_{v\in\mathcal V_K} f_{\tau,v}.
\]
Indeed, $\sum_vP_\tau(\chi_v f_\tau)=P_\tau f_\tau=f_\tau$ in $L^2$.
The multiplier restores frequency localisation after the spatial
cutoff. We quantify the resulting decay in the next section.

\section{Pseudolocality on the waveguide}\label{sec:pseudo}
Fix $0<\delta<1/2$ and suppose
\[
 1\le R\le L,\qquad 1\le K\le R^{1/2-\delta},
 \qquad h=R^{1/2},\quad w=R/K .
\]
Fix a cap $\tau$ of radius comparable to $K^{-1}$ and decompose
$f_\tau=\sum_\theta f_\theta$ using a boundedly overlapping
$h^{-1}$-scale partition on its support. There are
$O((h/K)^2)$ such caps. The centres $\zeta_\theta$ can be taken
in the ambient plane, since only the multiplier values on $\Lambda_L$
are used. In particular $v_\theta=2\zeta_\theta$ and
$v_\tau=2\zeta_\tau$ satisfy $|v_\theta-v_\tau|\lesssim K^{-1}$.

\subsection{Tubes and strips}
Let $\mathcal V_h$ be a maximal $h$-separated set in $M$ with smooth
partition $(\chi_v)_v$ supported on balls of radius $2h$ and with
bounded overlap. Choose $P_\theta$ with symbol
$q_\theta(\zeta)=q(h(\zeta-\zeta_\theta))$ for a fixed smooth compactly
supported $q$ equal to one on the rescaled caps. Put
\[
 f_T=P_\theta(\chi_v f_\theta),\qquad
 T=\{(z,t): |t|\le R,\ d_L(z,v+tv_\theta)\le h\}.
\]
We regard the tubes as indexed by $(\theta,v)$. In particular,
\begin{equation}\label{eq:project-back}
 f_\tau=\sum_\theta P_\theta f_\theta
 =\sum_{\theta,v}P_\theta(\chi_v f_\theta),\qquad
 \sum_{\theta,v}\|\chi_v f_\theta\|_2^2\lesssim\|f_\tau\|_2^2 .
\end{equation}
The first identity follows from the two partitions. The inequality
uses bounded overlap first in space and then in frequency.

With centres $z_S$ in a maximal $w$-separated set, define
\[
 S=\{(z,t): |t|\le R,\ d_L(z,z_S+tv_\tau)\le w\},
 \qquad
 \overline S=\{(z,t): |t|\le R,\ d_L(z,z_S+tv_\tau)\le C_0w\}.
\]
Assign each tube to one strip it meets, resolving ties once and for all.
The strips cover the slab, so this partitions the tubes into families
$\mathcal T_S$. Put $f_S=\sum_{T\in\mathcal T_S}f_T$.
These sums converge in $L^2$ by bounded overlap of the spatial cutoffs
and the finiteness of the frequency partition. Thus $f_\tau=\sum_S f_S$.

\begin{figure}[htbp]
\centering
\begin{tikzpicture}[>=stealth,font=\small,x=1cm,y=.86cm]
\fill[blue!6] (-3,-2)--(.4,-2)--(3,2)--(-.4,2)--cycle;
\foreach \u in {-3,.4}{\draw[blue!60!black,thick] (\u,-2)--(\u+2.6,2);}
\draw[->] (-4.4,0)--(4.6,0) node[right]{$z$};
\draw[->] (-3.8,-2.35)--(-3.8,2.65) node[above]{$t$};
\foreach \u in {-2,2}{\draw[magenta!65!black,<->] (-3.55,\u)--(3.8,\u);
\node[left] at (-3.8,\u) {\ifnum\u=2 $R$\else $-R$\fi};}
\draw[densely dashed] (-1.3,-2)--(1.3,2) node[above left]{$z_S+tv_\tau$};
\filldraw[fill=cyan!25,draw=blue!65!black,thick] (-.72,-2)--(-.12,-2)--(1.98,2)--(1.38,2)--cycle;
\draw[blue!65!black,->] (-.42,-2)--(1.86,2.65) node[right]{$v+tv_\theta$};
\fill (.63,0) circle(2pt) node[below right]{$v$};
\draw[<->] (-1.7,-.12)--(0,-.12) node[midway,below]{$R/K$};
\draw[<-] (1.52,1.15)--(3.35,1.15) node[right]{$T$};
\node at (-1.45,-1.27){$S$};
\end{tikzpicture}
\caption{A spatial projection of a tube of radius $\sqrt R$ inside
a strip. The velocity difference produces a displacement of order at
most $R/K$ on the time slab.}\label{fig:strip}
\end{figure}
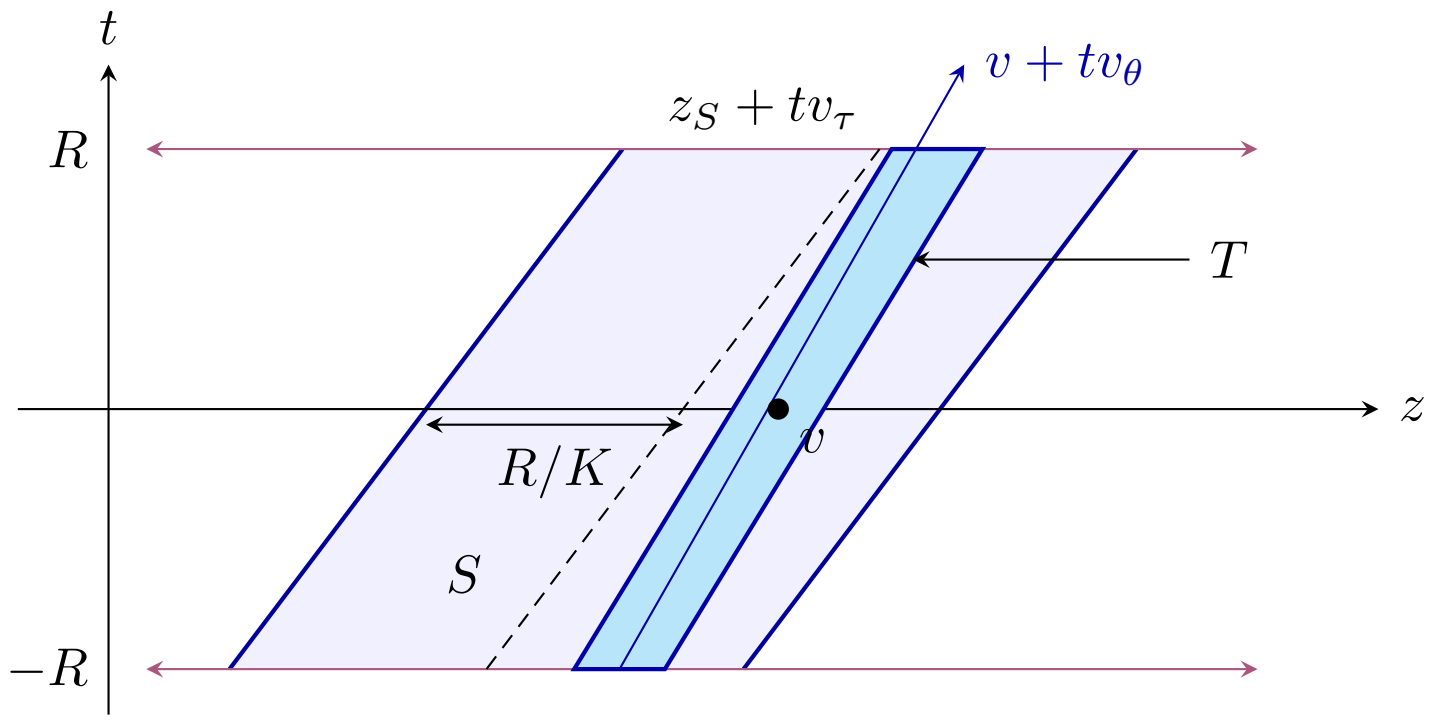

\begin{lemma}[Pseudolocality]\label{lem:pseudo}
For sufficiently large fixed $C_0$, every $N>0$ and $|t|\le R$,
\begin{equation}\label{eq:tails}
 \sum_S {\bf1}_{\overline S^{\,c}}(z,t)|U_L f_S(z,t)|
 \lesssim_{\delta,N} R^{-N}\|f_\tau\|_{L^2(M)} .
\end{equation}
In particular,
\[
 |U_L f_\tau(z,t)|\le
 \sum_S{\bf1}_{\overline S}(z,t)|U_L f_S(z,t)|
 +C_{\delta,N}R^{-N}\|f_\tau\|_2 .
\]
The constants are independent of $L,R,K$ and $\tau$.
\end{lemma}

\begin{proof}
If $(z',t')\in T\cap S$, the triangle inequality gives
\[
 d_L(v,z_S)\le h+w+|t'|\,|v_\theta-v_\tau|\lesssim w .
\]
Consequently $d_L(v+tv_\theta,z_S+tv_\tau)\lesssim w$ for $|t|\le R$.
Since $w\ge hR^\delta$, choosing $C_0$ sufficiently large gives
$T^{(\delta)}\subset\overline S$, where the enlarged tube has radius
$hR^\delta$. Outside $\overline S$ in this slab we have
$d_L(z,v+tv_\theta)\gtrsim w$.

To estimate the tails consider the Euclidean kernel of the localised
propagator. Substitution of $\zeta=\zeta_\theta+h^{-1}\omega$ gives
\begin{align*}
 H_\theta(z,t)
 &=\frac1{(2\pi)^2}\int_{\R^2}
 e^{i(z\cdot\zeta-t|\zeta|^2)}q_\theta(\zeta)\,d\zeta\\
 &=\frac{e^{i(z\cdot\zeta_\theta-t|\zeta_\theta|^2)}}{(2\pi)^2h^2}
 \int_{\R^2}e^{i(z-tv_\theta)\cdot\omega/h}
 e^{-it|\omega|^2/h^2}q(\omega)\,d\omega .
\end{align*}
The amplitude has uniformly bounded derivatives since $|t|\le h^2$.
Integration by parts gives
$|H_\theta(z,t)|\lesssim_A h^{-2}(1+|z-tv_\theta|/h)^{-A}$.
By Poisson summation the waveguide kernel is
\[
 H_\theta^L(x,y,t)=\sum_{\ell\in\Z}H_\theta(x,y+2\pi L\ell,t).
\]
Choose the nearest periodic representative of $z-tv_\theta$.
The other translates, indexed relative to that representative, have
length at least a constant times
$d_L(z,tv_\theta)+L|\ell|$. Applying the preceding bound with
$A=M_0+2$ and summing $(1+L|\ell|/h)^{-2}$, using $h\le L$, yields
\[
 |H_\theta^L(z,t)|\lesssim_{M_0}
 h^{-2}(1+d_L(z,tv_\theta)/h)^{-M_0}.
\]
Cauchy--Schwarz on the support of $\chi_v$, of area $O(h^2)$, now gives
\begin{equation}\label{eq:tube-bound}
 |U_L f_T(z,t)|\lesssim_{M_0}
 h^{-1}(1+D_{\theta,v})^{-M_0}\|\chi_v f_\theta\|_2,
 \qquad D_{\theta,v}=d_L(z,v+tv_\theta)/h .
\end{equation}

For fixed $\theta$ the translated net is still $h$-separated.
The balls of radius $h/3$ about its points are disjoint and each has
area comparable to $h^2$. A ball of radius $2^jh$ in $M$ has area at
most $C2^{2j}h^2$, even if it wraps around the circle. Counting in
successive annuli proves the uniform bound
\[
 \sum_v(1+D_{\theta,v})^{-8}
 \lesssim 1+\sum_{j\ge0}2^{2j}2^{-8j}\lesssim1 .
\]
Use \eqref{eq:tube-bound} with $M_0=A+4$ and extract $R^{-A\delta}$
outside $\overline S$. By Cauchy--Schwarz and \eqref{eq:project-back},
\begin{align*}
 \sum_S{\bf1}_{\overline S^{\,c}}|U_L f_S|
 &\lesssim_A h^{-1}R^{-A\delta}
 \Big(\sum_{\theta,v}(1+D_{\theta,v})^{-8}\Big)^{1/2}
 \Big(\sum_{\theta,v}\|\chi_v f_\theta\|_2^2\Big)^{1/2}\\
 &\lesssim_A h^{-1}R^{-A\delta}(R/K^2)^{1/2}\|f_\tau\|_2
 \le C_A R^{-A\delta}\|f_\tau\|_2 .
\end{align*}
Choose $A\ge N/\delta$. This proves the summable error estimate and,
by the triangle inequality, the assertion for $f_\tau$.
\end{proof}

\section{Rescaling, decoupling and Euclidean localisation}\label{sec:transfer}
\subsection{Parabolic rescaling}
The centre $\zeta_\tau=(\xi_\tau,\eta_\tau)$ need not belong to the
mixed frequency space. Choose $k_\tau\in\Z$ nearest to $L\eta_\tau$ and put
$\zeta_\tau^*=(\xi_\tau,k_\tau/L)$. For $|t|\le R$ we have
\[
 |\zeta_\tau-\zeta_\tau^*|\le(2L)^{-1}\le(2K)^{-1},\qquad
 |t|\,|v_\tau-2\zeta_\tau^*|\le R/L\le R/K .
\]
Let $\widetilde L=L/K$, $\widetilde R=C_*R/K^2$ and
$\widetilde M=\R\times(\R/2\pi\widetilde L\Z)$. For a strip $S$ set
\[
 A_S(z,t)=\left(\frac{z-z_S-2t\zeta_\tau^*}{K},\frac{t}{K^2}\right).
\]
This map sends $M\times\R$ bijectively onto $\widetilde M\times\R$.

\begin{lemma}[Parabolic rescaling]\label{lem:parabolic}
Under the scale assumptions of Section~\ref{sec:pseudo}, suppose
$\supp\widehat f_S\subset B^2(\zeta_\tau^*,K^{-1})\cap\Lambda_L$.
There is a function $\widetilde f_S$ on $\widetilde M$ with
\[
 \|\widetilde f_S\|_{L^2(\widetilde M)}=\|f_S\|_{L^2(M)},\qquad
 \supp\widehat{\widetilde f_S}\subset B^2(0,1)\cap\Lambda_{\widetilde L}.
\]
For $1\le p\le\infty$ and every measurable space-time set $E$,
\begin{equation}\label{eq:parabolic}
 \|U_L f_S\|_{L^p(E)}
 =K^{4/p-1}\|U_{\widetilde L}\widetilde f_S\|_{L^p(A_S E)} .
\end{equation}
In particular, for sufficiently large fixed $C_*$,
\[
 \|U_L f_S\|_{L^6(\overline S)}
 \le K^{-1/3}\|U_{\widetilde L}\widetilde f_S\|_{L^6(B_{\widetilde R})},
\]
where the right-hand side uses the periodic lift to the covering space.
\end{lemma}
\begin{proof}
Define
$\widetilde f_S(Z)=K e^{-iKZ\cdot\zeta_\tau^*} f_S(z_S+KZ)$.
Replacing $Z$ by $Z+(0,2\pi\widetilde L)$ changes the exponential by
$e^{-2\pi i k_\tau}=1$ and translates $f_S$ by one period.
Changing variables $z=z_S+KZ$ proves the isometry. The frequency map is
$\zeta\mapsto K(\zeta-\zeta_\tau^*)$, with periodic component
$(k-k_\tau)/\widetilde L$. Expanding the quadratic phase gives
\[
 U_L f_S(z,t)=K^{-1}e^{i\Phi_S(z,t)}
 (U_{\widetilde L}\widetilde f_S)(A_S(z,t)),\qquad
 \Phi_S=(z-z_S)\cdot\zeta_\tau^*-t|\zeta_\tau^*|^2 .
\]
The space-time Jacobian of $A_S$ is $K^{-4}$, proving
\eqref{eq:parabolic}. On $\overline S$ the rescaled spatial distance
to the origin is at most $(C_0+1)R/K^2$ and the new time has modulus
at most $R/K^2$. Taking the nearest periodic representative gives the
asserted ball bound. If the preceding construction enlarges the cap
to radius $C/K$, the same calculation gives rescaled support in $B^2(0,C)$.
\end{proof}

\subsection{Decoupling near a subspace}\label{sec:decoupling}
Here we allow $D=n+m$ spatial dimensions. On
$\R^n\times(\R/2\pi L\Z)^m$ write $\zeta=(\xi,\nu)$ and
\[
 Ef(x,y,t)=(2\pi)^{-n}\sum_{\nu\in L^{-1}\Z^m}
 \int_{\R^n}e^{i(x\cdot\xi+y\cdot\nu-t|\zeta|^2)}
 \widehat f(\xi,\nu)\,d\xi .
\]
Use the periodic lift in all Euclidean cube norms. Suppose
$\widehat f$ is supported in $[-1,1]^D$ on this mixed frequency space.
As in Section~\ref{sec:cylinder}, decompose into $K^{-1}$-caps,
and write $\mathcal T_{K^{-1}}^L(V)$ for the caps whose lattice
normals make angle $O(K^{-1})$ with a $d$-dimensional subspace
$V\subset\R^{D+1}$. For a cube $Q$ of side $K^2$ and centre $c_Q$ put
$w_Q(X)=(1+|X-c_Q|/K^2)^{-A}$, where $A$ is any fixed sufficiently large exponent. Constants may depend on $A$.

\begin{lemma}[Narrow decoupling]\label{lem:narrow}
For $1\le d\le D+1$, $2\le q\le 2(d+1)/(d-1)$, $K\ge1$ and
$\varepsilon>0$,
\begin{equation}\label{eq:narrow}
 \|Ef_V\|_{L^q(Q)}
 \lesssim_\varepsilon K^\varepsilon
 \left(\sum_{\tau\in\mathcal T^L_{K^{-1}}(V)}
 \|Ef_\tau\|_{L^q(w_Q)}^2\right)^{1/2}.
\end{equation}
The upper endpoint is $\infty$ for $d=1$. In particular $D=d=2$
allows $q=6$.
\end{lemma}

\begin{proof}
We pass from the Euclidean decoupling theorem of Bourgain and Demeter~\cite{BD}
in the form of \cite[Theorem 6.5]{H} to the mixed frequency space.
Choose $\eta\in C_c^\infty(B^m(0,1))$, $\eta\ge0$, $\int\eta=1$, and
$\eta_s(u)=s^{-m}\eta(u/s)$ with $0<s<\min(L^{-1},K^{-1})/10$.
For each selected cap form the Euclidean density
\[
 F_{\tau,s}(\xi,\eta')=(2\pi)^{-n}
 \sum_{\nu\in L^{-1}\Z^m}\widehat f_\tau(\xi,\nu)\eta_s(\eta'-\nu).
\]
Let $\mathcal E$ denote integration against the Euclidean phase above
with Lebesgue measure $d\xi\,d\eta'$. The support remains in a fixed
enlargement of $\tau$ and the normal changes by $O(s)$.

\begin{figure}[htbp]
\centering
\begin{tikzpicture}[>=stealth,font=\small,scale=.9]
\foreach \x in {0,7}{
\begin{scope}[xshift=\x cm]
\draw[->](-2.55,0)--(2.65,0) node[right]{$\xi$};
\draw[->](0,-1.8)--(0,1.9) node[above]{$\eta'$};
\draw[gray](-2,-1.48) rectangle (2,1.48);
\foreach \j in {-2,-1,0,1,2}{
\ifnum\x=7 \fill[cyan!22] (-2,.58*\j-.10) rectangle (2,.58*\j+.10);\fi
\draw[blue!65!black,thick] (-2,.58*\j)--(2,.58*\j);}
\end{scope}}
\draw[<->](2.18,.58)--(2.18,1.16) node[midway,right]{$L^{-1}$};
\draw[->,thick](3.15,-.35)--(4.18,-.35) node[midway,above]{$\eta_s$};
\draw[->](9.75,1.7) node[above]{$2s$}--(8.7,1.25);
\node at (0,-2.1){Mixed frequencies};
\node at (7,-2.1){Thickened frequencies};
\end{tikzpicture}
\caption{Mollification in the periodic frequency variable. For $L=K$
the rows have spacing $K^{-1}$.}\label{fig:thickening}
\end{figure}
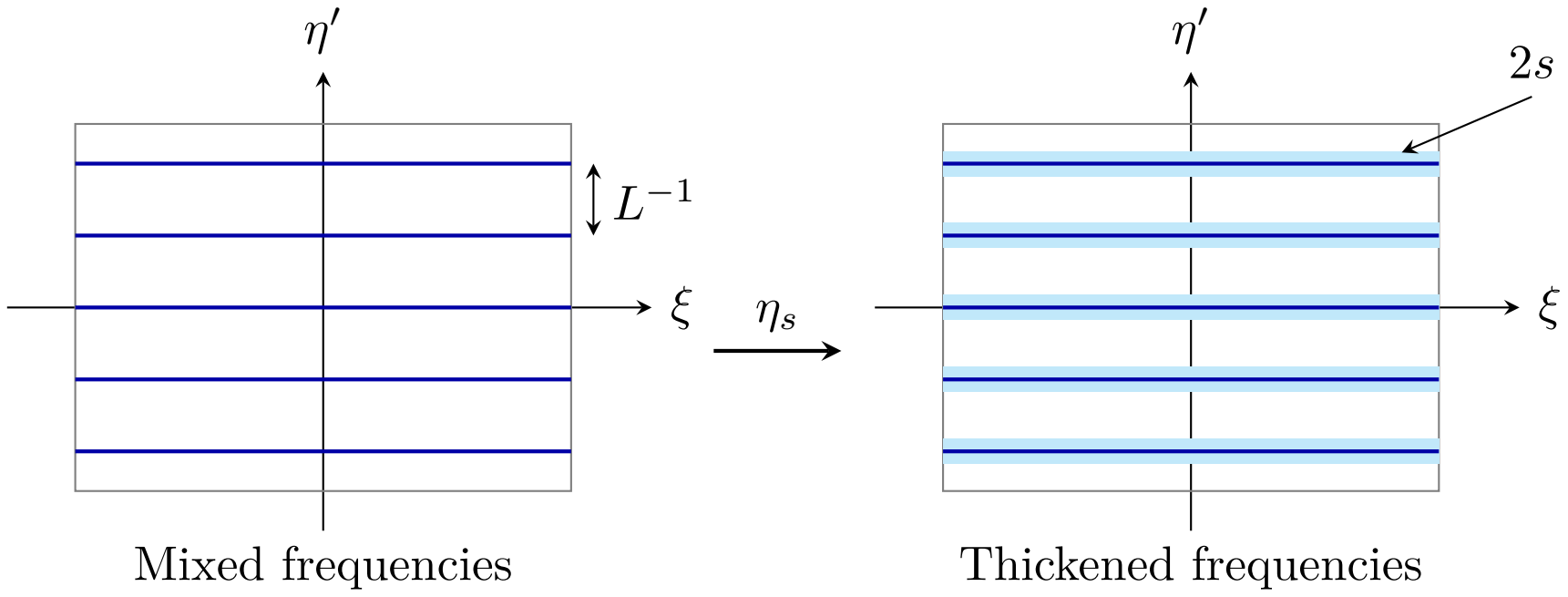

We apply the Euclidean decoupling inequality to
$\sum_\tau F_{\tau,s}$. Since the enlarged caps have
uniformly bounded overlap, they can be partitioned into
finitely many families of pairwise disjoint caps.
Applying the decoupling inequality to each family
separately gives

\[
 \left\|\sum_\tau\mathcal E F_{\tau,s}\right\|_{L^q(Q)}
 \lesssim_\varepsilon K^\varepsilon
 \left(\sum_\tau\|\mathcal E F_{\tau,s}\|_{L^q(w_Q)}^2\right)^{1/2}.
\]
For each $\nu$, substitution $\eta'=\nu+su$ produces the extra factor
\[
 \int_{\R^m}\eta(u)e^{i(sy\cdot u-2st\nu\cdot u-ts^2|u|^2)}\,du
 \longrightarrow 1 .
\]
Its modulus is bounded by one. Thus $\mathcal E F_{\tau,s}\to Ef_\tau$
pointwise, with the uniform majorant
$(2\pi)^{-n}\sum_\nu\int|\widehat f_\tau(\xi,\nu)|\,d\xi<\infty$.
The weight $w_Q$ is integrable and only finitely many caps occur.
Dominated convergence proves \eqref{eq:narrow} for finite $q$.
For $d=1$ the normal condition restricts the bounded frequency region
to $O(1)$ caps since $G$ has a Lipschitz inverse there and its last
coordinate is bounded below. The triangle inequality gives $q=\infty$.
\end{proof}

\subsection{Quantitative Euclidean localisation}
For $S\subset\R^2$ write $N_\sigma(S)=\{\zeta:\operatorname{dist}
(\zeta,S)<\sigma\}$. We use $U_{\R^2}=e^{it\Delta_{\R^2}}$.
Unlike the limiting argument in Section~\ref{sec:decoupling}, we now
need Euclidean data whose $L^2$ norm stays uniformly bounded.

\begin{lemma}\label{lem:transfer}
Let $1\le R\le L$, $0<\gamma<1/2$, $1\le K\le R^\gamma$ and
$\sigma=c_0K^{-2}$ with $0<c_0<1/4$ fixed. If
$\supp\widehat f\subset S\subset B^2(0,1)\cap\Lambda_L$,
there exists $g\in L^2(\R^2)$ such that
\[
 \|g\|_2\lesssim\|f\|_{L^2(M)},\qquad
 \supp\widehat g\subset N_\sigma(S),
\]
and, for every $N>0$,
\begin{equation}\label{eq:transfer}
 \|U_L f-U_{\R^2}g\|_{L^\infty(B_R)}
 \lesssim_{N,\gamma,c_0}R^{-N}\|f\|_{L^2(M)} .
\end{equation}
\end{lemma}

\begin{proof}
Let $f^{\rm per}$ be the periodic lift of $f$ to $\R^2$.
Choose $0\le\chi\le1$ smooth, equal to one on $[-8,8]$ and supported in
$[-16,16]$. Set $\chi_R(y)=\chi(y/R)$ in the \emph{periodic} variable.
Choose $0\le a_\sigma\le1$ equal to one on a neighbourhood of $S$,
supported in $N_\sigma(S)$, with
$|\partial^\beta a_\sigma|\lesssim_\beta\sigma^{-|\beta|}$.
For example convolve $\mathbf1_{N_{\sigma/2}(S)}$ with a smooth
probability density supported in $B^2(0,\sigma/4)$. Define
\[
 g=a_\sigma(D)(\chi_R f^{\rm per}).
\]
Since $R\le L$, the interval $[-16R,16R]$ meets only a bounded number
of periods. Plancherel gives
$\|g\|_2\le\|\chi_R f^{\rm per}\|_2\lesssim\|f\|_{L^2(M)}$,
and the support follows from the multiplier. The identity
$a_\sigma(D)f^{\rm per}=f^{\rm per}$ in tempered distributions gives
\begin{equation}\label{eq:far}
 U_L f-U_{\R^2}g
 =U_{\R^2}a_\sigma(D)((1-\chi_R)f^{\rm per}).
\end{equation}

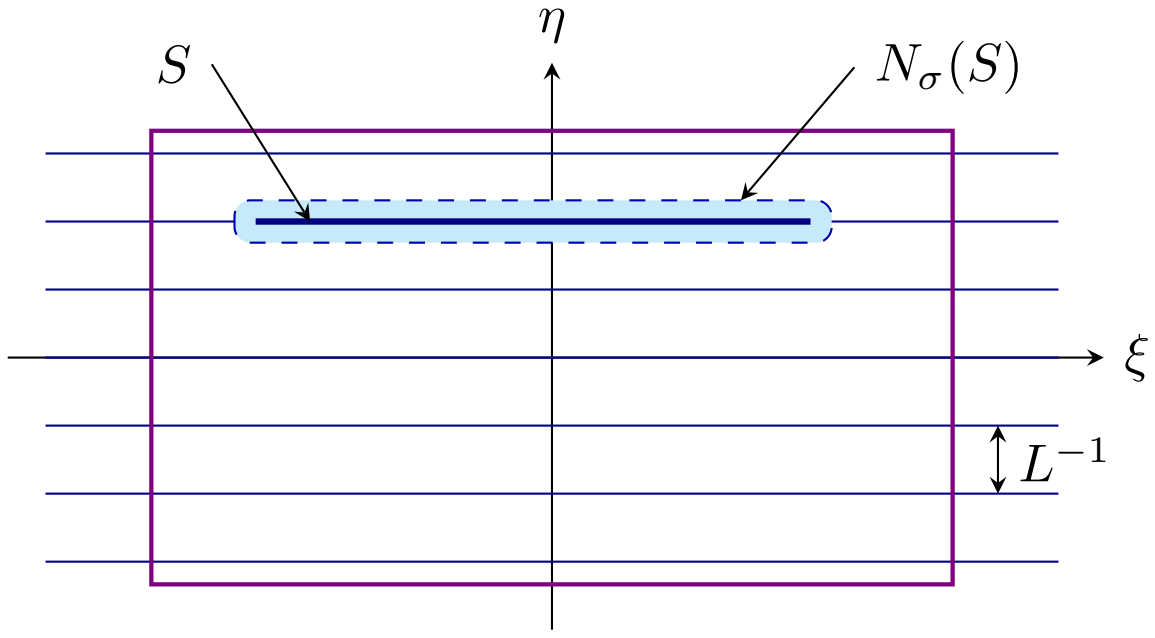
\begin{figure}[htbp]
\centering
\begin{tikzpicture}[>=stealth,font=\small]
\draw[->](-3.6,0)--(3.65,0) node[right]{$\xi$};
\draw[->](0,-1.8)--(0,1.95) node[above]{$\eta$};
\foreach \j in {-3,...,3}{\draw[blue!55!black,thin](-3.35,.45*\j)--(3.35,.45*\j);}
\draw[violet,thick](-2.65,-1.5)rectangle(2.65,1.5);
\filldraw[fill=cyan!20,draw=blue!70!black,dashed,rounded corners=3pt]
(-2.1,.76)rectangle(1.85,1.04);
\draw[very thick,blue!50!black](-1.96,.9)--(1.71,.9);
\draw[<->](2.95,-.9)--(2.95,-.45) node[midway,right]{$L^{-1}$};
\draw[<-] (1.25,1.04)--(2,1.92) node[right]{$N_\sigma(S)$};
\draw[<-] (-1.6,.9)--(-2.25,1.94) node[left]{$S$};
\end{tikzpicture}
\caption{A single frequency segment and its Euclidean neighbourhood.
The cutoff is constructed around the actual support, which may occupy
several rows.}\label{fig:localisation}
\end{figure}

Taking the Fourier transform in $x$ only, put
$F(\xi,y')=\sum_k e^{iy'k/L}\widehat f(\xi,k/L)$.
The kernel acting on the second variable is
\[
 H_\sigma(u,\xi,t)=\frac1{2\pi}\int_\R
 e^{i(u\eta-t\eta^2)}a_\sigma(\xi,\eta)\,d\eta,\qquad u=y-y'.
\]
For $(x,y,t)\in B_R$ and $|y'|\ge8R$ we have $|u|\ge7R$.
On the amplitude support $|\eta|\le2$, so
$|u-2t\eta|\ge |u|-4R\ge3|u|/7$.
Repeated integration by parts using
$[i(u-2t\eta)]^{-1}\partial_\eta$ yields
$|H_\sigma(u,\xi,t)|\lesssim_A\sigma^{-A}|u|^{-A}$ for integers $A\ge1$.
Each differentiation of a reciprocal phase derivative introduces a
bounded factor of order $|t|/|u|$, and each derivative of the cutoff
introduces a factor of at most $C\sigma^{-1}$.

By Cauchy--Schwarz and our Fourier normalisation,
\[
 \sup_{y'}\int_\R|F(\xi,y')|\,d\xi
 \le\sum_{|k|\le L}\int_{-1}^1|\widehat f(\xi,k/L)|\,d\xi
 \lesssim L^{1/2}
 \left(\sum_k\int_\R|\widehat f(\xi,k/L)|^2\,d\xi\right)^{1/2}
 =O(\|f\|_2).
\]
Consequently the absolute value of \eqref{eq:far} on $B_R$ is bounded by
\[
 C_A\sigma^{-A}\|f\|_2\int_{|y'|\ge8R}|y-y'|^{-A}\,dy'
 \lesssim_{A,c_0}R(K^2/R)^A\|f\|_2
 \le C_{A,c_0}R^{1-A(1-2\gamma)}\|f\|_2 .
\]
Taking $A>(N+1)/(1-2\gamma)$ proves \eqref{eq:transfer}.
\end{proof}

\subsection{Multilinear Strichartz estimates}
\begin{proof}[Proof of Theorem~\ref{thm:trilinear}]
Apply Lemma~\ref{lem:transfer} to each $f_j$ with
$\sigma=c_0K^{-2}$. On bounded frequency sets the determinant of the
three normals is Lipschitz in its entries. For sufficiently small $c_0$,
the determinant remains at least $K^{-2}/2$ on the product of the
three $\sigma$-neighbourhoods. This argument also covers supports
meeting a cap boundary.

\begin{figure}[htbp]
\centering
\begin{tikzpicture}[>=stealth,font=\small]
\begin{scope}[xshift=-2.6cm]
\foreach \j in {-3,...,3}{\draw[blue!55!black,->](-2.55,.55*\j)--(2.55,.55*\j);}
\draw[thick] (0,0) circle(1.93);
\foreach \j/\l/\r in {-2/-.95/.55,-1/-.40/1.25,0/-1.44/.4,1/-.85/1.23,2/-.38/.74}{
\filldraw[fill=magenta!10,draw=magenta!70!black,dashed,rounded corners=2pt]
(\l-.1,.55*\j-.1)rectangle(\r+.1,.55*\j+.1);
\draw[violet,very thick](\l,.55*\j)--(\r,.55*\j);}
\draw[<->](2.77,-1.93)--(2.77,1.93) node[midway,right]{$\asymp K^{-1}$};
\draw[<->](-2.17,.55)--(-2.17,1.1)node[midway,left]{$L^{-1}$};
\node at (0,2.25){$\tau_j$};
\draw[<-](-.68,-1.1)--(-1.65,-2.12) node[below]{$S_j$};
\end{scope}
\begin{scope}[xshift=3.85cm]
\filldraw[draw=magenta!70!black,dashed,fill=magenta!8,rounded corners=4pt]
(-1.72,-.36)rectangle(1.72,.36);
\draw[violet,very thick](-1.46,0)--(1.46,0);
\foreach \x in {-1.1,-.55,0,.55,1.1}{\draw[gray,thin](\x,-.36)--(\x,.36);}
\draw[<->](1.98,0)--(1.98,.36)node[midway,right]{$\sigma$};
\draw[<-](.27,-.3)--(.86,-1.15)node[below]{$\theta_{j,\nu}$};
\node at (0,1.02){Enlarged segment};
\end{scope}
\end{tikzpicture}
\caption{The mixed support $S_j$ is thickened by $\sigma=c_0K^{-2}$.
The right panel displays the subdivision at this smaller scale.}
\end{figure}
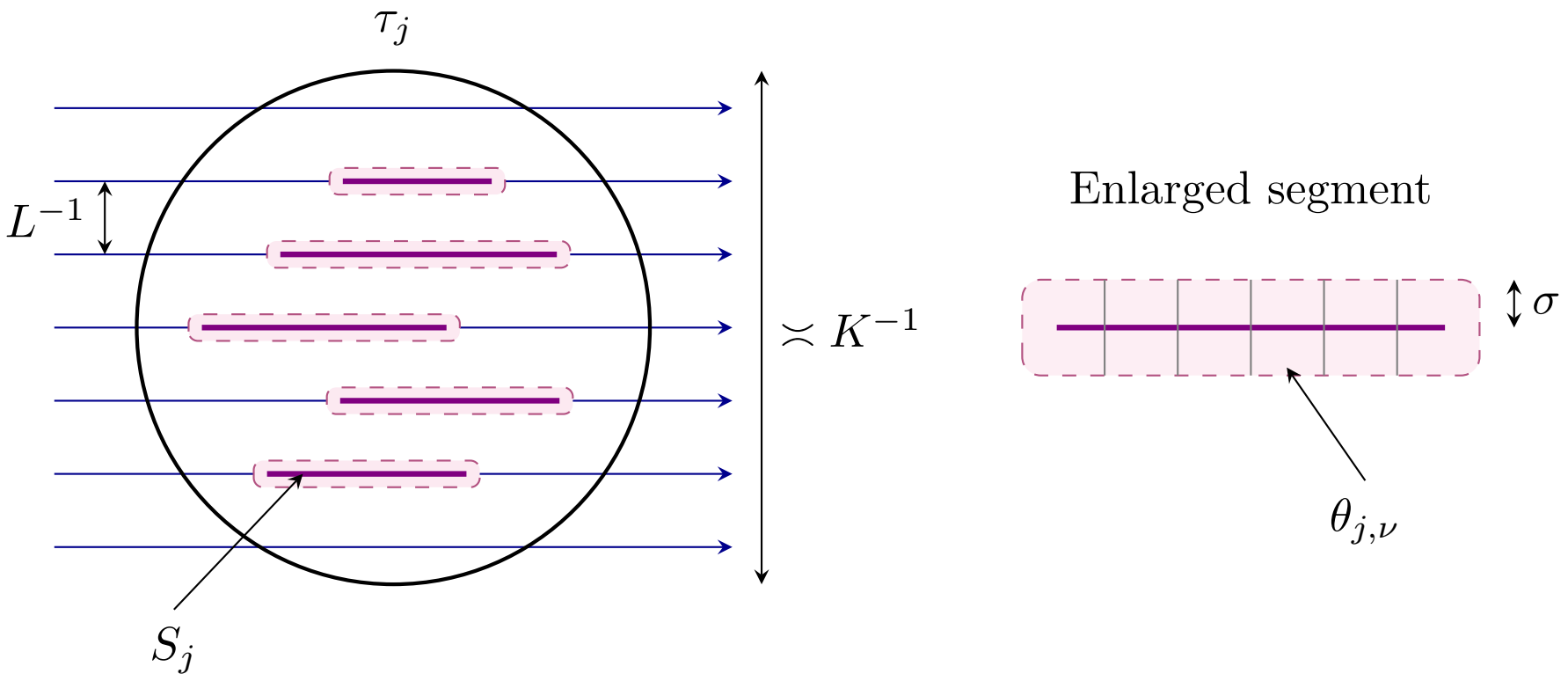

Write $g_j=\sum_{\nu\in A_j}g_{j,\nu}$ for the Euclidean data given
by the lemma, using disjoint frequency squares of side comparable to
$\sigma$ meeting $\supp\widehat g_j$. Since these supports lie in balls
of radius $O(K^{-1})$, we have $\#A_j\lesssim K^2$ and
$\sum_\nu\|g_{j,\nu}\|_2^2=\|g_j\|_2^2$. We may take $c_0$ small enough
for transversality to persist on fixed enlargements of the squares.
The Euclidean multilinear restriction estimate of Bennett, Carbery
and Tao~\cite{BCT}, in the form of \cite[Theorem~5.5]{H}, at reciprocal cap scale
comparable to $K^2$, yields
\[
 \left\|\prod_{j=1}^3 |U_{\R^2}g_{j,\nu_j}|^{1/3}\right\|_{L^3(B_R)}
 \lesssim_\varepsilon K^{2E_0}R^\varepsilon
 \prod_{j=1}^3\|g_{j,\nu_j}\|_2^{1/3}.
\]
Here a fixed dilation accommodates the frequency ball of radius two.
Cubing, summing over the triples and taking a cube root gives
\[
 \left\|\prod_j |U_{\R^2}g_j|^{1/3}\right\|_{L^3(B_R)}
 \lesssim_\varepsilon K^{2E_0}R^\varepsilon
 \prod_j\left(\sum_{\nu\in A_j}\|g_{j,\nu}\|_2\right)^{1/3}.
\]
Each inner sum is at most $(\#A_j)^{1/2}\|g_j\|_2\lesssim K\|f_j\|_2$.
This proves the Euclidean estimate with $E=2E_0+1$.

Put $u_j=U_L f_j$ and $v_j=U_{\R^2}g_j$. The unit frequency bounds
and Plancherel give $\|u_j\|_\infty+\|v_j\|_\infty\lesssim\|f_j\|_2$.
In the identity
\[
 u_1u_2u_3-v_1v_2v_3=(u_1-v_1)u_2u_3+
 v_1(u_2-v_2)u_3+v_1v_2(u_3-v_3)
\]
each term contains one error from \eqref{eq:transfer}. Thus
\[
 \int_{B_R}|u_1u_2u_3|
 \le\int_{B_R}|v_1v_2v_3|+
 C_{N,\gamma}R^{3-N}\prod_j\|f_j\|_2 .
\]
Choose $N>3$ and take cube roots to obtain \eqref{eq:trilinear}
for $p=3$. Interpolation with the uniform bound gives $3<p\le\infty$.
\end{proof}

\section{A refined estimate on lattice cubes}\label{sec:refined}

\subsection{Averaging over translations}
\begin{definition}[Averaged multilinear norm/Fuzzy norm]\label{def:fuzzy}
In spatial dimension $D$, let $\eta_{K^2}$ be a continuous nonnegative
function of integral one supported on $[-K^2/2,K^2/2]^{D+1}$.
For $\boldsymbol\omega=(\omega_1,\ldots,\omega_{D+1})$ set
$\boldsymbol\eta_{K^2}(\boldsymbol\omega)
=\prod_{j=1}^{D+1}\eta_{K^2}(\omega_j)$.
For $1\le q\le\infty$ and a measurable space-time set $S$ define
\begin{equation}\label{eq:fuzzy}
\begin{aligned}
 &\left\|\prod_{j=1}^{D+1}|Uf_{\tau_j}|^{1/(D+1)}
       \right\|_{L^{q,*}(S)}\\
 &\quad:=\int_{(\R^{D+1})^{D+1}}
 \left\|\prod_{j=1}^{D+1}|Uf_{\tau_j}(\,\cdot-\omega_j)|^{1/(D+1)}
       \right\|_{L^q(S)}
 \boldsymbol\eta_{K^2}(\boldsymbol\omega)\,d\boldsymbol\omega .
\end{aligned}
\end{equation}
The translations act on the periodic lift. In particular the three
factors in dimension two are translated independently before taking
the ordinary norm.
\end{definition}
The purpose of this averaging is to allow independent
translations of the individual factors on the spatial
and temporal scale $K^2$. This will be useful in
applying the multilinear restriction estimate in the
broad case.
\subsection{The density of a family of cubes}
We return to $M=\R\times(\R/2\pi L\Z)$, with $U=U_L$ and
$\Lambda_L=\R\times L^{-1}\Z$. Throughout this subsection we take
\[
                         1\le R\le L .
\]
Thus at each scale $R$ the assertion is uniform over $L\ge R$.
We use the lifted cubes and density $\Delta_\alpha$ of
Section~\ref{sec:main-refined}. The two cases in the proof are
distinguished by the directions of the caps contributing on each cube.

\begin{proof}[Proof of Theorem~\ref{thm:7.2}]
We follow the broad and narrow argument of Du and Zhang~\cite{DZ}
as presented in \cite[Sections~6 and~7]{H}. On a broad cube, three caps
point in transverse directions. On a narrow cube, the relevant
frequencies lie close to a line. In the first case we use
Theorem~\ref{thm:trilinear}. In the second we use decoupling and
apply the estimate at a smaller radius.

\medskip
\noindent\textbf{The induction scale.}
Let $E$ be the absolute power in \eqref{eq:trilinear}. Put
\[
 \rho=\varepsilon/2,\qquad
 b=\frac{\varepsilon}{1000(1+|E|)},\qquad H=R^b .
\]
We first prove the estimate for cubes of side $H^2$, with an additional factor of
$R^\rho$. This lets us absorb the power of $H$ in the multilinear
estimate without changing the prescribed value of $K$. At the end
we pass from $H^2$-cubes to $K^2$-cubes.

For now let $\mathcal Q$ consist of lattice $H^2$-cubes in $B_R$.
Write $J=\#\mathcal Q$, $F=\|f\|_2$ and
$D=\Delta_\alpha(\mathcal Q)$, using the actual side length $H^2$
as the lower cutoff for radii. Put $a_Q=\|Uf\|_{L^6(Q)}\in[a,2a)$.
We may assume $a,F>0$. Then
\begin{equation}\label{eq:ind-target}
 \|Uf\|_{L^6(Z_{\mathcal Q})}\asymp aJ^{1/6},
 \qquad
 \mathcal B=(D/J)^{1/3}R^{\alpha/6+\rho}F .
\end{equation}
We prove $\|Uf\|_{L^6(Z_{\mathcal Q})}\le A_\varepsilon\mathcal B$
by induction on the radius, uniformly in $L\ge R$ and $1\le\alpha\le3$.
The ball $B_R$ contains all cubes, and a ball of radius $H^2$ about
a cube centre contains that cube. Hence
\[
 J\le DR^\alpha,\qquad D\ge H^{-2\alpha},\qquad
 \mathcal B\ge R^{-1/2}F.
\]
Inversion and Cauchy--Schwarz give $\|Uf\|_\infty\lesssim F$.
Since $JH^6\lesssim R^3$, this proves the assertion on any fixed
bounded range by increasing $A_\varepsilon$. We take $R$ sufficiently
large below. If $a\le R^{-10}F$, then $aJ^{1/6}\lesssim R^{-19/2}F$,
so we may assume $a>R^{-10}F$.

\medskip
\noindent\textbf{The dichotomy.}
Use \eqref{eq:cap-split} at scale $H$, with caps of diameter at most
$1/(10H)$ and bounded overlap. Call a cap significant on $Q$ when
$\|Uf_\tau\|_{L^6(Q)}\ge cH^{-2}a$.
Since there are at most $CH^2$ caps, the other caps together contribute
at most $a/2$ for a sufficiently small fixed $c$.
Choose a point of the mixed support in each significant cap.
Pick a pair at maximal separation. If every selected point lies within
$C_1/H$ of their line, the significant caps are narrow.
This also covers the case of only one point. Otherwise a third point
has distance greater than $C_1/H$ from the line, and the maximal
separation is at least that large. The area of the resulting triangle
is half the product of its base and height. Moving each vertex by
$1/(10H)$ changes twice the area by at most a constant times the base
divided by $H$. Since the determinant of the three unit normals is
comparable to this area, choosing $C_1$ large gives
\[
 \inf_{\zeta_j\in\supp\widehat f_{\tau_j}}
 |\det(G(\zeta_1),G(\zeta_2),G(\zeta_3))|\ge H^{-2}.
\]
We call such a cube broad. In the narrow case the line determines a
plane of normals as in Section~\ref{sec:cylinder}. Applying
Lemma~\ref{lem:narrow} to the significant subfamily gives
\begin{equation}\label{eq:narrow-start}
 a_Q\lesssim_\rho H^\rho
 \left(\sum_\tau\|Uf_\tau\|_{L^6(w_Q)}^2\right)^{1/2}.
\end{equation}
Here we used $a_Q\le2\|\sum_{\rm significant}Uf_\tau\|_{L^6(Q)}$.
At least half of the cubes are of one type.

\medskip
\noindent\textbf{The broad case.}
Suppose at least $J/2$ cubes are broad. There are $O(H^6)$ ordered
triples. One fixed transverse triple works on a family $\mathcal G$
of at least $cJH^{-6}$ cubes. Put $u_j=Uf_{\tau_j}$. On these cubes,
\[
 \sup_Q |u_j|\ge |Q|^{-1/6}\|u_j\|_{L^6(Q)}
 \gtrsim H^{-3}a,\qquad j=1,2,3 .
\]
The three maxima may occur at different points. To compare them we
use independent translations, as in Definition~\ref{def:fuzzy}.
On the covering space each $u_j$ has space-time Fourier support in
a fixed compact set. Choose a Schwartz function $\varphi$ whose
Fourier transform is one there. From $u_j=\varphi*u_j$, for every
$X\in Q$ we get
\[
 \sup_Q|u_j|\lesssim H^6
 \int_{\R^3}|u_j(X-\omega)|\,d\mu_H(\omega),\qquad
 d\mu_H=c_*H^{-6}(1+|\omega|/H^2)^{-10}\,d\omega ,
\]
where $c_*$ makes $\mu_H$ a probability measure. Indeed, for $Y\in Q$
we have $|Y-X|\le\sqrt3 H^2$, so the kernel
$|\varphi(Y-X+\omega)|$ is bounded by a constant times the displayed
weight without $H^{-6}$.

Multiply the three bounds, integrate over the disjoint cubes of
$\mathcal G$ and use Tonelli's theorem. This yields
\[
 \#\mathcal G\,H^6 H^{-9}a^3
 \lesssim H^{18}\int
 \int_{B_R}\prod_{j=1}^3|u_j(X-\omega_j)|\,dX
 \prod_{j=1}^3d\mu_H(\omega_j).
\]
Each translation amounts to translating the initial datum in space
and evolving it for a fixed time. These operations preserve its
$L^2$ norm and frequency support. Thus Theorem~\ref{thm:trilinear}
with $p=3$ and loss $R^{\rho/2}$ bounds the inner integral by
$C_\rho H^{3E}R^{3\rho/2}F^3$. Taking cube roots gives
\[
 aJ^{1/3}\lesssim_\rho H^{E+9}R^{\rho/2}F .
\]
This summation treats all sizes of the translated products at once.
Since $J^{1/6}\le D^{1/6}R^{\alpha/6}$ and $D^{-1/6}\le H$,
\[
 aJ^{1/6}\lesssim_\rho H^{E+10}R^{\rho/2}
 (D/J)^{1/3}R^{\alpha/6}F\lesssim_\varepsilon\mathcal B .
\]
The last inequality follows from $b(E+10)\le\rho/2$.

\medskip
\noindent\textbf{The narrow case. Step 1. Localising to strips.}
Suppose at least $J/2$ cubes are narrow. For each $\tau$ apply the
strip construction of Section~\ref{sec:pseudo} with cap parameter $H$
and time slab $|t|\le2R$. Replacing $R$ there by $2R$ changes only
fixed constants. We write $f_\tau=\sum_{S\in\mathcal S_\tau}f_S$,
keeping the cap as part of the strip index. We shall use
\begin{equation}\label{eq:strip-energy}
 \sum_S\|f_S\|_2^2\lesssim\sum_\tau\|f_\tau\|_2^2\lesssim F^2 .
\end{equation}
Indeed, for fixed $S,\theta$ first sum the functions $\chi_v f_\theta$
assigned to $S$ and then apply $P_\theta$. The multipliers have bounded
overlap in $\theta$. For fixed $\theta$ the cutoffs have bounded
overlap in $v$ and each pair $(\theta,v)$ is assigned once.
Plancherel and \eqref{eq:project-back} prove \eqref{eq:strip-energy}.
The support of $\widehat f_S$ lies within $H^{-1}$ of
$\zeta_\tau^*$ for large $R$, since the initial diameter is at most
$1/(10H)$ and the additional widths are $O(R^{-1/2}+L^{-1})$.

Write $Q^*=H^b Q$ for the concentric enlargement.
In \eqref{eq:narrow-start} take $w_Q=(1+|X-c_Q|/H^2)^{-A}$
with $A$ sufficiently large depending on $b$. The weighted decoupling
inequality permits any fixed sufficiently large decay exponent.
The sixth power of the tail outside $Q^*$ is at most
\[
 C_A \|f_\tau\|_2^6 H^6(H^b)^{3-A}.
\]
This follows by integrating the radial weight and using the unit
frequency bound. Since $H^b=R^{b^2}$ we may make the sixth root
at most $R^{-100}\|f_\tau\|_2$. All $Q^*$ lie in $B_{2R}$ for large
$R$. For each cap only $O(H^2)$ enlarged strips meet this ball,
by the $R/H$ spacing of their centres. At each point only $O(1)$
such strips of the same cap overlap. Lemma~\ref{lem:pseudo} therefore
gives, on $B_{2R}$,
\[
 |Uf_\tau|^6\lesssim
 \sum_{S\in\mathcal S_\tau}\mathbf1_{\overline S}|Uf_S|^6+
 C_{\varepsilon}R^{-600}\|f_\tau\|_2^6 .
\]
Here we use the summable error in \eqref{eq:tails} before taking
sixth powers.

\medskip
\noindent\textbf{Step 2. Subdividing a strip.}
Let $R'=C_*R/H^2$, $H'=(R')^b$ and $L'=L/H$.
Choose $C_*$ large and fixed. Then $R'\le R/2$ and $R'\le L'$ once
$H$ is sufficiently large. Use $A_S$ from Lemma~\ref{lem:parabolic}
with $H$ in place of $K$. Pull back the lattice $(H')^2$-cubes
meeting $A_S(\overline S\cap B_{2R})$ and denote the resulting family
by $\mathcal P(S)$. Their images are contained in $B_{R'}$ by the
choice of $C_*$, since $(H')^2=o(R/H^2)$. We use the lift near the
rescaled origin, where the ball is embedded. The boxes $P$ have
two transverse widths $H(H')^2$ and time length $H^2(H')^2$.

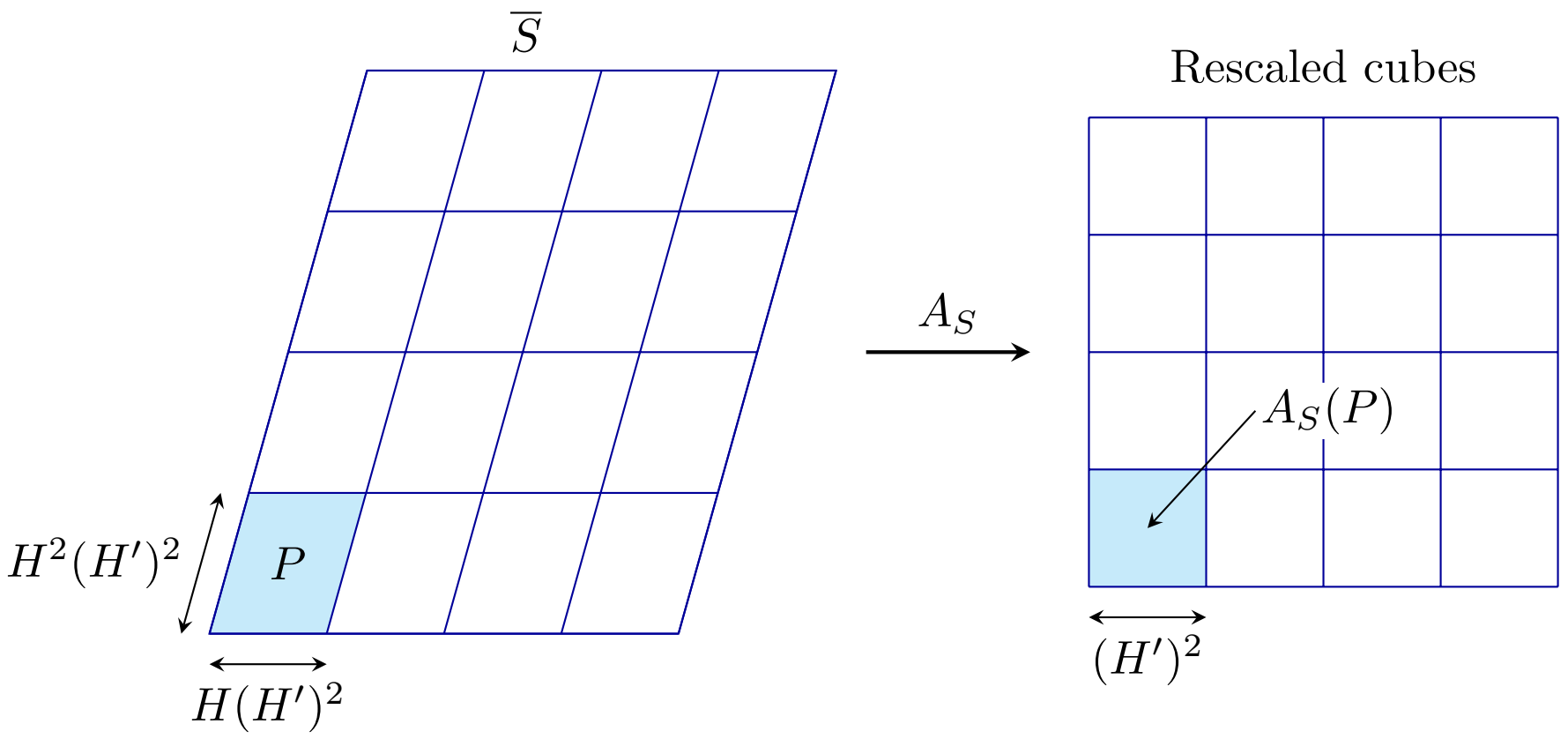
\begin{figure}[htbp]
\centering
\begin{tikzpicture}[>=stealth,scale=.88,font=\small]
\begin{scope}[xslant=.28]
\fill[cyan!20] (0,0) rectangle (1,1.2);
\draw[step=1,blue!60!black] (0,0) grid[xstep=1,ystep=1.2] (4,4.8);
\draw[blue!60!black] (0,0) rectangle (4,4.8);
\node at (.5,.6) {$P$};
\end{scope}
\draw[<->] (0,-.26)--(1,-.26) node[midway,below]{$H(H')^2$};
\draw[<->](-.24,0)--(.096,1.2) node[midway,left]{$H^2(H')^2$};
\node at (2.7,5.14) {$\overline S$};
\draw[->,thick] (5.6,2.4)--(7,2.4) node[midway,above]{$A_S$};
\begin{scope}[xshift=7.5cm,yshift=.4cm]
\fill[cyan!20] (0,0) rectangle (1,1);
\draw[blue!60!black] (0,0) grid (4,4);
\node at (2,4.44) {Rescaled cubes};
\draw[<->](0,-.26)--(1,-.26) node[midway,below]{$(H')^2$};
\draw[<-](.5,.5)--(1.42,1.5) node[right,fill=white,inner sep=1pt]{$A_S(P)$};
\end{scope}
\end{tikzpicture}
\caption{A space-time section of the subdivision. The shear follows the
velocity of the cap. The spatial and time dilations turn each box
into a cube.}\label{fig:strip-rescale}
\end{figure}

For fixed $S$ a cube $Q^*$ meets only $O(1)$ boxes $P\in\mathcal P(S)$.
Indeed, the diameter of $A_S(Q^*)$ is $O(H^{1+b})$, while
$(H')^2=C_*^{2b}H^{2-4b}$ and $5b<1$. Define
\[
 b_{S,Q}^6=\sum_{P\in\mathcal P(S)}
 \int_{P\cap Q^*}|Uf_S|^6 w_Q .
\]
Combining the preceding estimates and using
$\|b\|_{\ell^6}\le\|b\|_{\ell^2}$ for the strips of a cap gives
\begin{equation}\label{eq:narrow-local}
 a_Q\lesssim_\varepsilon H^\rho
 \left(\sum_S b_{S,Q}^2\right)^{1/2}+R^{-20}F .
\end{equation}

\medskip
\noindent\textbf{Step 3. Selecting comparable quantities.}
Write $\ell=\log(2R)$. We keep the strip label on every box, even
if two boxes from different strips coincide. For $P\in\mathcal P(S)$
put
\[
 \beta_P=\|Uf_S\|_{L^6(P)},\qquad
 m_P=\#\{Q\in\mathcal Q:Q^*\cap P\ne\varnothing\}.
\]
Discard boxes with $m_P=0$ or $\beta_P<R^{-100}F$, and strips with
$\|f_S\|_2<R^{-100}F$. The latter have
$\beta_P\lesssim R^{1/2}\|f_S\|_2$ by bounded frequency support and
$|P|\lesssim R^3$. There are $O(H^4)$ relevant strips altogether,
and at most $O(R^3)$ boxes per strip. Even summing the discarded
norms directly contributes at most $C_\varepsilon R^{-20}F$ in
\eqref{eq:narrow-local}. We make three selections.

\begin{enumerate}
\item Group the boxes by dyadic ranges $\beta_P\sim\beta$ and
$m_P\sim m$. There are $O(\ell^2)$ groups, since $m_P\le J\lesssim R^3$
and $\beta_P\lesssim R^{1/2}F$ by \eqref{eq:strip-energy}.
\item Within each group, sort the strips by $\|f_S\|_2\sim e$ and
by the number $N_*$, up to a factor of two, of retained boxes in the
strip. This gives at most $O(\ell^2)$ further choices.
\item For every narrow $Q$, select a pair of groups that contributes
the largest sum of squares in \eqref{eq:narrow-local}. One pair works
for at least $cJ/\ell^4$ cubes. Denote the corresponding strips by
$\mathcal S'$ and their boxes by $\mathcal P'(S)$. Finally select a
dyadic range $\mu$ for the number of strips in $\mathcal S'$ with
some $P\in\mathcal P'(S)$ meeting $Q^*$. This leaves a family
$\mathcal Q'$ with $J'=\#\mathcal Q'\gtrsim J/\ell^5$.
\end{enumerate}
For clarity, the integrals defining $b_{S,Q}^6$ add across disjoint
box groups. Taking the one-third power gives a sum \emph{bounded above}
by the sum of their one-third powers. Thus the selection in the third
step loses at most a power of $\ell$. Since $a>R^{-10}F$, the error
can be absorbed, and a selected cube must meet at least one strip.

Write $Y_S=\bigcup_{P\in\mathcal P'(S)}P$. For $Q\in\mathcal Q'$ let
$\mathcal S'(Q)$ be the strips counted in the last step. With $b'_{S,Q}$
defined by restricting the integral to $Y_S\cap Q^*$, H\"older gives
\[
 a_Q\lesssim_\varepsilon H^\rho\ell^C
 \left(\sum_{S\in\mathcal S'(Q)}(b'_{S,Q})^2\right)^{1/2}
 \lesssim_\varepsilon H^\rho\ell^C\mu^{1/3}
 \left(\sum_{S\in\mathcal S'(Q)}(b'_{S,Q})^6\right)^{1/6}.
\]
Raise to the sixth power and sum over $Q\in\mathcal Q'$.
Because the original cubes are lattice cubes, $\sum_Qw_Q\lesssim1$.
Also, dyadic constancy introduces a factor of at most $2(J/J')^{1/6}$ when passing
back to all cubes. We conclude that
\begin{equation}\label{eq:narrow-sum}
 \|Uf\|_{L^6(Z_{\mathcal Q})}
 \lesssim_\varepsilon H^\rho\ell^C\mu^{1/3}
 \left(\sum_{S\in\mathcal S'}\|Uf_S\|_{L^6(Y_S)}^6\right)^{1/6}.
\end{equation}

\medskip
\noindent\textbf{Step 4. Applying the induction hypothesis.}
Let $\mathcal Q_S=\{A_S(P):P\in\mathcal P'(S)\}$ and
$D_S=\Delta_\alpha(\mathcal Q_S)$. Each image cube has norm
$H^{1/3}\beta_P$ for the rescaled solution by
\eqref{eq:parabolic}. These norms are dyadically constant and
$\#\mathcal Q_S\asymp N_*$. Since $R'\le L'$ and $R'\le R/2$,
the induction hypothesis gives
\begin{align*}
 \|Uf_S\|_{L^6(Y_S)}
 &\lesssim A_\varepsilon H^{-1/3}
 (D_S/N_*)^{1/3}(R')^{\alpha/6+\rho}\|f_S\|_2\\
 &\lesssim A_\varepsilon H^{-(1+\alpha)/3-2\rho}
 (D_S/N_*)^{1/3}R^{\alpha/6+\rho}\|f_S\|_2 .
\end{align*}
Put $I=\#\mathcal S'$. Since the selected norms lie between $e$ and
$2e$, \eqref{eq:strip-energy} gives
\[
 \left(\sum_{S\in\mathcal S'}\|f_S\|_2^6\right)^{1/6}
 \lesssim I^{1/6}e\lesssim I^{-1/3}F.
\]
Substituting into \eqref{eq:narrow-sum}, we obtain
\begin{equation}\label{eq:ind-density}
 \|Uf\|_{L^6(Z_{\mathcal Q})}
 \lesssim_\varepsilon A_\varepsilon H^{-\rho}\ell^C
 \left(H^{-1-\alpha}\frac{\mu}{I}\max_{S\in\mathcal S'}
 \frac{D_S}{N_*}\right)^{1/3}R^{\alpha/6+\rho}F .
\end{equation}

\medskip
\noindent\textbf{Step 5. Counting incidences and comparing densities.}
We first prove
\begin{equation}\label{eq:incidences}
 \mu J'\lesssim mN_* I .
\end{equation}

We count the pairs $(Q,S)$ with $Q\in\mathcal Q'$
and $S\in\mathcal S'(Q)$. By construction, the number
of such pairs is at least a constant multiple of $\mu J'$.
For each pair $(Q,S)$, there exists at least one box
$P\in\mathcal P'(S)$ such that $P\cap Q^*\neq\varnothing$.
Hence it suffices to estimate the number of triples
$(Q,S,P)$ satisfying these conditions.
For each of the $I$ strips, there are at most $2N_*$
choices of $P$ and, for each such $P$, at most $2m$
choices of $Q$. Consequently,
\[
 \mu J'\lesssim mN_*I.
\]
This proves \eqref{eq:incidences}.

Next fix $S$ and a ball $B$ of radius $r\ge(H')^2$. We claim
\begin{equation}\label{eq:density-compare}
 m\,\#\{\widetilde Q\in\mathcal Q_S:\widetilde Q\subset B\}
 \lesssim H^{1+\alpha}r^\alpha D .
\end{equation}
For each image cube in $B$, its inverse box $P$ meets at least $m$
enlarged cubes $Q^*$, up to a fixed factor. For this fixed strip
each $Q^*$ meets only $O(1)$ boxes, by Step 2. Thus the left side
counts distinct original cubes up to a bounded multiplicity.

In the covering space $A_S^{-1}(B)$ lies within distance $O(Hr)$
of a line segment of length $O(H^2r)$, since the shear velocity is
bounded. Divide the segment into $O(H)$ pieces of length $Hr$.
The resulting balls of radius $CHr$ cover the inverse image in the
chosen lift. They also cover the entire original cubes after a fixed
enlargement, because $\operatorname{diam}(Q^*)\lesssim H^{2+b}
\lesssim H(H')^2\le Hr$. All relevant boxes may be taken in the lift
meeting $B_{2R}$, since their diameters are $o(R)$ and $2R<\pi L$.
Each ball contains at most $D(CHr)^\alpha$ original cubes. This
proves \eqref{eq:density-compare}. Taking the supremum in $B$ gives
$mD_S\lesssim H^{1+\alpha}D$. Together with \eqref{eq:incidences},
\[
 H^{-1-\alpha}\frac{\mu}{I}\max_S\frac{D_S}{N_*}
 \lesssim H^{-1-\alpha}\frac{mN_*}{J'}
             \frac{H^{1+\alpha}D}{mN_*}
 =\frac{D}{J'}\lesssim\ell^5\frac{D}{J}.
\]
Thus \eqref{eq:ind-density} is bounded by
$C_\varepsilon A_\varepsilon H^{-\rho}\ell^C\mathcal B$.
Since $H^{-\rho}=R^{-b\rho}$, the coefficient of
$A_\varepsilon\mathcal B$ is at most $1/2$ for sufficiently large $R$.
Enlarging $A_\varepsilon$ for the bounded scales and the broad case
closes the induction.

\medskip
\noindent\textbf{Returning to the prescribed cube size.}
Now let $\mathcal Q$ be the original family of $K^2$-cubes in the
statement, with $K=R^{\varepsilon/400}$. Retain $a,J,D$ for its
common norm scale, size and density. For large $R$, $H^2\le K^2/4$.
Each $Q$ meets $O((K/H)^6)$ lattice $H^2$-cubes. Choose one, $P_Q$,
on which $\|Uf\|_{L^6(P_Q)}\gtrsim aH/K$. Each chosen cube comes from
$O(1)$ original cubes. To avoid the boundary of $B_R$, cover these
choices with a fixed number of balls of radius $R$ centred at
points of the $H^2$ lattice. Such a cover exists by covering $B_{2R}$
by balls of radius $R/2$ and rounding their centres. Keep a ball
containing $\gtrsim J$ distinct choices and translate it to the origin.
Space-time translation preserves the mixed frequency support and norm.
The density of these choices is $O((K/H)^6D)$. Indeed, if a ball of
radius $r\ge H^2$ contains a chosen cube, its enlargement to radius
$C(r+K^2)$ contains the corresponding original cube. Use
$(1+K^2/r)^\alpha\lesssim(K/H)^6$.

Group the choices by norms in $[2^jc aH/K,2^{j+1}c aH/K)$,
$j\ge0$, with a sufficiently small fixed $c$. If $J_j$ is the size of
one nonempty group, the estimate just proved gives
\[
 2^j a(H/K)J_j^{1/2}
 \lesssim_\varepsilon (K/H)^2 D^{1/3}R^{\alpha/6+\rho}F .
\]
Square and sum using $\sum_j2^{-2j}<\infty$ and $\sum_jJ_j\gtrsim J$.
We obtain
\[
 aJ^{1/6}\lesssim_\varepsilon
 (K/H)^3(D/J)^{1/3}R^{\alpha/6+\rho}F .
\]
Since $\rho+3\varepsilon/400<\varepsilon$, this proves
\eqref{eq:thm-7.2}. Bounded values of $R$ are covered by the initial
$L^\infty$ estimate.
\end{proof}

\subsection{The argument in higher dimensions}\label{sec:refined-d}
We indicate the changes in the proof of Theorem~\ref{thm:7.2}
that give \eqref{eq:refined-d}. The main point of working directly
on the waveguide is that the packet decomposition keeps track of
the periodic modes at each scale. In particular, rescaling a cap
of diameter $H^{-1}$ changes the frequency lattice from
$L^{-1}\Z^m$ to $(L/H)^{-1}\Z^m$, while the radius decreases from
$R$ to $C_*R/H^2$. Thus the rescaled ball still lies within a
single coordinate chart for sufficiently large $H$.

As in the proof of Theorem~\ref{thm:7.2}, first work with
$H=R^b$, where $b>0$ is sufficiently small in terms of $d$ and
$\varepsilon$. On a broad cube choose $d+1$ transverse caps.
The argument of Theorem~\ref{thm:trilinear}, using the
$(d+1)$-linear restriction estimate
\cite{BCT} in the form of \cite[Theorem~5.5]{H}, gives the broad
bound at $p_d=2(d+1)/d$. On a narrow cube the significant
frequencies lie within $O(H^{-1})$ of an affine hyperplane.
Apply Lemma~\ref{lem:narrow} at $q_d=2(d+1)/(d-1)$, group the
packets into strips and repeat Steps~1--5 of the narrow case.

The same density comparison closes the induction. Indeed,
the inverse image of a ball of radius $r$ has $d$ transverse
widths of order $Hr$ and length of order $H^2r$. It is covered
by $O_d(H)$ balls of radius $C_dHr$, giving the factor
$H^{1+\alpha}$ in \eqref{eq:density-compare}. Since
\[
 \frac12-\frac1{q_d}=\frac1{d+1},
 \qquad H^{(d+2)/q_d-d/2}=H^{-1/(d+1)},
\]
parabolic rescaling and the smaller radius together contribute
$H^{-(1+\alpha)/(d+1)}$, cancelling the density factor raised
to $1/(d+1)$. The remaining power of $H$ compensates for the logarithmic losses
as before. The final passage from $H^2$-cubes to $K^2$-cubes
introduces a factor of at most $(K/H)^{2(d+1)/q_d+2}=(K/H)^{d+1}$, which is
absorbed by $R^{\varepsilon/2}$.

\medskip
\noindent\emph{An alternative Euclidean argument.}
One may also apply the estimate of Du and Zhang~\cite{DZ} as
formulated in \cite[Proposition~7.2]{H}. Lift $f$ periodically,
cut off the lift at distance $O(R)$ in the periodic variables
and apply a smooth Fourier projections to frequencies below two, keeping the unit
ball unchanged. Since $R\le L$, the cutoff meets only $O_d(1)$
period cells. As in Lemma~\ref{lem:transfer}, the resulting
Euclidean datum has norm $O_d(\|f\|_2)$ and its evolution agrees
with $Uf$ on $B^{d+1}(0,R)$ up to $O_A(R^{-A}\|f\|_2)$ for every
$A>0$. A fixed parabolic dilation restores unit frequency support.
The dilated cubes have comparable side lengths to the required
lattice cubes, so the same cube selection and dyadic summation
used at the end of the proof of Theorem~\ref{thm:7.2} give
\eqref{eq:refined-d}.

\subsection{Sharp short-time maximal estimate}\label{sec:short-time}

We now apply Theorem~\ref{thm:7.2} with $\alpha=2$. The reason for
this choice is simple. Above each spatial square we need only one
time interval, namely the interval where the solution is largest.

Here $\mathbb T=\R/(2\pi\Z)$ and $\mathbb T_N=\R/(2\pi N\Z)$.
Let $P_N$ denote the Fourier projection to
$N/2\le |(\xi,k)|<N$. The upper bound also holds for a uniformly
bounded smooth cutoff supported in this annulus.

\begin{proof}[Proof of Theorem~\ref{thm:short-time-maximal}]
\textit{Step 1. Rescaling.}
Set $F(X,Y)=N^{-1}(P_N f)(X/N,Y/N)$. Then $F$ has period $2\pi N$
in $Y$, its frequencies lie in the unit ball, and
$\|F\|_2=\|P_N f\|_2\le\|f\|_2$. Write $U_N(t)$ for the propagator
on $\R\times\mathbb T_N$. Since
\[
 (U_N(T)F)(X,Y)=N^{-1}
 (e^{i(T/N^2)\Delta}P_N f)(X/N,Y/N),
\]
the factor $N^{-1}$ cancels in the spatial $L^2$ norm after the
change of variables. It suffices to prove
\begin{equation}\label{eq:rescaled-short-maximal}
 \left\|\sup_{0<t<N}|U_N(t)F|\right\|_
 {L^2(B^1(0,N)\times\mathbb T_N)}
 \lesssim_\varepsilon N^{1/3+\varepsilon}
 \|F\|_{L^2(\R\times\mathbb T_N)} .
\end{equation}
Bounded $N$ follows from Fourier inversion. For large $N$ let $R=N/10$.
The whole space-time region in \eqref{eq:rescaled-short-maximal}
is covered by a fixed number of balls of radius $R/4$. Indeed, after
dividing lengths by $N$, we are covering a fixed bounded region.
We work on the covering space, using one period in $Y$.

\medskip
\noindent\textit{Step 2. An estimate for unit cubes.}
Let $\mathcal A$ be a family of lattice unit cubes contained in a ball
of radius $R/2$. Suppose that for every $r\ge1$,
\[
 \#\{A\in\mathcal A:A\subset B^3(X,r)\}\le D_2r^2 .
\]
We claim that, with $u=U_NF$,
\begin{equation}\label{eq:unit-density}
 \|u\|_{L^2(Z_{\mathcal A})}
 \lesssim_\varepsilon D_2^{1/3}R^{1/3+\varepsilon}\|F\|_2 .
\end{equation}
We may translate the ball to the origin since space and time
translations preserve the norm of the initial datum. Take
$\eta=\min(\varepsilon/2,1/2)$ and $K=R^{\eta/400}$. Let $\mathcal P$
be the lattice $K^2$-cubes that meet $Z_{\mathcal A}$. They lie in
$B_R$ for large $R$. Each $P$ meets a unit cube, and a unit cube
meets at most a fixed number of $P$'s. Enlarging a ball of radius
$r\ge K^2$ by two units thus gives
$\Delta_2(\mathcal P)\lesssim D_2$.

Group the $P$'s by the size of $\|u\|_{L^6(P)}$. On a dyadic group
$\mathcal P_j$ of size $J_j$, H\"older's inequality and
Theorem~\ref{thm:7.2} with $L=N$ give
\begin{align*}
 \|u\|_{L^2(Z_{\mathcal P_j})}
 &\le (K^6J_j)^{1/3}\|u\|_{L^6(Z_{\mathcal P_j})}\\
 &\lesssim_\eta K^2 J_j^{1/3}(D_2/J_j)^{1/3}
 R^{1/3+\eta}\|F\|_2
 = K^2 D_2^{1/3} R^{1/3+\eta}\|F\|_2 .
\end{align*}
The number of cubes has cancelled. Cubes with norm below
$R^{-10}\|F\|_2$ contribute at most
$C R^{3/2}K^2R^{-10}\|F\|_2$ in $L^2$, since there are $O(R^3)$
cubes and the cost on each cube is $K^2$. All other norms are at most
$CK\|F\|_2$ by Fourier inversion, so there are only $O(\log(2R))$
remaining groups. Sum their squared bounds. Since
$K^2\sqrt{\log(2R)}\,R^\eta\lesssim_\varepsilon R^\varepsilon$,
this proves \eqref{eq:unit-density}. For a nonempty family we may
take $D_2\ge1$.

\medskip
\noindent\textit{Step 3. Choose one time interval above each square.}
Partition the spatial region into unit squares $B$, allowing boundary
squares to extend outside it. For each $B$ choose a lattice unit time
interval $I_B$ meeting $[0,N]$ on which the supremum over
$B\times I_B$ is largest. Set $A_B=B\times I_B$. Then
\[
 \int_B\sup_{0<t<N}|u(z,t)|^2\,dz\le\sup_{A_B}|u|^2 .
\]
The selected cubes have density $D_2\lesssim1$. Indeed, a ball of
radius $r\ge1$ projects onto a disc meeting $O(r^2)$ unit squares,
and we selected just one cube above each square.

To replace each supremum by integrals, recall that the space-time
frequencies of $u$ lie on a bounded part of the paraboloid.
Choose a Schwartz kernel $\varphi$ whose Fourier transform is one
there. Then $u=\varphi*u$ on the covering space. Cauchy--Schwarz
and the rapid decay of $\varphi$ give
\[
 \sup_A|u|^2\lesssim
 \sum_{\ell\in\Z^3}(1+|\ell|)^{-10}
 \int_{A+\ell}|u(X)|^2\,dX
\]
for every unit cube $A$. In fact, for $X\in A$ and $Y\in A+\ell$
the kernel $|\varphi(X-Y)|$ is bounded by $C(1+|\ell|)^{-10}$.

Divide the selected cubes among the fixed number of covering balls,
enlarging their radii to $R/2$ to contain whole cubes. Translating
a family by $\ell$ preserves its density and merely translates its
ball. Thus \eqref{eq:unit-density} applies with the same constant
for every $\ell$. Summing over the selected cubes and using
$\sum_{\ell\in\Z^3}(1+|\ell|)^{-10}<\infty$ gives
\[
 \int_{B^1(0,N)\times\mathbb T_N}\sup_{0<t<N}|u(z,t)|^2\,dz
 \lesssim_\varepsilon R^{2/3+2\varepsilon}\|F\|_2^2 .
\]
Taking square roots proves \eqref{eq:rescaled-short-maximal}.
Step 1 now gives \eqref{eq:short-time-maximal}.

\medskip
\noindent\textit{Step 4. Sharpness.}
For $n=m=1$, the counterexample of Bhimani and Choudhary
\cite[Proposition 5.1]{BC} rules out every exponent $s<1/3$ in
the local $L^1$ maximal estimate. The time interval used in the
construction is important here. At frequency scale $A$, condition
(5.13) in \cite{BC} gives $A|t|\le c_0$, and the rational times in
(5.15) are chosen subject to this restriction. Thus the lower bound
already occurs for $|t|\le C/A$. Fixed changes of Fourier convention
only change $C$ and the size of the bounded observation region.

Suppose \eqref{eq:short-time-maximal} held with $N^s$ for some $s<1/3$.
The annulus of the example is covered by a bounded number of dyadic
annuli $N\asymp A$. For each dyadic scale, cover $[-C/A,C/A]$ by a bounded
number of intervals of length $N^{-1}$. On an interval starting at
$t_0$ apply the assumed estimate to $e^{it_0\Delta}f$. This preserves
the Fourier support and the $L^2$ norm. Spatial translations likewise
cover any fixed bounded observation region. Summing these finitely
many estimates and using Cauchy--Schwarz on the observation region
gives the forbidden $L^1$ bound with power $A^s$. This proves sharpness.
\end{proof}

\begin{remark}[Why the short-time argument does not give the full-time estimate]\label{rem:returns}
The exponent $1/3$ in Theorem~\ref{thm:short-time-maximal} agrees with
the two-dimensional Euclidean exponent. In Euclidean space, Lee's
localisation argument \cite{Lee} allows one to pass from $0<t<N^{-1}$
to $0<t<1$ without increasing the regularity requirement. On the
waveguide, a high frequency in the periodic direction need not carry
the solution away from the observation region.

For a simple example, take a Schwartz function $\phi$ on $\R$ with
$\supp\widehat\phi\subset[-1,1]$ and $\phi(0)=1$. For a large integer
$N$, put $k=\lfloor 3N/4\rfloor$ and let
\[
 f_N(x,y)=\phi(x)\big(e^{iky}+e^{i(k+1)y}\big).
\]
Both modes lie in the annulus defining $P_N$, so $P_Nf_N=f_N$.
Writing $v(x,t)=e^{it\partial_x^2}\phi(x)$, we obtain
\[
 e^{it\Delta}f_N(x,y)
 =v(x,t)e^{i(ky-k^2t)}
 \big(1+e^{i(y-(2k+1)t)}\big).
\]
The two modes reinforce each other along
$y=(2k+1)t\pmod{2\pi}$. Thus the maximum of the periodic factor
travels around the circle and returns to $y=0$ at the times
\[
 t_j=\frac{2\pi j}{2k+1},\qquad j=1,2,\ldots .
\]
Since $v(0,0)=1$, continuity gives a constant $0<c<1$, independent
of $N$, such that $|v(x,t)|\ge1/2$ whenever $|x|\le c$ and $0\le t\le c$.
At every return time $t_j\le c$ we therefore have
\[
 |e^{it_j\Delta}f_N(x,y)|
 =2|v(x,t_j)|\,|\cos(y/2)|\ge \tfrac12
 \qquad (|x|\le c,\ |y|\le1).
\]
There are $\asymp N$ such returns, separated by more than $N^{-1}$.
Hence the same initial datum contributes on $\asymp N$ distinct
short intervals, each time on the same spatial set of positive measure.

To see the loss, let $I_\ell=[\ell/N,(\ell+1)/N]$ for $0\le\ell<N$
and write $\Omega=B^1(0,1)\times\mathbb T$. The elementary bound
\[
 \left\|\sup_{0<t<1}|e^{it\Delta}f_N|\right\|_{L^2(\Omega)}
 \le
 \left(\sum_{\ell=0}^{N-1}
 \left\|\sup_{t\in I_\ell}|e^{it\Delta}f_N|\right\|_{L^2(\Omega)}^2
 \right)^{1/2}
\]
has a right-hand side of size at least $c_\phi N^{1/2}$, while the
left-hand side stays bounded independently of $N$ since
$|v(x,t)|\le (2\pi)^{-1}\|\widehat\phi\|_1$.
Thus summing the short-time bounds counts the same contribution many
times. Section~\ref{sec:full-time} treats the two frequency variables
separately to obtain a full-time bound with a larger exponent.
\end{remark}

\section{From the refined estimate to the full-time maximal bound}
\label{sec:full-time}

We now consider the entire time interval $[0,1]$. The example in
Remark~\ref{rem:returns} shows why it is important to distinguish the
two spatial frequencies. We separate the Euclidean frequency $\xi$
from the periodic frequency $k$. For small $|\xi|$ we use a maximal
estimate on the circle. For large $|\xi|$ we use motion along the line
to shorten the time interval and then apply Theorem~\ref{thm:7.2}.

Put $I=[-1,1]$, $X=I\times\T$, $\T=\R/(2\pi\Z)$ and
\[
 Af(x,y)=\sup_{0\le t\le1}|e^{it\Delta}f(x,y)|.
\]
We prove Theorem~\ref{thm:full-time} by separating the Euclidean frequencies.

Write $f=\sum_{1\le M\le N}f_M$, where $M$ runs over dyadic numbers.
Take $|\xi|\le2$ for $M=1$ and $M<|\xi|\le2M$ for $M>1$.
Throughout this section $M$ denotes a frequency scale. We will prove
\begin{align}
 \|Af_M\|_{L^2(X)}
 &\lesssim_\varepsilon N^\varepsilon
 \big(N^{9/28}M^{1/4}+N^{1/4}M^{3/8}\big)\|f_M\|_2,
 \label{eq:low-M}\\
 \|Af_M\|_{L^2(X)}
 &\lesssim_\varepsilon N^{2/3+\varepsilon}M^{-1/3}\|f_M\|_2,
 \qquad M\ge\sqrt N .
 \label{eq:high-M}
\end{align}
The first bound increases with $M$ and the second decreases.
We use \eqref{eq:low-M} only up to $M=N^{10/17}$, which is larger
than $\sqrt N$.

\subsection{The periodic maximal function}
For $a=(a_k)_{|k|\le2N}$ define
\[
 \mathcal D_N a(y)=\sup_{s\in\R}
 \left|\sum_{|k|\le2N}a_k e^{i(ky-sk^2)}\right|.
\]
The supremum can be taken over a single period of length $2\pi$.

\begin{lemma}\label{lem:periodic-excess}
There is a nonnegative function $r_a$ such that
\[
 \mathcal D_N a\le C N^{9/28}\|a\|_{\ell^2}+r_a,\qquad
 \|r_a\|_{L^4(\T)}\lesssim_\varepsilon
 N^{1/4+\varepsilon}\|a\|_{\ell^2}.
\]
\end{lemma}
\begin{proof}
First consider a block of $L$ positive frequencies and coefficients of
$\ell^2$ norm one. Denote its maximal function by $D$. Demeter's
level-set estimate \cite[Theorem 1.1]{D} gives, for $\eta>0$,
\[
 |\{y:D(y)>\lambda\}|\lesssim_\eta L^{1+\eta}\lambda^{-4},
 \qquad L^{9/28}\le\lambda\le L^{1/2}.
\]
The lower endpoint is where we start using the estimate. The upper
endpoint follows from $D\le L^{1/2}$ by Cauchy--Schwarz.
Set $b=L^{9/28}$. By the layer-cake formula,
\[
 \|(D-b)_+\|_4^4
 =4\int_b^{\sqrt L}(\lambda-b)^3|\{D>\lambda\}|\,d\lambda
 \lesssim_\eta L^{1+\eta}\log(2L).
\]
Taking fourth roots and choosing $\eta$ small proves the claim on
this block. Apply it separately to the positive and negative modes
using $y\mapsto-y$ for the latter. The zero mode is bounded by
$\|a\|_{\ell^2}$. Homogeneity now gives the result, and we can take
$r_a=(\mathcal D_N a-CN^{9/28}\|a\|_{\ell^2})_+$.
\end{proof}

\subsection{Controlling the time-dependent coefficients}
Write
\[
 f_M(x,y)=\sum_k h_k(x)e^{iky},\qquad
 h_k(x)=\frac1{2\pi}\int_\T f_M(x,y)e^{-iky}\,dy .
\]
For $V(t)=e^{it\partial_x^2}$ put $G_k(x,t)=V(t)h_k(x)$ and
$G=(G_k)_k$. Thus
\[
 e^{it\Delta}f_M(x,y)=\sum_k G_k(x,t)e^{i(ky-tk^2)} .
\]
Partition $[0,1]$ into intervals $I_j$ of length $M^{-2}$ with left
endpoints $t_j$. Set
\[
 B_j(x)=\|G(x,t_j)\|_{\ell_k^2}
       +\int_{I_j}\|\partial_sG(x,s)\|_{\ell_k^2}\,ds .
\]
Since the Euclidean Fourier support of $h_k$ is contained
in $\{|\xi|\leq 2M\}$, differentiation in time corresponds
to multiplication by $-i\xi^2$. Hence, by Plancherel's
theorem,
\[
 \|\partial_t V(t)h_k\|_{L^2(\mathbb R)}
 \leq 4M^2\|h_k\|_{L^2(\mathbb R)}.
\]
This motivates the choice of time intervals of length
$M^{-2}$.

\begin{lemma}\label{lem:sequence-full}
For $B=(B_j)_j$ we have
\[
 \|B\|_{L_x^2(I;\ell_j^\infty)}\lesssim M^{1/4}\|f_M\|_2,\quad
 \|B\|_{L_x^2(I;\ell_j^2)}\lesssim M^{1/2}\|f_M\|_2,\quad
 \|B\|_{L_x^2(I;\ell_j^4)}\lesssim M^{3/8}\|f_M\|_2 .
\]
\end{lemma}
\begin{proof}
Let $h$ have the same frequency localization in the euclidean variable as $f_M$. We use the following two estimates.
\[
 \left\|\sup_{0\le t\le1}|V(t)h|\right\|_{L^2(I)}
 \lesssim M^{1/4}\|h\|_2,\qquad
 \|V(t)h\|_{L^2(I\times[0,1])}\lesssim M^{-1/2}\|h\|_2 .
\]
The first is the local maximal estimate of Kenig and Ruiz
\cite[Theorem 1]{KR}. The second is the half-derivative smoothing
estimate \cite{KPV,RS}. Indeed, for $M>1$ split into positive and
negative frequencies and apply Plancherel in time with $s=\xi^2$.
The Jacobian gives $(2|\xi|)^{-1}\lesssim M^{-1}$ in the squared
norm, uniformly in $x$. For $M=1$ use Fourier inversion and unitarity.

Put $\widetilde h_k=i\partial_x^2h_k$. Then
$\partial_tG_k=V(t)\widetilde h_k$, and Parseval gives
\[
 \sum_k\|h_k\|_2^2=(2\pi)^{-1}\|f_M\|_2^2,\qquad
 \sum_k\|\widetilde h_k\|_2^2\lesssim M^4\|f_M\|_2^2 .
\]
Since $\sup_t\sum_k|G_k|^2\le\sum_k\sup_t|G_k|^2$, the maximal
estimate applied to each coefficient gives
\[
 \|\sup_j B_j\|_{L^2(I)}
 \lesssim M^{1/4}\left[
 \Big(\sum_k\|h_k\|_2^2\Big)^{1/2}
 +M^{-2}\Big(\sum_k\|\widetilde h_k\|_2^2\Big)^{1/2}\right].
\]
For the second estimate, compare $G(x,t_j)$ with $G(x,t)$ by the
fundamental theorem of calculus and average over $t\in I_j$. This gives
\[
 B_j(x)\le M^2\int_{I_j}\|G(x,t)\|_2\,dt
       +2\int_{I_j}\|\partial_tG(x,t)\|_2\,dt .
\]
Here the inner norms are in $\ell_k^2$. Squaring by Cauchy--Schwarz,
summing in $j$ and applying smoothing yields
\[
 \|B\|_{L_x^2\ell_j^2}^2
 \lesssim M\sum_k\|h_k\|_2^2+M^{-3}\sum_k\|\widetilde h_k\|_2^2
 \lesssim M\|f_M\|_2^2 .
\]
Finally $\|B(x)\|_{\ell^4}^2\le\|B(x)\|_{\ell^\infty}\|B(x)\|_{\ell^2}$.
Cauchy--Schwarz in $x$ gives the exponent $(1/4+1/2)/2=3/8$.
\end{proof}

\begin{proof}[Proof of \eqref{eq:low-M}]
For $t\in I_j$ insert $G(x,t)=G(x,t_j)+\int_{t_j}^t\partial_sG(x,s)\,ds$
in the Fourier series. Apply Lemma~\ref{lem:periodic-excess} separately
to the initial sequence and each derivative sequence. We obtain
\[
 \sup_{t\in I_j}|e^{it\Delta}f_M(x,y)|
 \le CN^{9/28}B_j(x)+R_j(x,y),\qquad
 R_j=r_{G(x,t_j)}+\int_{I_j}r_{\partial_sG(x,s)}\,ds .
\]
Minkowski gives $\|R_j(x,\cdot)\|_4\lesssim_\varepsilon
N^{1/4+\varepsilon}B_j(x)$. Since the circle has finite measure,
\[
 \|\max_j R_j(x,\cdot)\|_2
 \lesssim\Big(\sum_j\|R_j(x,\cdot)\|_4^4\Big)^{1/4}
 \lesssim_\varepsilon N^{1/4+\varepsilon}\|B(x)\|_{\ell_j^4}.
\]
Take the $L^2(I)$ norm and use Lemma~\ref{lem:sequence-full} for
$\ell^\infty$ and $\ell^4$. This proves \eqref{eq:low-M}.
\end{proof}

\subsection{Large Euclidean frequencies and time localisation}
From now on $\sqrt N\le M\le N$ and $K=N/M$, so $1\le K\le M$.
We give the four steps that lead to \eqref{eq:high-M}.

\begin{lemma}[Time localisation]\label{lem:lee-full}
Suppose
\[
 \left\|\sup_{0\le t\le M^{-1}}|e^{it\Delta}h|\right\|_{L^2(X)}
 \le B_0\|h\|_2,\qquad B_0\ge1 ,
\]
whenever $M/2\le|\xi|\le4M$ and $|k|\le4N$ on $\supp\widehat h$.
Then $\|Af_M\|_{L^2(X)}\lesssim B_0\|f_M\|_2$.
\end{lemma}
\begin{proof}
We use Lee's time localisation argument \cite{Lee} in the Euclidean
variable. Fix a measurable time $t(z)\in[0,1]$ on $X$ and let
$Th(z)=(e^{it(z)\Delta}Ph)(z)$, where $P$ cuts off smoothly in
$\xi/M$ to $1/2\le|\xi|/M\le4$ and restricts $|k|\le 2N$.
Take $P=1$ on the support of $f_M$.
Split $X$ into the disjoint sets $E_j$ where $t(z)$ belongs to the
$j$th interval of length $M^{-1}$. By time translation and unitarity,
$T_j=\mathbf1_{E_j}T$ has norm at most $CB_0$.

For $|j-l|\le10$ the block $T_jT_l^*$ has norm $O(B_0^2)$.
For the remaining blocks put $s=t(z)-t(z')$. The kernel of $TT^*$
is, up to constants, the product of a sum of $O(N)$ unit complex
numbers and
\[
 M\int e^{i(M(x-x')u-M^2su^2)}|\psi(u)|^2\,du ,
\]
where $\psi$ is the smooth cutoff. Since $|x-x'|\le2$ and
$M|s|\ge|j-l|-1$, the phase derivative has size at least
$cM|j-l|$. Repeated integration by parts bounds the full kernel by
$C_A NM(M|j-l|)^{-A}$. As $N\le M^2$ and $|X|<\infty$, the off-diagonal
block norms have bounded row and column sums for $A=5$.
Schur's test on the direct sum of the $L^2(E_j)$ spaces gives
$\|TT^*\|\lesssim B_0^2$. Taking finite time grids and then using
continuity proves the assertion.
\end{proof}

\begin{lemma}[Rescaling and selection of times]\label{lem:grid-full}
For $h$ as in Lemma~\ref{lem:lee-full} set
\[
 F(x,y)=M^{-1}h(x/M,y/M),\quad X_M=[-M,M]\times\T_M,\quad
 \T_M=\R/(2\pi M\Z).
\]
Then $\|F\|_2=\|h\|_2$,
$\supp\widehat F\subset\{|\xi|\le4,\ |\eta|\le4K\}$ and
\[
 \left\|\sup_{0\le t\le M^{-1}}|e^{it\Delta}h|\right\|_{L^2(X)}
 =\left\|\sup_{0\le t\le M}|U_M(t)F|\right\|_{L^2(X_M)} .
\]
Partition $X_M\times[0,M]$ into boxes $Q=D\times J$ of side lengths
$1,K,1$ in $x,y,t$, trimming boundary boxes as needed.
For a measurable $\tau:X_M\to[0,M]$ define
\[
 w_Q=|\{z\in D:\tau(z)\in J\}| .
 \qquad\text{Then}\qquad \sum_{Q:D\ {\rm fixed}}w_Q=|D|\le K .
\]
\end{lemma}
\begin{proof}
The change of variables $(x,y,t)\mapsto(Mx,My,M^2t)$ gives the
frequency support and norm identities, as in Section~\ref{sec:short-time}.
Assign endpoints to just one interval. Each point of $D$ then
contributes to exactly one weight.
\end{proof}

\subsection{Decoupling and the density after a shear}
Write $S_v(x,y,t)=(x,y-vt,t)$, reducing $y$ modulo $2\pi M$.
We work on the covering space when taking norms on translated boxes.

\begin{lemma}[Decoupling on the selected graph]\label{lem:graph-dec}
With the preceding notation, let $F_\nu$ be the pieces of $F$ on
periodic frequency intervals of length one centred at integers $\nu$.
Set $g_\nu=e^{-i\nu y}F_\nu$ and $v_\nu=2\nu$. Then
$\widehat g_\nu$ is supported in a fixed ball, $|v_\nu|\lesssim K$ and
$\sum_\nu\|g_\nu\|_2^2=\|F\|_2^2$. For every $\eta>0$ there are
nonnegative numbers $c_{\ell}$ with $\sum_{\ell\in\Z^3}c_\ell\lesssim1$
such that, writing $d_\ell=(\ell_1,K\ell_2,\ell_3)$,
\begin{equation}\label{eq:graph-dec}
 \int_{X_M}|(U_M(\tau(z))F)(z)|^2\,dz
 \lesssim_\eta K^{2/3+\eta}
 \sum_{\ell}c_\ell\sum_\nu\sum_Q w_Q^{2/3}
 \|U_Mg_\nu\|_{L^6(S_{v_\nu}(Q+d_\ell))}^2 .
\end{equation}
\end{lemma}
\begin{proof}
Take half-open frequency intervals. Since $M$ is an integer, the
modulation is periodic, and the norm identity follows from Plancherel.
Write $u=U_M F$. Its space-time frequencies have sizes at most
$C(1,K,K^2)$ in the three coordinates. A smooth Fourier cutoff equal
to one on this rectangle gives a reproducing kernel bounded by
\[
 C_A K^3(1+|x|+K|y|+K^2|t|)^{-A}
\]
on the covering space. Let $d\mu_Q$ be the measure obtained by mapping
$z$ to $(z,\tau(z))$ on the set defining $w_Q$. Its mass is $w_Q$.
Convolution with the absolute kernel gives a function $p_Q$ with
$\|p_Q\|_1\lesssim w_Q$ and $\|p_Q\|_\infty\lesssim K^2$.
Indeed, dropping the time decay and integrating in $x,y$ costs
$O(K^{-1})$. On $Q+d_\ell$ the latter bound gains any prescribed
power of $(1+|\ell|)^{-1}$ by taking $A$ large. Here and below
boundary boxes are extended to their full side lengths for the norms.
By Cauchy--Schwarz in the reproducing formula and H\"older,
\begin{align*}
 \int|u|^2\,d\mu_Q
 &\lesssim\int |u|^2p_Q
 \le\sum_\ell\|p_Q\|_{L^{3/2}(Q+d_\ell)}
                 \|u\|_{L^6(Q+d_\ell)}^2\\
 &\lesssim K^{2/3}w_Q^{2/3}
 \sum_\ell(1+|\ell|)^{-10}\|u\|_{L^6(Q+d_\ell)}^2 .
\end{align*}
In the last line we used $\|p\|_{3/2}\le\|p\|_1^{2/3}\|p\|_\infty^{1/3}$.

For a box $P$ of side lengths $1,K,1$, the one-dimensional
parabola decoupling inequality \cite{BD} gives
\[
 \|u\|_{L^6(P)}^2\lesssim_\eta K^\eta
 \sum_{\ell}(1+|\ell|)^{-10}\sum_\nu
 \|U_M F_\nu\|_{L^6(P+d_\ell)}^2 .
\]
To see the scale, fix $x$ and put $(Y,T)=(Ky,K^2t)$. The frequencies
$(\eta'/K,-((\eta')^2+\xi^2)/K^2)$, with $|\xi|\le4$, lie within
$O(K^{-2})$ of the parabola. The rectangle in $(Y,T)$ has both
sides $K^2$, and intervals of width $K^{-1}$ in $\eta'/K$ have width
one in $\eta'$. Apply the weighted decoupling inequality to this
neighbourhood, then Minkowski in $L_x^3$ for the sum of squares.
The discrete modes follow by the mollification argument of
Lemma~\ref{lem:narrow}, as in the semiperiodic setting of \cite{B}.
Splitting the weight into translated rectangles gives the displayed
summable coefficients. Finally, direct expansion of the phase gives
\[
 U_M F_\nu(x,y,t)=e^{i(\nu y-t\nu^2)}
 (U_M g_\nu)(x,y-2\nu t,t).
\]
Combine the two estimates, convolve their summable weights and sum
over $Q$. This proves \eqref{eq:graph-dec}.
\end{proof}

\begin{lemma}[Weighted density estimate]\label{lem:weighted-shear}
Let $\widehat g$ be supported in a fixed ball and $|v|\lesssim K$.
For every translation $d\in\R^3$ and every $\eta>0$,
\begin{equation}\label{eq:weighted-shear}
 \sum_Q w_Q^{2/3}\|U_Mg\|_{L^6(S_v(Q+d))}^2
 \lesssim_\eta M^{2/3+\eta}K^{2/3}\|g\|_2^2 .
\end{equation}
\end{lemma}
\begin{proof}
A common translation after the shear is absorbed by translating the
data and changing the initial time. We can take $d=0$. Put $P_Q=S_v Q$.
For a ball of radius $r\ge1$ we have
\begin{equation}\label{eq:shear-count}
 \sum_{Q:P_Q\cap B^3(Z,r)\ne\varnothing} w_Q\lesssim Kr^2 .
\end{equation}
Indeed, applying the inverse shear, the spatial projection has
$x$-length $O(r)$ and $y$-length $O((1+|v|)r)=O(Kr)$.
It meets $O(r^2)$ base rectangles of side lengths $1,K$.
Above each base, all time intervals together have weight at most $K$
by Lemma~\ref{lem:grid-full}. This proves \eqref{eq:shear-count},
also when the projection wraps around the circle.

Cover the space-time cylinder under consideration by a bounded number
of balls of radius $cM$ for a small fixed $c$. Work in a lift of
each ball and split boxes at chart boundaries. The number of pieces
per box is bounded since its time length is one and $K\le M$.
The same counting estimate holds in each chart and the boxes have
bounded overlap. It suffices to bound the sum in one chart, since
$(\sum_i a_i)^{1/3}\le\sum_i a_i^{1/3}$ for $a_i\ge0$.

Choose $R=4cM\le M$ and $J=R^{\theta/400}$, where
$0<\theta<\min(1,\eta/4)$. We first assume unit frequency support.
For large $M$ take the lattice $J^2$-cubes $C$ meeting the chart,
all contained in a ball of radius $R$ after centring. We can apply
Theorem~\ref{thm:7.2} in this chart by translation. Group the cubes
according to $\|U_Mg\|_{L^6(C)}\sim\lambda$.
A direct use of the unweighted density of all these cubes could lose
the factor $K^{2/3}$. We therefore first distribute the weights.

Subdivide each $P_Q$ by the cubes $C$ that it meets. With
$u=U_Mg$, set $a_{Q,C}=\int_{P_Q\cap C}|u|^6$ and
$a_Q=\sum_C a_{Q,C}$, restricting to the chart. Ignore $a_Q=0$.
Define $w_{Q,C}=w_Q a_{Q,C}/a_Q$ and $W_C=\sum_Q w_{Q,C}$.
Then $\sum_C w_{Q,C}=w_Q$ and
\[
 \sum_Q w_Q^{2/3}a_Q^{1/3}
 =\sum_C\sum_Q w_{Q,C}^{2/3}a_{Q,C}^{1/3}
 \lesssim\sum_C W_C^{2/3}\|u\|_{L^6(C)}^2
\]
by H\"older and bounded overlap. For any ball of radius $r\ge J^2$,
\[
 \sum_{C\subset B^3(Z,r)} W_C\lesssim Kr^2
\]
by \eqref{eq:shear-count}, since each parent weight is distributed
only once. In particular $W_C\lesssim KJ^4$.

For each of the preceding subcollections, we further
decompose the cubes according to the dyadic values
$W_C\sim w$.
Denote the
resulting family by $\mathcal C_w$ and its size by $m$. Its density
satisfies $\Delta_2(\mathcal C_w)\lesssim K/w$. Theorem~\ref{thm:7.2}
with an additional factor of $R^\theta$ gives
\begin{align*}
 \sum_{C\in\mathcal C_w}W_C^{2/3}\|u\|_{L^6(C)}^2
 &\lesssim w^{2/3}m^{2/3}\|u\|_{L^6(Z_{\mathcal C_w})}^2\\
 &\lesssim_\theta w^{2/3}m^{2/3}
 \left(\frac{K}{wm}\right)^{2/3}R^{2/3+2\theta}\|g\|_2^2 .
\end{align*}
Both $w$ and $m$ cancel. There are $O(M^3)$ cubes, and
$\|u\|_{L^6(C)}\lesssim J\|g\|_2$ by inversion. Thus cubes with
$W_C<M^{-30}$ or norm below $M^{-30}\|g\|_2$ contribute
$O(M^{-5}\|g\|_2^2)$ in total. The remaining pairs of dyadic ranges
number $O(\log^2(2M))$, absorbed by $M^{\eta-2\theta}$.

For support in $B^2(0,A)$ with fixed $A\ge1$, use
$g_0(z)=A^{-1}g(z/A)$ on the circle of period $2\pi AM$.
The map $(z,t)\mapsto(Az,A^2t)$ gives unit frequency support and
preserves the spatial $L^2$ norm. It changes the counting bound,
overlap and sixth-power integrals by at most fixed factors. Choose
$c$ small enough in terms of $A$ so the enlarged charts still have
radius below $AM$. This proves the same bound. Bounded $M$ follows
directly from Fourier inversion.
\end{proof}

\begin{proof}[Proof of \eqref{eq:high-M}]
By Lemmas~\ref{lem:lee-full} and \ref{lem:grid-full} we need only
bound the rescaled solution up to time $M$. For any measurable choice
of time $\tau$, apply Lemma~\ref{lem:graph-dec} followed by
Lemma~\ref{lem:weighted-shear}. Since the translation weights are
summable, we obtain
\begin{align*}
 \int_{X_M}|(U_M(\tau(z))F)(z)|^2\,dz
 &\lesssim_\varepsilon N^{2\varepsilon}
 K^{2/3}M^{2/3}K^{2/3}\sum_\nu\|g_\nu\|_2^2\\
 &\lesssim_\varepsilon N^{2\varepsilon}M^{2/3}K^{4/3}\|F\|_2^2 .
\end{align*}
Choose a maximizing time on a finite grid and then let the grids
increase to a dense set. Continuity and monotone convergence give the
same bound for the squared maximal norm. Taking square roots and
using $K=N/M$ gives $M^{1/3}K^{2/3}=N^{2/3}M^{-1/3}$, as required.
\end{proof}

\subsection{Choosing the dividing frequency}
\begin{proof}[Proof of Theorem~\ref{thm:full-time}]
We balance $N^{1/4}M^{3/8}$ in \eqref{eq:low-M} with
$N^{2/3}M^{-1/3}$ in \eqref{eq:high-M}. The equality gives
$M^{17/24}=N^{5/12}$, or $M=N^{10/17}$. For $M\le N^{10/17}$,
\[
 \frac9{28}+\frac14\frac{10}{17}
 =\frac{223}{476}<\frac8{17},
 \qquad
 \frac14+\frac38\frac{10}{17}=\frac8{17}.
\]
For $M>N^{10/17}$ we have $M>\sqrt N$ and
$N^{2/3}M^{-1/3}\le N^{8/17}$. Apply the two estimates with an additional factor of
$N^{\varepsilon/2}$. Since the Fourier supports of the functions $f_M$ are pairwise disjoint, the Cauchy-Schwarz inequality and Plancherel's theorem yield
\[
 \|Af\|_{L^2(X)}
 \le\sum_M\|Af_M\|_{L^2(X)}
 \lesssim_\varepsilon N^{8/17+\varepsilon/2}
 \sqrt{\log(2N)}\left(\sum_M\|f_M\|_2^2\right)^{1/2}
 \lesssim_\varepsilon N^{8/17+\varepsilon}\|f\|_2 .
\]
\end{proof}

\section{A maximal estimate for orthonormal families on waveguides}
\label{sec:orth-max}

We now consider the density of a family of solutions at a common time.
Let $n,m\ge1$, $d=n+m$, and put
\[
 M=\R^n\times\T^m,\qquad \T=\R/\Z,\qquad
 X=B^n(0,1)\times\T^m,\qquad I=[0,1].
\]
Write $z=(x,y)$, $\omega=(\xi,k)\in\R^n\times\Z^m$ and
$e(a)=\exp(2\pi i a)$. In this section we use the time normalization
$\widehat{U(t)f}(\omega)=e(t|\omega|^2)\widehat f(\omega)$,
with spatial characters $e(x\cdot\xi+y\cdot k)$. Let $J^s$ have
symbol $\langle\omega\rangle^s=(1+|\omega|^2)^{s/2}$.

We first establish two kernel bounds for the proof of Theorem~\ref{thm:orth-max}.

\subsection{Two kernel estimates}
For $N\ge1$, insert the Gaussian multiplier
$\exp(-\pi|\omega|^2/N^2)$ in $U(t)$. Fourier inversion gives the
kernel $K_N(z,t)=E_N(x,t)\mathcal P_N(y,t)$, where
\begin{align*}
 E_N(x,t)&=(N^{-2}-2it)^{-n/2}
 \exp\left(-\frac{\pi|x|^2}{N^{-2}-2it}\right),\\
 \mathcal P_N(y,t)&=\sum_{k\in\Z^m}e^{-\pi|k|^2/N^2}
 e(k\cdot y+t|k|^2).
\end{align*}
Fix a measurable $\tau:X\to I$ and a nonnegative $V\in L^2(X)$.
For $z=(x,y)$ and $z'=(x',y')$ write $u=\tau(z)-\tau(z')$.
All estimates below are uniform in $\tau$.

\begin{lemma}\label{lem:orth-periodic}
For $N^{-1}\le T\le1$,
\[
 \iint_{X^2}\mathbf1_{\{T\le|u|<2T\}}V(z)V(z')
 |\mathcal P_N(y-y',u)|^2\,dz\,dz'
 \lesssim N^m(NT)\|V\|_2^2.
\]
\end{lemma}
\begin{proof}
We first average each selected time over an interval of length
comparable to $N^{-2}$. Put $\delta=(4N^2)^{-1}$,
$\rho=(2\delta)^{-1}\mathbf1_{[-\delta,\delta]}$, $L=\sqrt2 N$, and
\[
 F(y,a)=\int_{B^n(0,1)}V(x,y)\rho(a-\tau(x,y))\,dx .
\]
Since $\|\rho\|_1=1$ and $\|\rho\|_2=\sqrt2 N$, Minkowski's
inequality in $a$ and Cauchy--Schwarz in $x$ give
$\|F\|_1\lesssim\|V\|_2$ and $\|F\|_2\lesssim N\|V\|_2$.

If $|a-\tau(z)|,|b-\tau(z')|\le\delta$, then $v=a-b$ satisfies
$|u-v|\le2\delta$. Thus $T\le|u|<2T$ implies
$v\in J_T=\{v:T/2\le|v|\le3T\}$. On the torus,
\[
 \mathcal P_N(\cdot,u)=\mathcal P_L(\cdot,v)*
 \mathcal P_L(\cdot,u-v).
\]
By Poisson summation the second factor has modulus at most
\[
H_N(y)=CN^m\sum_{h\in\Z^m}\exp(-cN^2|y-h|^2),
\]
since
$\operatorname{Re}(L^{-2}-2i(u-v))^{-1}\asymp N^2$.
As $\|H_N\|_1\lesssim1$, Cauchy--Schwarz gives
\[
 |\mathcal P_N(y,u)|^2\lesssim W_v(y),\qquad
 W_v=H_N*|\mathcal P_L(\cdot,v)|^2 .
\]
Insert the two averages in $a,b$ and change variables to $a,v$.
The integral in the lemma is bounded by a constant times
\begin{align*}
 &\int_{J_T}\int_\R
 \langle W_v*F(\cdot,a-v),F(\cdot,a)\rangle_{L^2(\T^m)}\,da\,dv\\
 &\quad\le\sum_{\ell\in\Z^m}\int_{J_T}|\widehat W_v(\ell)|
 \int_\R|F_\ell(a-v)F_\ell(a)|\,da\,dv ,
\end{align*}
where $F_\ell$ denotes the Fourier coefficient in $y$.
Completing the square gives
\[
 \widehat{|\mathcal P_L(\cdot,v)|^2}(\ell)
 =e^{-\pi|\ell|^2/(2L^2)}
 \sum_{k\in\Z^m}e^{-2\pi|k-\ell/2|^2/L^2}
 e\big(2v\ell\cdot(k-\ell/2)\big).
\]
Poisson summation in $k$ and $|\widehat H_N|\lesssim1$ yield
\[
 |\widehat W_v(\ell)|\lesssim N^m e^{-c|\ell|^2/N^2}
 \exp\big(-cN^2\operatorname{dist}(2v\ell,\Z^m)^2\big).
\]

Set $K=\|\ell\|_\infty$. If $KT\le1/16$, each coordinate of
$2v\ell$ has magnitude at most $3/8$, so the distance is at least
$T|\ell|$. The integral of the correlation over all $v$ is
$\|F_\ell\|_1^2\le\|F\|_1^2$. These terms contribute at most
$CN^m\|V\|_2^2$, since $\sum_\ell e^{-c(NT)^2|\ell|^2}\lesssim1$.

If $KT>1/16$, a coordinate of size $K$ gives the lower bound
$\operatorname{dist}(2Kv,\Z)$ for the distance. The substitution
$w=2Kv$ covers $O(1+KT)$ unit intervals, each with Gaussian
integral $O(N^{-1})$. Hence
\[
 \int_{J_T}e^{-cN^2\operatorname{dist}(2Kv,\Z)^2}\,dv
 \lesssim\frac{1+KT}{KN}\lesssim\frac TN .
\]
The correlation at each $v$ is at most $\|F_\ell\|_2^2$.
By Parseval the remaining contribution is bounded by
$CN^m(T/N)\|F\|_2^2\lesssim N^m(NT)\|V\|_2^2$.
\end{proof}

\begin{lemma}\label{lem:orth-full}
For $N\ge1$,
\[
 \iint_{X^2}V(z)V(z')|K_N(z-z',u)|^2\,dz\,dz'
 \lesssim N^d\log(2N)\|V\|_2^2 .
\]
\end{lemma}
\begin{proof}
For $|u|\ge N^{-1}$ use the intervals $T\le|u|<2T$ with
$T=2^j/N\le1$, $j\ge0$. Since $|E_N|^2\lesssim T^{-n}$,
Lemma~\ref{lem:orth-periodic} bounds each contribution by
\[
 CN^{m+1}T^{1-n}\|V\|_2^2
 =CN^d(NT)^{1-n}\|V\|_2^2\le CN^d\|V\|_2^2 .
\]

For $|u|<N^{-1}$ choose dyadic $D$ with $D\le1+N^2|u|<2D$.
Then $|N^{-2}-2iu|\asymp D/N^2$ and
$\operatorname{Re}(N^{-2}-2iu)^{-1}\asymp N^2/D^2$.
Periodizing the Gaussian in the last $m$ coordinates gives
\[
 |K_N(z,u)|^2\lesssim N^{2d}D^{-d}
 \exp\left(-c\frac{N^2}{D^2}
 (|x|^2+\operatorname{dist}(y,\Z^m)^2)\right)=:G_D(z).
\]
Indeed, $D/N\le2$, so after extracting half the decay at the
nearest lattice point the remaining Gaussian sum is uniformly bounded.
Integrating over a centered fundamental cube gives
$\|G_D\|_1\lesssim N^{2d}D^{-d}(D/N)^d=N^d$.
Extend $V$ by zero outside $X$. Young's inequality bounds the
contribution at scale $D$ by
$\int_M V(G_D*V)\lesssim N^d\|V\|_2^2$.
Each range has $O(\log(2N))$ scales.
\end{proof}

\subsection{Proof of the maximal estimate}
\begin{proof}[Proof of Theorem~\ref{thm:orth-max}]
Take a finite family with $\lambda_j\ge0$.
Let $S_N$ have multiplier $e^{-\pi|\omega|^2/(2N^2)}$ and define
$A_Ng(z)=(U(\tau(z))S_Ng)(z)$ on $X$. The kernel of $A_NA_N^*$
is $K_N(z-z',u)$, since the two Gaussian multipliers multiply.
For bounded $V\ge0$ on $X$, Lemma~\ref{lem:orth-full} gives
\begin{align*}
 \|A_N^*VA_N\|_{\mathfrak S^2}^2
 &=\|V^{1/2}A_NA_N^*V^{1/2}\|_{\mathfrak S^2}^2\\
 &=\iint_{X^2} V(z)V(z')|K_N(z-z',u)|^2\,dz\,dz'\\
 &\lesssim N^d\log(2N)\|V\|_2^2 .
\end{align*}
Here $\mathfrak S^2$ denotes the Hilbert--Schmidt class. The first
equality follows because $B^*B$ and $BB^*$ have the same nonzero
eigenvalues for $B=V^{1/2}A_N$.

\medskip
\noindent\textit{Estimate at a fixed frequency scale.}
Let $\Pi_N$ project onto $\Omega_N=\{N/2<|\omega|\le N\}$
for dyadic $N\ge2$, and take $\Omega_1=\{|\omega|\le1\}$.
Write $J^{-s}\Pi_N=S_N M_N$, where $M_N$ has symbol
\[
 \mathbf1_{\Omega_N}(\omega)\langle\omega\rangle^{-s}
 e^{\pi|\omega|^2/(2N^2)} .
\]
The exponential is bounded by $e^{\pi/2}$, so
$\|M_N\|_{2\to2}\lesssim_s N^{-s}$. Consequently,
$D_N=M_N^*A_N^*VA_NM_N$ satisfies
\[
 \|D_N\|_{\mathfrak S^2}
 \le\|M_N\|_{2\to2}^2\|A_N^*VA_N\|_{\mathfrak S^2}
 \lesssim_s N^{d/2-2s}\sqrt{\log(2N)}\|V\|_2 .
\]
The functions $g_j=J^sf_j$ are orthonormal in $L^2(M)$. Extending
them to an orthonormal basis gives
\[
 \sum_j|\langle D_Ng_j,g_j\rangle|^2
 \le\sum_j\|D_Ng_j\|_2^2\le\|D_N\|_{\mathfrak S^2}^2 .
\]
Thus Cauchy--Schwarz yields
\[
 \int_X V(z)\sum_j\lambda_j|(U(\tau(z))\Pi_N f_j)(z)|^2\,dz
 =\sum_j\lambda_j\langle D_Ng_j,g_j\rangle
 \le\|\lambda\|_{\ell^2}\|D_N\|_{\mathfrak S^2}.
\]
Take the supremum over bounded nonnegative $V$ with $\|V\|_2\le1$.
On a finite time grid choose the first maximizing time at each $z$.
This choice is measurable. The frequency cutoff gives continuity
in time, so increasing the grids to a dense set and applying monotone
convergence gives
\begin{equation}\label{eq:orth-band}
 \left\|\sup_{t\in I}\sum_j\lambda_j|U(t)\Pi_Nf_j|^2\right\|_{L^2(X)}
 \lesssim_s N^{d/2-2s}\sqrt{\log(2N)}\|\lambda\|_{\ell^2}.
\end{equation}

\medskip
\noindent\textit{Summing over dyadic scales.}
Set $H_N(z,t)=(\lambda_j^{1/2}U(t)\Pi_Nf_j(z))_j$ and
$\|H\|_*=\|\sup_{t\in I}\|H(\cdot,t)\|_{\ell^2}\|_{L^4(X)}$.
Taking square roots in \eqref{eq:orth-band} gives
\[
 \sum_{N\ {\rm dyadic}}\|H_N\|_*
 \lesssim_s\|\lambda\|_{\ell^2}^{1/2}
 \sum_{a=0}^\infty 2^{-a(s-d/4)}(1+a)^{1/4}<\infty .
\]
Since $X$ has finite measure, the sum of the time suprema is
integrable in $z$. Thus the series converges uniformly in $t$ for
almost every $z$. At each fixed time the $L^2$ convergence of the
Fourier projections identifies its sum with
$(\lambda_j^{1/2}U(t)f_j)_j$. We use these continuous representatives.
The triangle inequality followed by squaring proves
\eqref{eq:orth-max} for finite nonnegative sequences with $p=2$.
For a countable family apply monotone convergence to the partial
densities with coefficients $|\lambda_j|$. These dominate the absolute
value of the corresponding complex sums, and
$\|\lambda\|_{\ell^2}\le\|\lambda\|_{\ell^p}$ for $1\le p\le2$.

\medskip
\noindent\textit{Sharpness for $p=2$.}
It suffices to take $t=0$. Choose a Schwartz function $\phi$ on
$\R^n$ with $\|\phi\|_2=1$, $\supp\widehat\phi\subset B^n(0,1/4)$
and $\phi(0)\ne0$. For instance, take a nonzero nonnegative smooth
Fourier cutoff and normalize. For $q=(b,k)\in\Z^n\times\Z^m$ set
\[
 g_q(x,y)=e(b\cdot x+k\cdot y)\phi(x),\qquad f_q=J^{-s}g_q .
\]
The Fourier supports of the $g_q$ are disjoint, so $(f_q)$ is
orthonormal in $H^s(M)$. Choose a ball $B\subset B^n(0,1)$ on which
$|\phi|\ge2c>0$. Fourier inversion gives
\[
 f_q(x,y)=e(b\cdot x+k\cdot y)
 \int_{\R^n}\langle(b+\eta,k)\rangle^{-s}
 \widehat\phi(\eta)e(x\cdot\eta)\,d\eta .
\]
For $|\eta|\le1/4$ the mean value theorem bounds the difference
between the multiplier and $\langle q\rangle^{-s}$ by
$C_s\langle q\rangle^{-s-1}$. Hence
\[
 |f_q-\langle q\rangle^{-s}g_q|
 \le C_s\|\widehat\phi\|_1\langle q\rangle^{-s-1}.
\]
For some fixed $A$ we therefore have
$|f_q|\ge c\langle q\rangle^{-s}$ on $B\times\T^m$ whenever $|q|\ge A$.

For $R>A$ put
$\lambda_q=\langle q\rangle^{-2s}\mathbf1_{\{A\le|q|\le R\}}$
and $S_R=\sum_{A\le|q|\le R}\langle q\rangle^{-4s}$.
Then $\|\lambda\|_{\ell^2}=S_R^{1/2}$, whereas
\[
 \left\|\sup_{t\in I}\sum_q\lambda_q|U(t)f_q|^2\right\|_{L^2(X)}
 \ge c^2|B|^{1/2}S_R .
\]
Each sufficiently large shell $2^a\le|q|<2^{a+1}$ contains
$\asymp 2^{ad}$ lattice points, as one sees by covering the lattice
points with unit cubes and comparing the volumes of the resulting
annuli. Its contribution is $\asymp 2^{a(d-4s)}$.
Thus $S_R$ diverges for $4s\le d$. At $s=d/4$ we have
$S_R\asymp\log R$, so the ratio of the maximal norm to the coefficient
norm grows at least as fast as $\sqrt{\log R}$.
\end{proof}

\section{A maximal estimate for orthonormal families on the torus}
\label{sec:torus-orth}

On the torus every spatial direction is periodic. To control the
kernel at two selected times, we count pairs of rational grids whose
denominators are compatible with the time difference.

Throughout this section $\T=\R/(2\pi\Z)$ carries normalized Haar
measure, $U(t)=e^{it\Delta}$ and $J=(1-\Delta)^{1/2}$. We equip
$H^s(\T^d)$ with the inner product induced by $f\mapsto J^sf$ in
$L^2(\T^d)$. The integer eigenvalues of $-\Delta$ make $U(t)$
$2\pi$-periodic in time.

The proof of Theorem~\ref{thm:torus-orth} begins with a count of rational grids.

\subsection{Counting pairs of rational grids}
Put $\T_0=\R/\Z$ and $e(v)=\exp(2\pi i v)$. The substitutions
$x=2\pi X$ and $t=-2\pi u$ give the phase
$e(n\cdot X+u|n|^2)$. Fix a measurable $\tau:\T_0^d\to\T_0$.
We write $\|v\|_{\T_0}$ for the distance to the nearest integer
and use the maximum metric on $\T_0^d$.

Let $N\ge2$, $1\le E\le N$ and $r,\delta>0$. Write $q\sim E$
if $E\le q<2E$ and set $G_q=q^{-1}\Z^d/\Z^d$.
Let $\mathcal G_{E,r,\delta}$ consist of the pairs $(X,Y)$ for
which some reduced fraction $a/q$ with $q\sim E$ satisfies
\[
 \|\tau(X)-\tau(Y)-a/q\|_{\T_0}\le\delta,\qquad
 \operatorname{dist}_\infty(X-Y,G_q)\le r .
\]
Define the symmetric operator
\[
 B_{E,r,\delta}F(X)=(Er)^{-d}\int_{\T_0^d}
 \mathbf1_{\mathcal G_{E,r,\delta}}(X,Y)F(Y)\,dY .
\]

The counting argument is related to Demeter's treatment of pairs of
rational points on the circle \cite[Lemmas~3.13 and~3.17,
Proposition~3.22]{Demeter}. We give the operator estimate for
$d$-dimensional grids below. We refer to 
\cite[Lemma~3.4]{Demeter} for the arithmetic step.

\begin{lemma}\label{lem:torus-grids}
For every $\varepsilon>0$, uniformly in $\tau$,
\[
 \|B_{E,r,\delta}\|_{2\to2}^2
 \lesssim_{\varepsilon,d} N^\varepsilon
 \big(r^{-1}+E+\delta E^4\big).
\]
\end{lemma}

\subsection{The periodic Gaussian kernel}
For integers $N\ge2$ let
\[
 K_N(X,u)=\sum_{n\in\Z^d}e^{-\pi|n|^2/N^2}
 e(n\cdot X+u|n|^2).
\]
Let $A_N$ be the integral operator on $L^2(\T_0^d)$ with kernel
$|K_N(X-Y,\tau(X)-\tau(Y))|^2$.

\begin{lemma}\label{lem:torus-gaussian}
If $d\ge2$ and $\varepsilon>0$, then
\[
 \|A_N\|_{2\to2}\lesssim_{\varepsilon,d}
 N^{d+d/(d+2)+\varepsilon}.
\]
\end{lemma}
\begin{proof}
Dirichlet's approximation theorem gives $u=a/q+\beta$ modulo one,
where $(a,q)=1$, $1\le q\le N$ and $|\beta|\le1/(qN)$.
Choose dyadic $E,D\ge1$ with $q\sim E$ and
$D\le1+N^2|\beta|<2D$. In particular,
\[
 ED\le qD\le q(1+N^2|\beta|)\le q+N\le2N .
\]

\medskip
\noindent\textit{Concentration near the grid.}
Write $z=N^{-2}-2i\beta$. Splitting $n=qk+h$ into residue classes
and applying Poisson summation in $k$ gives
\begin{align*}
 K_N(X,u)&=q^{-d}z^{-d/2}\sum_{m\in\Z^d}
 \exp\left(-\frac{\pi}{z}|X-m/q|^2\right)G(a,m;q),\\
 G(a,m;q)&=\sum_{h\in(\Z/q\Z)^d}
 e\big((a|h|^2+m\cdot h)/q\big).
\end{align*}
Each one-dimensional Gauss sum has squared modulus at most $2q$.
Indeed, after expanding the square and fixing the difference $h$
of the two indices, the inner sum vanishes unless $q\mid2ah$.
There are at most two such residues. Taking products gives
$|G(a,m;q)|\le(2q)^{d/2}$. Since $|z|\asymp D/N^2$ and
$\operatorname{Re}(1/z)\asymp N^2/D^2$, we obtain
\begin{equation}\label{eq:torus-grid-decay}
 |K_N(X,u)|\lesssim_d\frac{N^d}{(ED)^{d/2}}
 \exp\left(-c\frac{N^2}{D^2}\operatorname{dist}_\infty(X,G_q)^2\right).
\end{equation}
To see this, extract half of the Gaussian decay at the nearest grid
point. The remaining sum is bounded uniformly since $N/(qD)\ge1/2$.

\medskip
\noindent\textit{Summation over spatial scales.}
Take $\delta=2D/N^2$ and $r_j=2^jD/N$ for $j\ge0$.
For $u=\tau(X)-\tau(Y)$, split the spatial distance from $X-Y$
to $G_q$ into the region of radius $r_0$ and the shells
$(r_{j-1},r_j]$. On the $j$th shell the squared Gaussian factor
is at most $C e^{-c4^j}$, with a larger constant covering $j=0$.
The time condition holds since $|\beta|\le\delta$. Using
$N^{2d}(Er_j)^d/(ED)^d=2^{jd}N^d$ in \eqref{eq:torus-grid-decay},
we obtain for $F\ge0$
\[
 A_NF\lesssim_d N^d
 \sum_{\substack{E,D\ {\rm dyadic}\\ E\le N,\ ED\le2N}}
 \sum_{j\ge0}2^{jd}e^{-c4^j}B_{E,r_j,\delta}F .
\]
By Lemma~\ref{lem:torus-grids} with exponent $2\eta$ and $E\le2N/D$,
\[
 \|B_{E,r_j,\delta}\|_{2\to2}
 \lesssim_{\eta,d}N^\eta
 \left(\sqrt{N/D}+\frac{E^2\sqrt D}{N}\right)
 \le C_{\eta,d}N^\eta\left(N^{1/2}+\frac{M^2}{N}\right),
 \qquad M=ED .
\]
The bound $\mathbf1_{\mathcal G_{E,r_j,\delta}}\le1$ also gives
$\|B_{E,r_j,\delta}\|_{2\to2}\le(Er_j)^{-d}\le(N/M)^d$.
The two quantities $M^2/N$ and $(N/M)^d$ agree at
$M_0=N^{(d+1)/(d+2)}$. Use the first estimate for $M\le M_0$
and the second for $M>M_0$. As $d\ge2$, we have
$N^{1/2}\le N^{d/(d+2)}$, so in both ranges
\[
 \|B_{E,r_j,\delta}\|_{2\to2}
 \lesssim_{\eta,d}N^{d/(d+2)+\eta}.
\]
The sum over $j$ converges and there are $O(\log^2(2N))$ pairs
$(E,D)$. Taking $\eta=\varepsilon/2$ absorbs the logarithms into
the remaining power of $N$.
\end{proof}

\subsection{Proof of the torus estimate}
\begin{proof}[Proof of Theorem~\ref{thm:torus-orth}]
Set $\sigma=d/2+d/(2(d+2))$ and choose $0<\varepsilon<2s-\sigma$.
For each dyadic $N\ge1$ define $T_N:L^2(\T^d)\to L^2(\T_0^d)$ by
\[
 T_Nf(X)=\sum_{n\in\Z^d} e^{-\pi|n|^2/(2N^2)}
 \widehat f(n)e(n\cdot X+\tau(X)|n|^2).
\]
The kernel of $T_NT_N^*$ is $K_N(X-Y,\tau(X)-\tau(Y))$.
For bounded $V\ge0$, the Hilbert--Schmidt identity from
Section~\ref{sec:orth-max} and Lemma~\ref{lem:torus-gaussian}
with exponent $2\varepsilon$ give
\[
 \|T_N^*VT_N\|_{\mathfrak S^2}^2
 =\langle A_NV,V\rangle
 \lesssim_{\varepsilon,d} N^{2\sigma+2\varepsilon}\|V\|_2^2 .
\]
For $N=1$ the absolute convergence of the Gaussian series suffices.

Let $P_N$ project onto $\Omega_N=\{n:N/2<|n|\le N\}$ for $N\ge2$
and onto $\Omega_1=\{n:|n|\le1\}$ for $N=1$. Define $M_N$ by
the multiplier
\[
 \mathbf1_{\Omega_N}(n)(1+|n|^2)^{-s/2}e^{\pi|n|^2/(2N^2)} .
\]
Parseval gives $\|M_N\|_{2\to2}\lesssim_s N^{-s}$. Thus for
$g_j=J^sf_j$ we have
\[
 T_NM_Ng_j(X)=(U(-2\pi\tau(X))P_Nf_j)(2\pi X).
\]
The $g_j$ are orthonormal in $L^2(\T^d)$. For finitely many
nonnegative coefficients, Cauchy--Schwarz on the diagonal entries
in this system yields
\begin{align*}
 \int_{\T_0^d}V\sum_j\lambda_j|T_NM_Ng_j|^2
 &\le\|\lambda\|_{\ell^2}
 \|M_N^*T_N^*VT_NM_N\|_{\mathfrak S^2}\\
 &\lesssim_{d,s,\varepsilon} N^{\sigma-2s+\varepsilon}
 \|\lambda\|_{\ell^2}\|V\|_2 .
\end{align*}
Duality gives an $L^2$ bound uniform in $\tau$. Choose a maximizing
time at each point on a finite time grid. Since the projected
solutions are trigonometric polynomials, passing to increasingly
fine nested grids gives
\[
 \left\|\sum_j\lambda_j|U(t)P_Nf_j|^2\right\|_{L_x^2L_t^\infty}
 \lesssim_{d,s,\varepsilon}N^{\sigma-2s+\varepsilon}
 \|\lambda\|_{\ell^2}.
\]
For general coefficients, apply the triangle
inequality in $L_x^4L_t^\infty(\ell^2)$ to the sum over $N$ of the vectors
$(|\lambda_j|^{1/2}U(t)P_Nf_j)_j$. This gives
\[
 \left\|\sum_j|\lambda_j||U(t)f_j|^2\right\|_{L_x^2L_t^\infty}^{1/2}
 \lesssim_{d,s,\varepsilon}\|\lambda\|_{\ell^2}^{1/2}
 \sum_{N\ {\rm dyadic}}N^{(\sigma-2s+\varepsilon)/2}.
\]
The series converges by our choice of $\varepsilon$. The same
bound on the tails justifies the frequency sum. Squaring, using
monotone convergence for the positive densities and applying
$\|\lambda\|_{\ell^2}\le\|\lambda\|_{\ell^{\alpha'}}$ proves
\eqref{eq:torus-orth}.
\end{proof}

\section{Pointwise convergence and particle densities}
\label{sec:densities}

For waveguides and tori we use the normalizations of
Sections~\ref{sec:orth-max} and~\ref{sec:torus-orth}, respectively.
We retain the notation $s_M$ from \eqref{eq:thresholds}.
In both cases $U(t)$ denotes the free evolution. A fixed rescaling
or reversal of time does not affect convergence at zero. On the
waveguide the estimates also hold for negative times by complex
conjugation, and on every translate of the observation region by
translation invariance.

\begin{proof}[Proof of Corollary~\ref{cor:densities}]
Let $X$ be the whole torus or a translate of the waveguide region
in Section~\ref{sec:orth-max}. Write $P_N$ for the dyadic projections
used in the corresponding proof, including the low frequencies at
$N=1$. For $0<\eta<s-s_M$ set
\[
 H_N(z,t)=\big(|\lambda_j|^{1/2}U(t)P_Nf_j(z)\big)_j,\qquad
 h_N(z)=\sup_{|t|\le1}\|H_N(z,t)\|_{\ell^2}.
\]
Taking square roots in \eqref{eq:orth-band} and in the corresponding
frequency-localized estimate in the proof of Theorem~\ref{thm:torus-orth} gives
\begin{equation}\label{eq:density-band}
 \|h_N\|_{L^4(X)}\lesssim_{\eta,d,s}
 N^{s_M-s+\eta}\|\lambda\|_{\ell^2}^{1/2}.
\end{equation}
The bound is uniform over finite truncations, so it passes to the
whole family by monotone convergence. Each $H_N$ is continuous in
time with values in $\ell^2$. Indeed, evaluation after the frequency
cutoff and $J^{-s}$ is a bounded functional on $L^2(M)$ that varies
continuously in operator norm by dominated convergence on the bounded
frequency region. Apply Bessel's inequality to $(J^sf_j)$ and use
$\|\lambda\|_{\ell^\infty}<\infty$.

Since $\sum_N\|h_N\|_{L^4(X)}<\infty$, we have $\sum_N h_N(z)<\infty$
almost everywhere. At each such point $\sum_N H_N(z,t)$ converges
uniformly in time to a continuous $\ell^2$-valued function $H(z,t)$.
For each fixed $t$, convergence of the Fourier projections in $L^2$
identifies its coordinates with $|\lambda_j|^{1/2}U(t)f_j(z)$.
We use these representatives throughout. The density is the
continuous quadratic form
\[
 \sum_{\lambda_j\ne0}\frac{\lambda_j}{|\lambda_j|}|H_j(z,t)|^2 .
\]
This proves \eqref{eq:density-limit}. Applying the vector convergence
itself to the single normalized datum $f/\|f\|_{H^s}$ gives the scalar
assertion for $f\ne0$. A countable cover by translates suffices on
the waveguide.
\end{proof}

\begin{proof}[Proof of Corollary~\ref{cor:cylinder-ae}]
Choose $0<\varepsilon<s-8/17$. On each translated observation
region, Theorem~\ref{thm:full-time} and Cauchy--Schwarz give
\[
 \sum_N\left\|\sup_{|t|\le1}|e^{it\Delta}P_Nf|\right\|_2
 \lesssim_\varepsilon
 \left(\sum_N N^{-2(s-8/17-\varepsilon)}\right)^{1/2}\|f\|_{H^s}.
\]
Here the summation is over dyadic $N$. The contribution
of the low-frequency component follows directly from
Fourier inversion. The resulting series converges
uniformly in time for almost every spatial point,
which proves the assertion.

\end{proof}

\subsection{The Schr\"odinger equation with infinitely many particles}
A one-particle density matrix $\gamma(t)$ describes the occupied
states of a fermionic system. In the Hartree model the particles
interact through the potential $w*\rho_{\gamma(t)}$, where $w$ is
the interaction kernel and $\rho_{\gamma(t)}$ is the spatial density.
The equation takes the form
\[
 i\partial_t\gamma=[-\Delta+w*\rho_{\gamma(t)},\gamma].
\]
For the density matrix formulation see Sabin~\cite{SabinHartree}.
In Euclidean space, Frank, Lewin, Lieb and Seiringer~\cite{frank}
and Frank and Sabin~\cite{FS} developed Strichartz estimates for
orthonormal systems. For applications to the Hartree initial value
problem on tori and waveguides see Nakamura~\cite{NakamuraT}
and Bhimani and Choudhary~\cite[Theorem~2.1]{BCHartree}.

We take $w=0$ and ask whether the density returns to its initial
value almost everywhere as $t\to0$. Bez, Lee and Nakamura
\cite[Corollary~1.2]{BLNmax} proved convergence on the line at
Sobolev regularity $1/4$ for Schatten exponents below two.
Bez, Kinoshita and Shiraki \cite[Theorem~2.2 and Corollary~2.3]{BKS}
studied convergence and the size of the divergence set on $\R^d$.

The density convergence results of Bhimani and Choudhary
\cite[Corollaries~1.8 and~1.10]{BC} assume self-adjoint data in
$\mathfrak S^{p,s}$ with $1\le p<2$ and
\[
 \frac d4+\frac{d}{2(d+2)}<s<\frac d2,\qquad
 \|\gamma_0\|_{\mathfrak S^{p,s}}
 :=\|J^s\gamma_0J^s\|_{\mathfrak S^p}.
\]
For positive density matrices, Corollary~\ref{cor:particles} gives
convergence also at $p=2$ for every $s>s_M$, with $s_M$ as defined
in \eqref{eq:thresholds}.

\begin{proof}[Proof of Corollary~\ref{cor:particles}]
In physical time write $S(t)=e^{it\Delta}$. Let $0\le\gamma_0\le1$ on $L^2(M)$ and
suppose that the form $G=J^s\gamma_0J^s$ on $H^s(M)$ defines a positive Hilbert--Schmidt
operator, with $s>s_M$. The free density matrix solves
\[
 i\partial_t\gamma=[-\Delta,\gamma],\qquad
 \gamma(0)=\gamma_0,\qquad
 \gamma(t)=S(t)\gamma_0S(t)^* ,
\]
where $[A,B]=AB-BA$ and the equation holds in the weak sense.
Following the spectral decomposition in \cite[Section~6.1]{BC},
write $G=\sum_j\lambda_j|g_j\rangle\langle g_j|$ in an orthonormal
eigenbasis, where $|g\rangle\langle g|$ denotes the rank-one operator
$h\mapsto\langle h,g\rangle g$. Then $\lambda\in\ell^2$ and
$f_j=J^{-s}g_j$ are orthonormal in $H^s(M)$. Consequently
\[
 \gamma(t)=\sum_j\lambda_j|S(t)f_j\rangle\langle S(t)f_j|,
 \qquad \rho_{\gamma(t)}(z)=\sum_j\lambda_j|S(t)f_j(z)|^2 .
\]
The maximal estimates show that the density belongs locally to
$L_z^2L_t^\infty$ near $t=0$, with norm bounded on each observation
region by $C_{d,s}\|G\|_{\mathfrak S^2}$. In particular the series
defines a locally integrable density even for infinitely many terms.
Corollary~\ref{cor:densities} gives
$\rho_{\gamma(t)}(z)\to\rho_{\gamma_0}(z)$ almost everywhere.
\end{proof}
The argument uses the free evolution of each orbital. For $w\ne0$
one must also control the contribution of the interaction to the density.

\subsection{Hausdorff dimension of the divergence set}
\label{rem:hausdorff-density}
For the Euclidean density problem, see
\cite[Corollary~2.3(i)]{BKS}. We give a direct covering argument
for the two geometries considered here. For $E\subset M$ and $a>0$ define
\[
 \mathcal H^a(E)=\lim_{\delta\downarrow0}
 \inf\left\{\sum_i(\operatorname{diam}E_i)^a:
 E\subseteq\bigcup_i E_i,\ \operatorname{diam}E_i\le\delta\right\}.
\]
The Hausdorff dimension is
\[
 \dim_{\rm H}E=\inf\{a>0:\mathcal H^a(E)=0\}.
\]
The infimum in the measure is over countable covers in the product
metric. A set of volume zero can still have Hausdorff dimension $d$.

\begin{proof}[Proof of Corollary~\ref{cor:dimension}]
We work on a bounded observation region and cover it by lattice
cubes $Q$ of side comparable to $N^{-1}$. The frequency support gives
\[
 \sum_Q\sup_{z\in Q}h_N(z)^4
 \lesssim_{\eta,d,s}N^{d-4(s-s_M-\eta)}\|\lambda\|_{\ell^2}^2 .
\]
To verify this estimate, choose a smooth Fourier
multiplier $\psi_N$ which is identically one on the
spatial Fourier support of $H_N$. By Fourier inversion,
\[
 H_N(\cdot,t)
 =\mathcal F^{-1}(\psi_N)*H_N(\cdot,t).
\]
Its kernel is bounded by
$C_A N^d(1+N\operatorname{dist}(z,0))^{-A}$ by periodization.
Taking the time supremum and applying H\"older's inequality bounds
$\sup_Q h_N^4$ by the integral of $h_N(w)^4$ against
$C_A N^d(1+N\operatorname{dist}(w,Q))^{-A}$.
The weights without $N^d$ sum to a bounded function for $A>2d$,
with summable decay on distant unit translates. Now apply
\eqref{eq:density-band} on each translate.

For $0<2\eta<s-s_M$, keep each cube $Q$ with $\sup_Q h_N>N^{-\eta}$.
The preceding estimate bounds their number by
$C_{\eta,\lambda}N^{d-4(s-s_M)+8\eta}$. Outside their limsup
the series converges uniformly in time, since $\sum_N N^{-\eta}$
converges over dyadic scales. For $a>d-4(s-s_M)+8\eta$ the sum
of the $a$th powers of the retained diameters over all sufficiently
large scales tends to zero as the starting scale increases.
Letting $\eta\downarrow0$ and using countable stability of Hausdorff
dimension proves \eqref{eq:dim-density}.
\end{proof}

\section*{Acknowledgements}
The authors acknowledge support from the National Institute of Science Education and Research (NISER) and the Homi Bhabha National Institute (HBNI). R.M. is grateful to the organisers of the summer school held in B\k{e}dlewo from 19 to 23 August 2024. He also acknowledges support from grant ANRF/ARGM/2025/000750/MTR.

\end{document}